\documentclass[11pt]{article}

\usepackage[T1]{fontenc}
\IfFileExists{lmodern.sty}{\usepackage{lmodern}}{}
\usepackage[margin=2.7cm]{geometry}
\usepackage{amsmath,amssymb,amsthm,mathtools}
\usepackage{enumitem}
\IfFileExists{needspace.sty}{\usepackage{needspace}}{\newcommand{\needspace}[1]{}}
\usepackage{booktabs}
\usepackage{array}
\usepackage{longtable}
\usepackage{graphicx}
\usepackage{xcolor}
\usepackage{tikz}
\usetikzlibrary{arrows.meta}
\usepackage[colorlinks=true,linkcolor=blue,citecolor=blue,urlcolor=blue]{hyperref}

\theoremstyle{plain}
\newtheorem{theorem}{Theorem}[section]
\newtheorem{lemma}[theorem]{Lemma}
\newtheorem{proposition}[theorem]{Proposition}
\newtheorem{corollary}[theorem]{Corollary}
\theoremstyle{definition}
\newtheorem{assumption}{Assumption}

\newtheorem{definition}[theorem]{Definition}
\theoremstyle{remark}
\newtheorem{remark}[theorem]{Remark}

\newcommand{\R}{\mathbb{R}}
\newcommand{\E}{\mathbb{E}}
\renewcommand{\P}{\mathbb{P}}
\renewcommand{\L}{\mathbb{L}}
\newcommand{\ind}{\mathbf{1}}
\newcommand{\norm}[1]{\left\|#1\right\|}
\newcommand{\vnorm}[1]{\left|\!\left|\!\left|#1\right|\!\right|\!\right|}
\newcommand{\BV}{\mathcal B_V(E)}
\newcommand{\PV}{\mathcal P_V(E)}
\newcommand{\QQ}{\mathbb{Q}}
\newcommand{\PP}{\mathbb{P}}
\newcommand{\DD}{\mathbb{D}}
\newcommand{\Qa}{\mathcal{Q}}
\newcommand{\Ga}{\mathcal{G}}
\newcommand{\Pa}{\mathcal{P}}
\newcommand{\Sa}{\mathcal{S}}
\newcommand{\Xa}{\mathcal{X}}
\newcommand{\bfx}{\mathbf{x}}
\newcommand{\bfy}{\mathbf{y}}
\newcommand{\Ta}{\mathcal{T}}
\newcommand{\La}{\mathcal{L}}
\newcommand{\teps}{\tilde\varepsilon}
\newcommand{\Ch}{\mathcal{C}}
\newcommand{\WW}{\mathbb{W}}
\renewcommand{\implies}{\quad\Longrightarrow\quad}
\newcommand{\andd}{\quad\text{and}\quad}
\newcommand{\with}{\quad\text{with}\quad}

\title{A Lyapunov approach to lagged
Feynman--Kac particle models}
\author{Pierre Del Moral\thanks{INRIA Bordeaux Sud-Ouest, France.
  E-mail: \texttt{pierre.del-moral@inria.fr}}
  \and Mathieu Gerber\thanks{School of Mathematics, University of Bristol, United Kingdom.
  E-mail: \texttt{mathieu.gerber@bristol.ac.uk}}
  \and Ajay Jasra\thanks{Mohamed bin Zayed University of Artificial Intelligence (MBZUAI),
  Abu Dhabi, United Arab Emirates. E-mail: \texttt{Ajay.jasra@mbzuai.ac.ae}}}
\date{}

\begin{document}
\maketitle

\begin{abstract}
We study two classes of Diffusion Monte Carlo estimators built on time
windows of length $\ell$ of the genealogical tree of $N$ walkers. The forward
walking estimators average functionals over segments of length $\ell$ of the
ancestral lines. The lagged estimators weight these averages by products of
empirical normalising constants. Both give access to the time-lagged
covariances of the $h$-process associated with the ground state, from which
spectral gaps and excited states are computed. Under Lyapunov conditions, and
without compactness assumptions, we obtain non-asymptotic $\L_m$ estimates,
uniform in time, for both estimators. For functionals of the last $1+\ell-k$
coordinates of the windows, the fluctuations are averaged over the $n$ windows
at rate $1/\sqrt{nN}$, up to a factor proportional to the depth $\ell-k$. The
second order term is of order $(1+\ell-k)/N$ for the forward walking
estimators, and at most of order $(1+\ell)/N$ for the lagged estimators. For
the latter, this improves the known $\L_1$ estimates of order $\ell/\sqrt N$.
When $N$ is large compared with $\ell$, their second order term is also
averaged in time, up to terms of order $e^{-\rho k}/N$, for some $\rho>0$, and
$1/N^2$. When $N$ is fixed, both estimators converge almost surely. The bias of the lagged
estimators is of order $1/N$, damped exponentially in $k$, up to a term
exponentially small in the distance between the functional and the end of the
windows. The bias of the forward walking estimators is of order
$(1+\ell-k)/N$. These biases are illustrated numerically on a harmonic
oscillator with $10$ and $40$ walkers.
\end{abstract}


\tableofcontents

\section{Introduction}\label{sec:intro}

\subsection{Background and contributions\label{sub:intro}}

Let $E$ be a locally compact Polish space with its
Borel $\sigma$-field. We consider the Feynman--Kac model on $E$ with initial
distribution $\eta_0$, potential function $G:E\rightarrow (0,\infty)$ and
Markov transition $P$. We assume that the model admits a quasi-invariant
probability measure $\eta_\infty$. This means that, for any bounded
measurable function $f$,
\begin{align*}
\eta_\infty(f)=\frac{\E[f(X_1) G(X_0)]}{\E[G(X_0)]}\qquad\text{ where} \quad X_0\sim  \eta_\infty\quad \text{ and }\quad X_1|X_0\sim P(X_0,dx_1).
\end{align*}
Let $\ell\geq 0$ be an integer. This article is concerned with the
estimation of the probability measure $\Phi_{0,\ell}(\eta_\infty)$ on
$E^{\ell+1}$ defined by
\begin{align*}
\Phi_{0,\ell}(\eta_\infty)(F):=\frac{\E[F(X_0,\dots, X_{\ell})\prod_{n=0}^{\ell-1} G(X_n)]}{\E[\prod_{n=0}^{\ell-1} G(X_n)]}
\end{align*}
for any bounded measurable function $F$ on $E^{\ell+1}$. Here,
$(X_n)_{n\geq 0}$ is a Markov chain on $E$ with initial distribution
$\eta_\infty$ and Markov transition $P$. We use the convention
that empty products equal one, so that $\Phi_{0,\ell}(\eta_\infty)=\eta_\infty$
when $\ell=0$.

The measure
$\Phi_{0,\ell}(\eta_\infty)$ is a key tool to compute the spectral
decomposition of the positive integral operator $Q(x,dy)=G(x)P(x,dy)$. The
leading eigenvalue of $Q$ is $\lambda:=\eta_\infty(G)$
(Section~\ref{sub:ground}). When $P$ has a known density, the corresponding
eigenfunction, the ground state, can also be recovered from $\eta_\infty$
\cite{CaffarelDelMoralGerberExcited}. In practice, $\eta_\infty$ is
approximated by the long time behaviour of a mean field particle model with
$N$ walkers. This method is known as Diffusion Monte Carlo (DMC). The excited
part of the spectrum of $Q$ is carried by the stationary $h$-process, whose
time-lagged covariances determine the spectral gap and the excited states
\cite{CaffarelDelMoralGerberExcited}. This process cannot be
sampled, but its time-lagged covariances can be estimated from
$\Phi_{0,\ell}(\eta_\infty)$ (Section~\ref{sec:review-h}).

In practice,
$\Phi_{0,\ell}(\eta_\infty)$ is approximated by the segments of the ancestral
lines of the walkers. This is the principle of the forward walking estimators
of quantum Monte Carlo
\cite{BarnettReynoldsLester1991,CaffarelDelMoralGerberReview,LiuKalosChester1974}.
With a fixed number of walkers, the time averages of these estimates have a
bias of order $1/N$. In DMC, only $\eta_\infty$ is estimated (that is,
$\ell=0$), and this bias is classically corrected by weighting each
measurement by the product of the mean potentials over the preceding time
steps \cite{Hetherington1984,UmrigarNightingaleRunge1993}; see also
\cite{AssarafCaffarelKhelif2000,CalandraBuonauraSorella1998} for methods with a
fixed number of walkers. The lagged
Feynman--Kac formulae of \cite{AwadelkarimCaffarelDelMoralJasra2025} provide
a framework for these corrections. The resulting estimators of $\eta_\infty$
are typically accurate with a fixed, and possibly very small, number of
walkers. The extension of these corrections to $\Phi_{0,\ell}(\eta_\infty)$
for an arbitrary $\ell\geq 0$ was proposed in
\cite{CaffarelDelMoralGerberExcited}. It was successfully applied there to
the excited states of $Q$, again with few walkers.

The convergence guarantees for the lagged estimators
obtained in \cite{AwadelkarimCaffarelDelMoralJasra2025} (for $\eta_\infty$)
and in \cite{CaffarelDelMoralGerberExcited} (for
$\Phi_{0,\ell}(\eta_\infty)$ with $\ell\geq 0$) rely on strong conditions,
which essentially require $E$ to be compact. They therefore exclude
Schr\"odinger operators with unbounded potentials on $\R^d$, such as the
harmonic oscillator. This article helps fill this gap. Without assuming that
$E$ is compact, we analyse both the forward walking and the lagged
estimators. We build on the time-uniform estimates for genealogical trees
of \cite[Theorem~3.13]{DMsharp}.

Our first main results are non-asymptotic $\L_m$ estimates, uniform in
time, for both estimators (Theorems~\ref{thm:lagged-Lm}
and~\ref{ta:thm-lagged-20}). Consider a
  functional of the last $1+\ell-k$ coordinates of the windows. For both
  estimators, the fluctuations are averaged over the $n$ windows, at rate
  $1/\sqrt{nN}$ up to a factor proportional to the depth $\ell-k$. The second
  order term is of order $(1+\ell-k)/N$ for the forward walking estimators,
  and at most of order $(1+\ell)/N$ for the lagged estimators. For the latter, this
  improves the known $\L_1$ estimates of order $\ell/\sqrt N$. When $N$ is large
  compared with $\ell$, the second order term of the lagged estimators is also
  averaged in time, up to terms of order $e^{-\rho k}/N$, for some $\rho>0$, and $1/N^2$.

Our second main result concerns a fixed number of walkers
(Theorem~\ref{thm:fixed-N}). When $N$ is fixed, both estimators converge almost surely as $n\to\infty$. The bias
  of the lagged estimators is of order $1/N$, damped exponentially by the
  distance $k$ between the beginning of the windows and the support of the
  functional, up to a term exponentially small in the distance between the
  functional and the end of the windows. The bias of the forward walking
  estimators is of order $(1+\ell-k)/N$. For functionals of the terminal
  coordinate, the bias of the lagged estimators thus decreases exponentially
  with $\ell$. By contrast, our bound on their fluctuations contains a term of
  order $(1+\ell)^2/(nN)$, which increases with $\ell$ and vanishes as
  $n\to\infty$. These two estimates give a theoretical counterpart to the
  bias--variance trade-off in $\ell$ used in practice to choose the reweighting
  length.

The estimates of \cite{DMsharp} concern the genealogical tree at a single time.
The analysis of the two estimators requires new stochastic tools. The lagged
estimators involve the products of the mean potentials along the windows. We
control the moments of these random weights uniformly in time, without
compactness. To this end, we write them as products of factors with conditional
mean one, built on the ground state, and we localise them on the events of
\cite{DMsharp}. Off these events, only first moments are needed, and they are
computed exactly by unbiasedness. The estimators also average $n$ overlapping
windows. We reorder the local sampling errors of all the windows according to
the time at which they occur. This yields a single sum of martingale increments,
and the rate $1/\sqrt{nN}$. The lagged estimators are ratios of such time
averages. A second order expansion of these ratios, on the localisation events,
gives the term $(1+\ell)/N$. Finally, with a fixed number of walkers, we combine
the geometric ergodicity of the walkers with unbiasedness in the stationary
regime. These steps are outlined in Section~\ref{sec:ideas}.

The rest of the article is organised as follows.
Section~\ref{sec:review} describes the Feynman--Kac models, the Lyapunov
conditions of \cite{DMsharp} and the $h$-process.
Section~\ref{sec:setting} presents their mean field particle interpretations
and the forward walking and lagged estimators. Section~\ref{sec:results}
states the results and illustrates them numerically. All the proofs are given in Appendix~\ref{app:proofs},
which starts with an outline of their key steps (Section~\ref{sec:ideas}).
The main notation is collected in Appendix~\ref{app:notation}.

\subsection{Notation}\label{sec:notation}

\subsubsection{Function spaces}

   We let $\mathcal B_b(E)$ be the space of bounded
measurable functions $f$ on $E$, equipped with the uniform norm
$\norm{f}_\infty:=\sup_E|f|$, and we denote by $\mathcal B_1(E)$ its unit ball, and by
$\mathcal C_b(E)\subset\mathcal B_b(E)$ the subspace of bounded continuous
functions. We let $\mathcal C_0(E)$ be the set of positive functions
$f\in\mathcal C_b(E)$ that vanish at infinity, that is such that
$\{f\ge\varepsilon\}$ is compact for every $\varepsilon>0$. We let
$\mathcal C_\infty(E)$ be the set of continuous functions $V:E\to[1,\infty)$
that grow at infinity, that is such that the sub-level sets $\{V\le r\}$ are
compact for every $r\ge1$. For such a function $V$, the
$V$-norm of a measurable function $f$ on $E$ is
$\norm{f}_V:=\norm{f/V}_\infty$. We let $\BV$ be the space of functions with
$\norm{f}_V<\infty$, and denote by $\mathcal B_{V,1}(E)$ its unit ball, that is the set of functions with
$\norm{f}_V\le1$. Lastly, we let $\PV$ be the set of probability measures $\mu$
on $E$ such that $\mu(V)<\infty$.

\subsubsection{Integral operators}\label{sub:integr}

 For a measure $\mu$ and a measurable function
$f$ on $E$, we write $\mu(f):=\int\mu(dx)\,f(x)$ whenever the integral makes
sense. A positive integral operator $R$ on $E$ acts on functions on the right
and on measures on the left,
\[
  R(f)(x):=\int R(x,dy)\,f(y)\andd
  (\mu R)(dy):=\int\mu(dx)\,R(x,dy),
\]
and $R_1R_2$ denotes the composition of two such operators. For a function
$g$, we write $g\,R$ for the operator with kernel $g(x)R(x,dy)$.
With the function $V$ of the previous subsection, the $V$-norms of a signed
measure $\mu$ and of an integral operator $R$ on $E$ are
\[
  \vnorm{\mu}_V:=|\mu|(V)=\sup\{|\mu(f)|\,:\,\norm{f}_V\le1\}
  \andd
  \vnorm{R}_V:=\sup\{\norm{R(f)}_V\,:\,\norm{f}_V\le1\}.
\]
For a positive measurable function $g$ on a measurable space $S$ and a
probability measure $\mu$ on $S$ with $\mu(g)\in(0,\infty)$, the
Boltzmann--Gibbs transformation is the probability measure
\[
  \psi_g(\mu)(dx):=\frac{g(x)\,\mu(dx)}{\mu(g)} .
\]
We use the same notation on $S=E$ and on the path spaces $S=E_n$ defined
below; for instance, for a positive function $\mathcal G_n$ on $E_n$ and a
probability measure $\mu_n$ on $E_n$,
$$\psi_{\mathcal G_n}(\mu_n)(d\bfx_n)=\mathcal G_n(\bfx_n)\,\mu_n(d\bfx_n)/\mu_n(\mathcal G_n).
$$

\subsubsection{Path spaces}\label{sub:path}

 For $n\ge0$ we let  $E_n:=E^{n+1}$  be
the set of paths $\bfx_n=(x_0,\ldots,x_n)$. 
It is again a locally compact
Polish space, and we use the notation of the previous paragraphs with $E_n$
in place of $E$; for instance, $\mathcal B_1(E_n)$ is the set of measurable
functions $f$ on $E_n$ with $\norm{f}_\infty\le1$.

For integers $\tau\ge0$ and $q\ge0$, and a
measurable function $f$ on $E_\tau$, we denote by $f_{[q,q+\tau]}$ the
function defined on every path space $E_n$ with $n\ge q+\tau$ by
\[
  f_{[q,q+\tau]}(\bfx_n):=f(x_q,\ldots,x_{q+\tau}).
\]
With a slight abuse of notation, we do not indicate the dependence on $n$,
which is always clear from the context. For instance, for a given measure $\mu_n$
on $E_n$ with $n\ge q+\tau$, we have
\[
  \mu_n\big(f_{[q,q+\tau]}\big)=\int\mu_n(d\bfx_n)\,f_{[q,q+\tau]}(\bfx_n)
  =\int\mu_n\big(d(x_0,\ldots,x_n)\big)\,f(x_q,\ldots,x_{q+\tau}),
\]
that is, the integral of $f$ with respect to the image of $\mu_n$ under the
projection $\bfx_n\mapsto(x_q,\ldots,x_{q+\tau})$.

For $\tau=0$ we simply write
$$f_{[q]}(\bfx_n):=f(x_q) $$ 
and below we denote by $\mathcal B_{[q,q+\tau]}$ the set of
functions $f_{[q,q+\tau]}$ with $f\in\mathcal B_1(E_\tau)$.

\subsubsection{Random variables}

In this work, all the random variables are defined on a
probability space $(\Omega,\mathcal A,\P)$, with expectation $\E$. For
$p\ge1$ we write
\[
  \norm{X}_{\L_p}:=\E\big(|X|^p\big)^{1/p}.
\]
Unless otherwise stated, equalities and inequalities between random
variables hold pointwise on $\Omega$, and those involving conditional
expectations hold $\P$-almost surely.

\section{Feynman--Kac models}\label{sec:review}

\subsection{Evolution semigroups}\label{sec:review-fk}

Let $(X_n)_{n\ge0}$ be a Markov chain on $E$, with transition $P$ and initial
distribution $\eta_0$, and recall from Section \ref{sub:intro} that $G$ is a strictly positive potential function. Then, for any $f\in\mathcal{B}_b(E)$, the unnormalised and the normalised Feynman--Kac measures associated with the triplet
$(\eta_0, P,G)$ are defined by
\begin{equation}\label{eq:def-gamma}
  \gamma_n(f):=\E\Big(f(X_n)\prod_{0\le q<n}G(X_q)\Big)
  \andd
  \eta_n(f):=\frac{\gamma_n(f)}{\gamma_n(1)}.
\end{equation}
Throughout the article, we assume that $G\in\mathcal C_b(E)$, so that the measures $\gamma_n$ and $\eta_n$ are well defined. Moreover, we assume that $P$ has the Feller property, i.e.~$P(\mathcal C_b(E))\subset\mathcal C_b(E)$.

By the Markov property, $\gamma_n$ and $\eta_n$ are expressed with the positive integral operator
\begin{equation}\label{eq:def-Q}
  Q(x,dy):=G(x)\,P(x,dy).
\end{equation}
In particular, the measures $\gamma_n$ form a linear semigroup: for any $0\le p\le n$, we have
\[
  \gamma_n=\gamma_pQ^{n-p}
  \implies \gamma_n=\eta_0Q^n .
\]
With the Boltzmann--Gibbs transformations of Section~\ref{sub:integr}, we then
define the mapping $\phi$ from the set of probability measures on $E$ into itself, and
its iterates $\phi^l$, $l\geq 0$, by
\begin{equation}\label{eq:phil}
  \phi(\mu):=\psi_G(\mu)P=\frac{\mu Q}{\mu Q(1)}
  \implies
  \phi^l(\mu)=\frac{\mu Q^l}{\mu Q^l(1)}.
\end{equation}

With this notation in place, the normalised measures form a nonlinear semigroup: for any $0\le p\le n$, we have
\begin{align*}
\eta_n=\phi^{n-p}(\eta_p)
\end{align*}
 and, since
$\gamma_{q+1}(1)=\gamma_q(1)\,\eta_q(G)$, the unnormalised measures are given by
the product formula
\begin{equation}\label{eq:gamma-product}
  \gamma_n(f)=\eta_n(f)\prod_{0\le q<n}\eta_q(G).
\end{equation}

\subsection{Path measures}\label{sec:fk}

The unnormalised and the normalised path measures are defined for any $F_n\in\mathcal{B}_b(E_n)$ by
\[
  \Gamma_n(F_n):=\E\Big(F_n(\Xa_n)\prod_{0\le q<n}G(X_q)\Big)
  \andd
  \QQ_n(F_n):=\frac{\Gamma_n(F_n)}{\Gamma_n(1)},
  \]
  where  $\Xa_n:=(X_0,\ldots,X_n)\in E_n$ denotes the historical process; observe that $\QQ_n(f_{[n]})=\eta_n(f)$.

Below, we use the following path-space notation of \cite[Section~2.3]{DMsharp}. The
historical process is a Markov chain, with the transitions
\[
  \Pa_n(\bfx_{n-1},d\mathbf y_n):=\delta_{\bfx_{n-1}}\big(d(y_0,\ldots,y_{n-1})\big)\,P(x_{n-1},dy_n),
\]
which extend a path by an elementary move of its terminal state. Letting $\Ga_n(\bfx_n):=G(x_n)$, the
path-space operators
\begin{equation}\label{eq:Qapath}
  \Qa_{q,n}(\bfx_q,d\bfy_n):=\delta_{\bfx_q}(d\bfy_q)~Q(y_q,dy_{q+1})\ldots Q(y_{n-1},dy_n)
\end{equation}
give the semigroups $\Gamma_n=\Gamma_q\Qa_{q,n}$, with $\Qa_{n-1,n}=\Ga_{n-1}\Pa_n$.
For any integers $0\le p\le n$ and probability measures $\mu_{n-1}$ on $E_{n-1}$ and
$\mu_p$ on $E_p$, we set
\[
  \Phi_n(\mu_{n-1}):=\psi_{\Ga_{n-1}}(\mu_{n-1})\,\Pa_n
  \andd
  \Phi_{p,n}(\mu_p):=\frac{\mu_p\Qa_{p,n}}{\mu_p\Qa_{p,n}(1)}
  =\Phi_n\circ\cdots\circ\Phi_{p+1}(\mu_p),
\]
with $\Phi_{n,n}$ the identity, so that $\QQ_n=\Phi_{p,n}(\QQ_p)$.

For  any integer $\ell\geq 0$ and probability measure
$\mu$ on $E$, the path measure of length $\ell$ with initial distribution
$\mu$ is  given by
\begin{equation}\label{eq:def-QQnu}
  \Phi_{0,\ell}(\mu)=\frac{\mu\,\Qa_{0,\ell}}{\mu\,\Qa_{0,\ell}(1)}
  \implies \Phi_{0,\ell}(\eta_0)=\QQ_\ell\andd\Phi_{0,\ell}(\mu)(f_{[\ell]})=\phi^\ell(\mu)(f).
\end{equation}

For a function $f$
on $E_\ell$ and an integer $p\ge0$, the function $f_{[p,p+\ell]}$ of
Section~\ref{sub:path} only depends on the window $[p,p+\ell]$ of the
path. By the Markov property, we have \cite[eq.~(53) and the display after it]{DMsharp}
\begin{equation}\label{eq:QQ-window}
  \QQ_{p+\ell}\big(f_{[p,p+\ell]}\big)=\Phi_{0,\ell}(\eta_p)(f).
\end{equation}
In words, the window $[p,p+\ell]$ of $\QQ_{p+\ell}$ is the path measure of length $\ell$
started from $\eta_p$.

\subsection{Assumptions and the ground state}\label{sec:assumptions}

We work under the assumptions of \cite[Section~3.1]{DMsharp}, with the same
numbering. The only difference is that \ref{A:mom}$_{m}$ below is \ref{A:mom}$_{m,1}$ in \cite{DMsharp}. Sufficient conditions on $G$ for these assumptions to hold when $P$ is a Gaussian mutation are given in \cite[Section~7]{DMsharp}, where it is shown, for instance, that they hold for coupled harmonic
oscillators and for quartic and double-well potentials with a guiding
function. 

\begin{definition}\label{def:QLyap}
A function $U\in\mathcal C_\infty(E)$ is called a \emph{$Q$-Lyapunov
function} if:
\begin{enumerate}[label=(\roman*)]
  \item There exist $\epsilon_U\in[0,1)$ and $c_U<\infty$ such that
        $P(U)\le\epsilon_UU+c_U$;
  \item We have $Q(U)/U\le\Theta_U$ for some $\Theta_U\in\mathcal C_0(E)$;
  \item There exists a compact set $\Lambda_U\subset E$ such that, for all
        $x,y\in E$,
        \[
          \big(G(x)-G(y)\big)
          \big(\ind_{E\setminus\Lambda_U}(x)\,U(x)-\ind_{E\setminus\Lambda_U}(y)\,U(y)\big)\le0 .
        \]
\end{enumerate}
For such a function we fix $\epsilon_U,c_U,\Lambda_U$ once and for all, and
we set
\begin{equation}\label{eq:def-aU}
  a_U:=\frac{\epsilon_U\sup_{\Lambda_U}U+c_U}{1-\epsilon_U}.
\end{equation}
\end{definition}

\subsubsection{Lyapunov condition}

Our first assumption is the following.

\begin{assumption}[Lyapunov structure]\label{A:lyap}
There exists a $Q$-Lyapunov function, and we have $P(x,dy)=p(x,y)\,\nu(dy)$ for some
non-zero Radon measure $\nu$ on $E$ and some measurable function $p$ such that,
for every non-empty compact set $\Lambda\subset E$,
\[
  0<\inf_{\Lambda\times\Lambda}p\le\sup_{\Lambda\times\Lambda}p<\infty .
\]
\end{assumption}

Throughout the article, $V$ denotes a fixed $Q$-Lyapunov function, with the
constants $\epsilon_V,c_V,\Lambda_V$ of Definition~\ref{def:QLyap} and $a_V$ of \eqref{eq:def-aU}, and we fix
$r_1\ge1$ such that $\nu(\{V\le r\})>0$ for all $r\ge r_1$.

\subsubsection{Ground state}\label{sub:ground}

 Under \ref{A:lyap} and the Feller property of $P$, $Q$ has a leading eigen-triple
$(\lambda,\eta_\infty,h)$ \cite[Lemma~3.2]{DMsharp}. It consists of a leading
eigenvalue $\lambda>0$, a quasi-invariant probability measure $\eta_\infty\in\PV$
and a strictly positive ground state $h\in\BV$ with $\inf_{\{V\le r\}}h>0$. They satisfy
\begin{align}\label{eq:eigen}
  Q(h)=\lambda\,h,\qquad \eta_\infty Q=\lambda\,\eta_\infty
  \andd \eta_\infty(h)=1 .
\end{align}
In particular, observe that
\begin{align*}
\phi(\eta_\infty)=\eta_\infty\qquad\text{ and} \qquad
 \lambda=\eta_\infty(G)
\end{align*} 
and that, for any $l\geq 0$,
\begin{equation}\label{eq:eta_inftyH}
  H_l:=\frac{Q^l(1)}{\lambda^l} 
  \implies \eta_\infty(H_l)=1.
\end{equation}

Our second  assumption is a lower bound on the ground state $h$, expressed in terms of the Lyapunov function $V$.

\begin{assumption}[Ground state]\label{A:ground}
There exist $\kappa>0$ and $c_h>0$ such that $h\ge c_h\,V^{-\kappa}$ on $E$.
\end{assumption}

The function $h$ is usually not explicit, and we refer to  \cite[Section~3.1]{DMsharp} for verifiable sufficient conditions under which Assumption~\ref{A:ground} holds. For instance, by \cite[Proposition~3.4]{DMsharp}, Assumption~\ref{A:ground} is met if, for some constants $r_0\ge r_1$ and $c>0$, we have for all $x\in E$
\[
  G(x)\,\inf_{y\in\{V\le r_0\}}p(x,y)\ \ge\ c\,V(x)^{-\kappa}.
\]

As mentioned in Section \ref{sub:intro},  the
eigen-triple $(\lambda,\eta_\infty,h)$ is given by the long time behaviour of the Feynman--Kac
measures. Notably,  under Assumption~\ref{A:ground},
\begin{equation}\label{eq:eta_conv}
  \eta_n\,\, \xrightarrow[n\to\infty]{\text{lem.~\ref{lem:stability}}}\,\,\eta_\infty\implies 
  \eta_n(G)=\frac{\gamma_{n+1}(1)}{\gamma_n(1)} \,\, \xrightarrow[n\to\infty]{ }\,\,\lambda=\eta_\infty(G) 
\end{equation}
where the convergence as $n\rightarrow \infty$ is exponentially fast
\cite{ArnaudonDelMoralOuhabaz2023,DMsharp,DelMoralHortonJasra2023}. In
addition, the normalised potentials $H_l$ are such that
\begin{equation}\label{eq:defH}
  H_l\,\, \xrightarrow[l\to\infty]{\text{lem.~\ref{lem:gap}}}\,\, h .
\end{equation}

\subsubsection{Moment condition}

Our last assumption is a moment condition on the initial distribution and on $P$.

\begin{assumption}[Moments]\label{A:mom}
Let $m\ge2$. We say that Assumption~\ref{A:mom}$_{m}$ holds
if there exists a $Q$-Lyapunov function $\bar V$ such that
\[
  V^{2m}\le\bar V\andd \eta_0(V)\vee\eta_0(\bar V)<\infty .
\]
\end{assumption}

This assumption is mainly a choice of Lyapunov function: if
$V_0$ is a $Q$-Lyapunov function and $\iota\ge1$, then $V_0^{1/\iota}$ is a
$Q$-Lyapunov function \cite[Proposition~3.8(i)]{DMsharp}; in particular, if
$\eta_0(V_0)<\infty$, then Assumption~\ref{A:mom}$_{m}$ holds with
$V:=V_0^{1/(2m)}$ and $\bar V:=V_0$. Under \ref{A:mom}$_{m}$, we have
\begin{equation}\label{def-upsilon}
 1\le\eta_0(V)\le \eta_0(\bar V).
\end{equation}

\subsection{The $h$-process and the spectrum of $Q$}\label{sec:review-h}

The stationary $h$-process is the stationary
Markov chain $(X^h_n)_{n\ge0}$ on $E$ with transition
\begin{equation}\label{eq:def-Ph}
  P^h(x,dy):=\frac{Q(x,dy)\,h(y)}{\lambda\,h(x)} 
\end{equation}
and invariant  distribution
\[
  \pi_h(dx):=h(x)\,\eta_\infty(dx)=\psi_h(\eta_\infty)(dx).
\]
Note that, by \eqref{eq:eigen}, we have $Q(h)=\lambda\,h$ and $\eta_\infty Q=\lambda\eta_\infty$,  and thus $P^h$ is indeed a Markov kernel and $ \pi_h$ is indeed
  invariant for $P^h$.

For any $\tau\ge0$,  we let  $\PP^h_{\tau}$ denote the law of a segment of length $\tau$ of the stationary
$h$-process, that is, for any $f\in\mathcal{B}_b(E_\tau)$,
\begin{equation}\label{eq:def-pij}
  \PP^h_{\tau}(f) =\E\big(f(X^h_0,\ldots,X^h_\tau)\big)
  =\lambda^{-\tau}\,\eta_\infty\,\Qa_{0,\tau}\big(f\,h_{[\tau]}\big)
\end{equation}
where
\[
  (f\,h_{[\tau]})(x_0,\ldots,x_\tau):=f(x_0,\ldots,x_\tau)\,h(x_\tau).
\]
For any $f,g\in\mathcal{B}_b(E)$, the time-lagged covariances of the
stationary $h$-process are given by
\begin{equation}\label{eq:def-Ch}
  \Ch_\tau(f,g):=\E\big(f(X^h_0)\,g(X^h_\tau)\big)-\pi_h(f)\,\pi_h(g)
  =\PP^h_{\tau}\big(f_{[0]}\,g_{[\tau]}\big)-\pi_h(f)\,\pi_h(g).
\end{equation}
These time-lagged covariances $\Ch_\tau(f,g)$ determine the spectrum of $P^h$. Since this operator is conjugate to $\lambda^{-1}Q$ through the
multiplication by $h$, the excited part of the spectrum of $Q$ can be recovered from the spectrum of $P^h$
(see \cite[Section~2.2]{CaffarelDelMoralGerberExcited} for more details).  

The measure $\PP^h_{\tau}$ is unknown, but can be estimated since the stationary $h$-process describes the path measure  $\Phi_{0,\ell}(\eta_\infty)$ far from the end of
$[0,\ell]$, as shown in the next lemma. 

\begin{lemma}\label{lem:h}
Assume that \ref{A:lyap} and \ref{A:ground} hold, and let $\rho>0$ be as in Lemma~\ref{lem:stability}. Then, there exists a  constant $c>0$ such that, for any
integers $k,\tau\ge0$ and $\ell\geq k+\tau$, and any function
$f\in\mathcal B_1(E_\tau)$, we have
\begin{equation}\label{eq:bias-end}
  \big|\Phi_{0,\ell}(\eta_\infty)\big(f_{[k,k+\tau]}\big)-\PP^h_{\tau}(f)\big|
  \le c\,e^{-\rho (\ell-k-\tau)}.
\end{equation}
\end{lemma}
\begin{proof}
The proof of the lemma is given in Appendix~\ref{sec:proof-lem-h}.
\end{proof}

\begin{remark}[Pure and mixed distributions]\label{rem:pure-mixed}
By Lemma~\ref{lem:h}, the position of the functional in the windows
determines the estimated distribution. Functionals of the terminal
coordinate of the windows estimate $\eta_\infty$. Functionals of
coordinates far from the end of the windows estimate the invariant
distribution $\pi_h$ of the $h$-process. Consider the importance sampled
Feynman--Kac model of a Schr\"odinger operator with ground state
$\varphi_0$ and trial function $\psi_T$. Then $\eta_\infty\propto\psi_T\,\varphi_0$
is the \emph{mixed} distribution of quantum Monte Carlo, and
$\pi_h\propto\varphi_0^2$ is the \emph{pure} distribution
\cite{BarnettReynoldsLester1991}.
\end{remark}

\section{Mean field particle interpretations}\label{sec:setting}

This section describes  nonlinear Markov interpretations of the
Feynman--Kac flows and the corresponding mean field particle models  which, borrowing the  Diffusion Monte Carlo terminology,    rely on a cloud of $N$ walkers. In this section, we also introduce the forward walking and
lagged particle measures, which estimate the path measures $\Phi_{0,\ell}(\eta_\infty)$ and are both built from windows of the genealogical tree of the walkers, defined below.

\subsection{Nonlinear Markov interpretations}\label{sec:McKean}

The flow $\eta_n$ can be written in the form
\begin{equation}\label{eq:McKean-flow}
  \eta_{n+1}=\eta_nK_{\eta_n}\with K_\eta:=S_\eta P,
\end{equation}
for any Markov transitions $S_\eta$,
indexed by the probability measures $\eta$ on $E$, such that
\begin{equation}\label{eq:McKean}
  \eta S_\eta=\psi_G(\eta)\qquad\text{for every probability measure }\eta .
\end{equation}
Such a collection is called a McKean interpretation of the flow
(see \cite[Section~2.5.3]{DelMoral2004} and \cite[Section~1.2.1]{DelMoral2013}). The
measures $\eta_n$ are then the laws of a nonlinear Markov chain which alternates a
selection step, with transition $S_{\eta_n}$, and a mutation step, with
transition $P$.

In this article, we restrict our attention to McKean interpretations   of the form
\begin{equation}\label{eq:acceptance}
  S_\eta(x,dy)=a_\eta(x)\,\delta_x(dy)+\big(1-a_\eta(x)\big)\,\psi_{b_\eta}(\eta)(dy),
\end{equation}
for some measurable functions $a_\eta:E\to[0,1]$ and $b_\eta\ge0$ such that
\eqref{eq:McKean} reads
\begin{equation}\label{eq:acceptance-density}
  a_\eta+\eta(1-a_\eta)\,{b_\eta}/{\eta(b_\eta)}={G}/{\eta(G)}
  \qquad\eta\text{-almost everywhere}.
\end{equation}
The main examples of transitions $S_\eta$ of this type are the acceptance--rejection selections
\cite[Section~2.4]{CDM2024}, where
\[
  a_\eta=\epsilon(\eta)\,G\andd b_\eta=G\with\epsilon(\eta)\,G\le1.
\]
They contain as particular cases the multinomial selection ($\epsilon=0$) and the selection with
geometric killing used in DMC. Another example is the maximal coupling selection
\cite[Section~5.1]{CaffarelDelMoralGerberExcited}, where
\[
  a_\eta=1\wedge\frac{G}{\eta(G)}\andd b_\eta=\big(G-\eta(G)\big)_+ .
\]

The nonlinear Markov interpretation of the path
measures is the same construction with the historical process. For a
probability measure $\mu_n$ on $E_n$ with terminal marginal $\eta$, we set
\begin{equation}\label{eq:path-selection}
  \Sa_{n,\mu_n}(\bfx_n,d\mathbf y_n):=a_\eta(x_n)\,\delta_{\bfx_n}(d\mathbf y_n)
  +\big(1-a_\eta(x_n)\big)\,\psi_{b_\eta\circ\pi_n}(\mu_n)(d\mathbf y_n),
\end{equation}
where $\pi_n(\bfx_n):=x_n$ is the terminal state. Since the functions in
\eqref{eq:acceptance-density} only depend on the terminal states, we have
\[
  \mu_n\Sa_{n,\mu_n}=\psi_{\Ga_n}(\mu_n)
  \implies \mu_n\Sa_{n,\mu_n}\Pa_{n+1}=\Phi_{n+1}(\mu_n).
\]
The probability of replacing a
path by another one only depends on their terminal states, and the
dependence on $\mu_n$ is only through its terminal marginal.

\subsection{Mean field particle models}\label{sec:particles}

\subsubsection{The walkers}\label{ssec:walkers}

The mean field particle model with $N$ walkers
associated with a McKean interpretation is the Markov chain
$\xi_n=(\xi^{i}_n)_{1\le i\le N}\in E^N$ obtained by replacing, in the two
steps of the nonlinear chain, the law $\eta_n$ by the occupation measure
\[
  \eta^N_n:=\frac1N\sum_{i=1}^N\delta_{\xi^i_n}
\]
of the walkers. The walkers $\xi^1_0,\ldots,\xi^N_0$ are i.i.d.\ with law $\eta_0$. The
transition from $\xi_n$ to $\xi_{n+1}$ is made in two steps:
\[
  \xi_n\ \xrightarrow{\ \text{selection}\ }\ \widehat\xi_n\
  \xrightarrow{\ \text{mutation}\ }\ \xi_{n+1}.
\]
Given $\xi_n$, the selected walkers $\widehat\xi^i_n$ are conditionally
independent with laws $S_{\eta^N_n}(\xi^i_n,\cdot)$. Given $\widehat\xi_n$,
the walkers $\xi^i_{n+1}$ are conditionally independent with laws
$P(\widehat\xi^i_n,\cdot)$. Observe that, given $\xi_n$, the walkers $\xi^i_{n+1}$ are
conditionally independent with laws $\delta_{\xi^i_n}K_{\eta^N_n}$. 

In what follows, we let
$\Ta_n:=\sigma(\xi_0,\ldots,\xi_n)$, with $\Ta_{-1}$ trivial, and we use the
convention $\phi(\eta^N_{-1}):=\eta_0$. In this notation, for every $k\ge0$, conditionally on
$\Ta_{k-1}$, the $\xi_k^i$ are independent and we have
\begin{equation}\label{eq:defmu}
  \eta^N_{k-1}K_{\eta^N_{k-1}}=\phi(\eta^N_{k-1}).
\end{equation}
As in \cite{DMsharp}, the estimates presented in this work only use the conditional
independence of the walkers and \eqref{eq:defmu}. As a result, they apply to every McKean
interpretation, and to every filtration containing $\Ta_n$ for which these two
properties hold.

Diffusion Monte Carlo approximates the measures $\eta_n$ by the
occupation measures $\eta^N_n$ of the walkers and, mimicking the product
formula \eqref{eq:gamma-product}, the unnormalised measures by
\begin{equation}\label{eq:def-gammaN}
  \gamma^N_n(f):=\eta^N_n(f)\prod_{0\le q<n}\eta^N_q(G).
\end{equation}

\subsubsection{Unbiased particle measures}\label{ssec:unbiased}

The particle measures
\eqref{eq:def-gammaN} are unbiased, $\E(\gamma^N_n(f))=\gamma_n(f)$, and more
precisely, for all measurable functions $f\geq 0$ and all $0\le p\le n$, we have
\begin{equation}\label{eq:gamma-unbiased}
  \E\big(\gamma^N_n(f)\,\big|\,\Ta_p\big)=\gamma^N_pQ^{n-p}(f).
\end{equation}
This property of the measures $\gamma^N_n$ follows from \cite[Lemmas~5.3 and~5.4]{DelMoral1996} and the monotone convergence theorem.

The unnormalised
particle measures started at time $p$ are defined for $0\le p\le n$ by
\begin{equation}\label{eq:def-gammaNpn}
\begin{array}{l}
 \displaystyle \gamma^N_{p,n}(f):=\frac{\gamma^N_n(1)}{\gamma^N_p(1)}~\eta^N_n(f)
  =\eta^N_n(f)~\prod_{p\le q<n}\eta^N_q(G)\Longrightarrow \gamma^N_{p,n}(1)=\prod_{p\le q<n}\eta^N_q(G).
\end{array}\end{equation}
Dividing \eqref{eq:gamma-unbiased} by the $\Ta_p$-measurable quantity
$\gamma^N_p(1)$, it follows that these particle measures are conditionally unbiased. Hence, for any $0\le p\le n$ and every measurable $f\ge0$ on $E$,
\begin{equation}\label{eq:unbiased-q}
  \E\big(\gamma^N_{p,n}(f)\,\big|\,\Ta_p\big)=\eta^N_p\big(Q^{n-p}(f)\big)\in[0,\infty].
\end{equation}

We remind the reader that, on the other hand, the normalised measures $\eta^N_n$ are biased (with a bias of order $1/N$). 

\subsubsection{The genealogical tree}\label{ssec:genealogy}

The genealogical tree model is the mean
field particle model of the nonlinear Markov interpretation of the path
measures, that is the same model as above but applied on  the historical process
(see \cite[Chapter~3]{DelMoral2004} and \cite[Chapter~15]{DelMoral2013},
\cite{DelMoralMiclo2001}). More precisely,  the particles are paths, the selection step acts on
paths according to the potential evaluated at their terminal states, and the
mutation step extends each selected path by a $P$-move of its terminal state.
In this particle model, the particles at time $n$ are the ancestral lines
\[
  \zeta^i_n:=\big(\xi^i_{0,n},\xi^i_{1,n},\ldots,\xi^i_{n,n}\big)\in E_n
\]
of the walkers $\xi^i_n:=\xi^i_{n,n}$, $1\le i\le N$, alive at time $n$, where for $q\le n$  the
state $\xi^i_{q,n}$ is the position at time $q$ of the ancestor of the walker
$\xi^i_n$. Their occupation measures
\[
  \QQ^N_n:=\frac1N\sum_{i=1}^N\delta_{\zeta^i_n}
\]
approximate the path measures $\QQ_n$, and have terminal time marginal
$\eta^N_n$.
The $\zeta^i_0$ are i.i.d.\ with law $\eta_0$, and the transition is again made
in two steps. Given the paths up to time $n$, the selected paths
$\widehat\zeta^i_n$ are conditionally independent with laws
$\Sa_{n,\QQ^N_n}(\zeta^i_n,\cdot)$ defined in \eqref{eq:path-selection}.
Each selected path is then extended by an elementary move of its terminal state,
\[
  \zeta^i_{n+1}=\big(\widehat\zeta^i_n,\xi^i_{n+1}\big)
  \with
  \xi^i_{n+1}\sim P\big(\widehat\xi^i_{n,n},\cdot\big),
\]
where $\widehat\xi^i_{n,n}$ is the terminal state of $\widehat\zeta^i_n$. Since the
selection \eqref{eq:path-selection} only depends on the terminal states, the
terminal states form the particle model of the walkers described above, with
the same McKean interpretation. We let $$\La_n:=\sigma(\zeta^i_q,\ 1\le i\le N,\ q\le n)\supset\Ta_n
$$ 
 and, for genealogical trees, the results on the walkers are used with
$\La_n$ in place of $\Ta_n$.

\subsubsection{Window measures}\label{ssec:windows}

We define the \emph{window measures} as the occupation measures of the ancestral
lines, over a time window $[p,n]$, of the walkers alive at time $n$. Formally, for
$0\le p\le n$, the window measure is the probability measure  on $E_{n-p}$ defined by
\begin{equation}\label{eq:def-window}
  \QQ^N_{p,n}
  :=\frac1N\sum_{i=1}^N\delta_{\zeta^i_{p,n}}
  \with
  \zeta^i_{p,n}:=\big(\xi^i_{p,n},\xi^i_{p+1,n},\ldots,\xi^i_{n,n}\big),
\end{equation}
so that $\QQ^N_{0,n}=\QQ^N_n$ and $\QQ^N_{n,n}=\eta^N_n$.  In this work, we only use windows
of a fixed length $\ell\geq 0$, that is $n=p+\ell$. In this context,  $\QQ^N_{p,p+\ell}(f_{[\ell]})=\eta^N_{p+\ell}(f)$ is the occupation measure of the walkers at time $p+\ell$  while
\[
  \QQ^N_{p,p+\ell}(f_{[0]})=\frac1N\sum_{i=1}^Nf(\xi^i_{p,p+\ell})
\]
is the occupation measure  of the walkers' ancestors at depth $\ell$.  We also note that, with the window functions
of Section~\ref{sec:fk}, the equality \eqref{eq:QQ-window} gives, for any function $f\in\mathcal{B}_b(E_\ell)$,
\begin{equation}\label{eq:lim-window}
  \QQ^N_{p,p+\ell}(f)=\QQ^N_{p+\ell}(f_{[p,p+\ell]})
  \xrightarrow[N\to\infty]{}
  \QQ_{p+\ell}(f_{[p,p+\ell]})=\Phi_{0,\ell}(\eta_p)(f).
\end{equation}

We also define the \emph{unnormalised window measures} 
\begin{equation}\label{eq:def-GammaNpn}
  \Gamma^N_{p,n}:=\gamma^N_{p,n}(1)\;\QQ^N_{p,n} 
\end{equation}
and observe that, by \eqref{eq:gamma-product}, 
\begin{equation}\label{Gamma1etaQ}
  \gamma^N_{p,p+\ell}(1)=\frac{\gamma^N_{p+\ell}(1)}{\gamma^N_p(1)}
  \xrightarrow[N\to\infty]{}
  \frac{\gamma_{p+\ell}(1)}{\gamma_p(1)}=\eta_p\big(Q^\ell(1)\big).
\end{equation}

Lastly, for what follows it is useful to note that, for $0\le k\le\ell$ and
$F\in\mathcal B_{[k,\ell]}$, the quantity
$\QQ^N_{p,p+\ell}(F)$ only involves the ancestral lines over
the time interval $[p+k,p+\ell]$, of length $\ell-k$, which we call the depth of the functional $F$.

\subsection{Window particle measures}
 
\subsubsection{Definition of the particle measures}\label{sec:review-estimators}

Let $\ell\geq 0$ be an integer. To introduce the two particle measures of interest in a single framework, for $\ell_0\in\{0,\ell\}$ we consider the probability measures on $E_\ell$ defined by
\begin{equation}\label{eq:def-lagged}
  \widehat\Phi^{(\ell_0,n,N)}_{0,\ell} 
  :=\frac{\sum_{0\le p<n}\gamma^N_{p+\ell_0,p+\ell}(1)~\QQ^N_{p,p+\ell} }
         {\sum_{0\le p<n}\gamma^N_{p+\ell_0,p+\ell}(1)}.
\end{equation}
These measures are built on time windows of length $\ell$ of the genealogical tree.

For any $n,N\geq 1$, the \emph{forward walking particle measures} are defined by
\begin{equation}\label{eq:def-fw}
  \overline{\QQ}^{\,(n,N)}_{0,\ell}:=\widehat\Phi^{(\ell,n,N)}_{0,\ell}=\frac1n\sum_{0\le p<n}\QQ^N_{p,p+\ell}.
\end{equation}
The second equality follows from $\gamma^N_{p+\ell,p+\ell}(1)=1$. These measures are thus the Ces\`aro averages of the window measures $\QQ^N_{p,p+\ell}$. In the physics literature, they are called forward walking estimators. In particular, for any function $f\in\mathcal{B}_b(E)$, we have
\begin{align}\label{eq:mean_eta^N}
  \overline{\QQ}^{\,(n,N)}_{0,\ell}(f_{[\ell]})=\frac1n\sum_{0\le p<n}\eta^N_{p+\ell}(f).
\end{align}

For any $n,N\geq 1$, the \emph{lagged particle measures} are defined by
\begin{equation}\label{eq:def-WW}
  \WW^{(n,N)}_{0,\ell}:=\widehat\Phi^{(0,n,N)}_{0,\ell}.
\end{equation}
For  any function $f\in\mathcal{B}_b(E)$, we have
 \begin{align*}
  \WW^{(n,N)}_{0,\ell}(f_{[\ell]})=\frac{\sum_{0\le p<n}\gamma^N_{p,p+\ell}(1)~\eta^N_{p+\ell}(f) }
         {\sum_{0\le p<n}\gamma^N_{p,p+\ell}(1)}
 \end{align*}
 which is the estimator of $\eta_\infty(f)$ studied, under the name of lagged estimator, in \cite{AwadelkarimCaffarelDelMoralJasra2025}. The measure   $\WW^{(n,N)}_{0,\ell}$ is the extension of this estimator to the ancestral lines of
        \cite[Section~5.3]{CaffarelDelMoralGerberExcited}.

\subsubsection{Informal justification}   
        
Let $F\in\mathcal{B}_b(E_\ell)$, $n\ge1$, $\ell\ge0$ and $\ell_0\in\{0,\ell\}$ be fixed in what follows. By \eqref{eq:lim-window}, and by \eqref{Gamma1etaQ} with $(p+\ell_0,\ell-\ell_0)$ in
place of $(p,\ell)$, we have
\begin{equation}\label{eq:def-lagged2}
  \widehat\Phi^{(\ell_0,n,N)}_{0,\ell}(F)
  \,\, \xrightarrow[N\to\infty]{}\,\,
  \Phi^{(\ell_0,n)}_{0,\ell}(F):=\sum_{0\le p<n}~\frac{\eta_{p+\ell_0}\big(Q^{\ell-\ell_0}(1)\big)}
         {\sum_{0\le q<n}\eta_{q+\ell_0}\big(Q^{\ell-\ell_0}(1)\big)}~\Phi_{0,\ell}(\eta_p)(F) .
\end{equation}
On the other hand, $\eta_n\rightarrow\eta_\infty$ as $n\rightarrow\infty$ by \eqref{eq:eta_conv}. By the Ces\`aro lemma, we thus have
\begin{equation}\label{eq:def-lagged3}
\Phi^{(\ell_0,n)}_{0,\ell}(F)\,\, \xrightarrow[n\to\infty]{} \Phi_{0,\ell}(\eta_\infty)(F).
\end{equation}
Combining \eqref{eq:def-lagged2} and \eqref{eq:def-lagged3} yields
\begin{align*}
 \widehat\Phi^{(\ell_0,n,N)}_{0,\ell}(F)
  \,\, \xrightarrow[N\to\infty]{}\,\,\Phi^{(\ell_0,n)}_{0,\ell}(F)\,\, \xrightarrow[n\to\infty]{} \Phi_{0,\ell}(\eta_\infty)(F)
\end{align*}
so that, for $\ell_0\in\{0,\ell\}$, the measure $\widehat\Phi^{(\ell_0,n,N)}_{0,\ell}$ is indeed an estimator of the path measure $\Phi_{0,\ell}(\eta_\infty)$.

For a fixed time horizon $n$, however, the limit $\Phi^{(\ell_0,n)}_{0,\ell}$ as $N\rightarrow\infty$ of the estimator $\widehat\Phi^{(\ell_0,n,N)}_{0,\ell}$ depends on $\ell_0\in\{0,\ell\}$. For the forward walking particle measures ($\ell_0=\ell$), the weights in \eqref{eq:def-lagged2} are equal to $1/n$, and thus
\begin{equation}\label{eq:lim-fw}
  \overline{\QQ}^{\,(n,N)}_{0,\ell} \,\, \xrightarrow[N\to\infty]{}\,\,
           \frac1n\sum_{0\le p<n}\Phi_{0,\ell}(\eta_p).
\end{equation}
For the lagged particle measures ($\ell_0=0$), the limit is the Feynman--Kac path measure of length
$\ell$ started from the average of the flow
\[
  \overline\eta_n:=\frac{1}{n}\sum_{0\leq p<n}\eta_p.
\]
Indeed, by the definition \eqref{eq:def-QQnu}, for every $0\le p<n$ we have
\[
  \eta_p\,\Qa_{0,\ell}(F)=\eta_p\big(Q^\ell(1)\big)\,\Phi_{0,\ell}(\eta_p)(F).
\]
Since $\mu\mapsto\mu\,\Qa_{0,\ell}$ is linear, we obtain
\begin{equation}\label{eq:Phi-mixture}
  \Phi_{0,\ell}(\overline\eta_n)(F)=\sum_{0\le p<n}\frac{\eta_p\big(Q^\ell(1)\big)}
  {\sum_{0\le q<n}\eta_q\big(Q^\ell(1)\big)}~\Phi_{0,\ell}(\eta_p)(F).
\end{equation}
Comparing with \eqref{eq:def-lagged2} for $\ell_0=0$, we conclude that
\begin{align}\label{eq:eta_bar}
 \Phi^{(0,n)}_{0,\ell}=\Phi_{0,\ell}(\overline\eta_n)
 \implies
 \WW^{(n,N)}_{0,\ell}
  \,\, \xrightarrow[N\to\infty]{}\,\,\Phi_{0,\ell}(\overline\eta_n).
\end{align}

Hence,  as $N\rightarrow\infty$, the  forward walking particle measures converge to the average of the path measures $\Phi_{0,\ell}(\eta_p)$, while the lagged particle measures converge to the path measure started at the average of the marginal measures $\eta_p$. Since averaging and normalising do not commute, these two limits differ at a finite time horizon $n$; however, they are at the same distance from the target distribution $\Phi_{0,\ell}(\eta_\infty)$ (Appendix~\ref{sec:proof-cor-lagged}).

\subsubsection{Role of the weights}\label{sec:comparison}

As discussed above, the two particle measures have the same limit as $n,N\rightarrow\infty$. However,  they differ in the way these limits are approached, in particular when $n$ is large compared to $N$.

To explain this, observe from \eqref{eq:def-fw} that the forward walking particle measure is the average of the \textit{normalised}  window measures $\QQ^N_{p,p+\ell}$. Each of the $\ell$ selection steps of the window creates a bias of order $1/N$, in the sense that
\begin{align}\label{eq:bias_f}
  F\in\mathcal{B}_{[k,\ell]}\implies\E\big(\QQ^N_{p,p+\ell}(F)\big)\approx \E\Big(\Phi_{0,\ell}(\eta_p^N)(F)\Big)+\frac{1+\ell-k}{N}
\end{align}
and these biases are not removed by averaging over the windows. By contrast,  recalling that   $\Gamma^N_{p,p+\ell}=\gamma^N_{p,p+\ell}(1)\,\QQ^N_{p,p+\ell}$, the lagged particle measure can be rewritten as follows
\begin{equation}\label{eq:rewrite}
\begin{split}
  \WW^{(n,N)}_{0,\ell}=
  &\frac{\frac{1}{n}\sum_{0\le p<n}\Gamma^N_{p,p+\ell}}{\frac{1}{n}\sum_{0\le p<n}\gamma^N_{p,p+\ell}(1)}.
\end{split}
\end{equation}
The numerator in \eqref{eq:rewrite} is the average  of the unnormalised measures $\Gamma^N_{p,p+\ell}=\gamma^N_{p,p+\ell}(1)\,\QQ^N_{p,p+\ell}$, which are conditionally unbiased (Lemma~\ref{lem:telescope}(ii)), that is
\[
  \E\big(\Gamma^N_{p,p+\ell}(F)\,\big|\,\La_p\big)=\eta^N_p\,\Qa_{0,\ell}(F)\implies  \E\big(\Gamma^N_{p,p+\ell}(F)\big)=\E\big(\eta^N_p\,\Qa_{0,\ell}(F)\big).
\]
Let $F\in\mathcal B_{[k,\ell]}$. Since $F$ does not depend on the first $k$
coordinates, the Markov property gives $\Qa_{0,\ell}(F)=Q^k(g_F)$ for some
function $g_F$ on $E$. After centring, the exponential stability of $Q$
thus yields a factor $e^{-\rho k}$. More precisely, we show that
\begin{align*}
\E ( \eta^N_p)-\eta_p\overset{\text{Prop.~\ref{ta:cor-bias}}}{\approx}\frac{1}{N}\quad\text{ and }\quad  \|\Qa_{0,\ell}(F-c_F)\|_V \overset{\eqref{eq:Q0l-centred}}{\lesssim} e^{-\rho k}\quad\text{(with $c_F:=\Phi_{0,\ell}(\overline\eta_n)(F)$)} 
\end{align*}
and thus
\begin{align}\label{eq:bias_l}
\E\big(\eta^N_p\,\Qa_{0,\ell}(F)\big)=\eta_p\,\Qa_{0,\ell}(F)+\E\Big((\eta^N_p-\eta_p)\Qa_{0,\ell}(F)\Big)\approx \eta_p\,\Qa_{0,\ell}(F)+\frac{e^{-\rho k}}{N}.
\end{align}

By \eqref{eq:bias_f}, the finite-$N$ bias of the forward walking particle measure increases linearly with the depth $\ell-k$ of the functional $F$. By \eqref{eq:bias_l}, the finite-$N$ bias of the lagged particle measure decreases exponentially fast with $k$. Hence, for a given depth $\ell-k$, it decreases exponentially fast with $\ell$, and it can be small even for a small number of walkers $N$. 
On the other hand,  increasing $\ell$ increases the fluctuations of the products of the $\ell$ empirical mean potentials that form the normalising constant of the weights. As a result, the convergence behaviour of the 
lagged
particle measure in the regime where $N$ is fixed and $n\rightarrow\infty$ deteriorates as $\ell$ increases. The impact of the parameters $(\ell,n,N)$ on the approximation errors of the two particle measures    is studied precisely in the next section.

For given parameters $N$ and $\ell$, in the regime where $n$ is large the term of size $1/N$ appearing in \eqref{eq:bias_f} and \eqref{eq:bias_l} is eventually the main source of error of the two particle measures for estimating $\Phi_{0,\ell}(\eta_\infty)$. Consequently, from the above discussion, the estimation error of the 
lagged particle measure is expected to be smaller than that of the forward walking particle measure in the regime where $N$ is small and $n$ is sufficiently  large compared to $\ell$. The next section makes this precise.

\section{Properties of the particle measures}\label{sec:results}

In what follows, $c$ denotes a finite positive constant whose value may change from
line to line, but which only depends on the model $(P,G,\nu,V,\bar V)$
and on the constants appearing in the assumptions. Importantly, the constant $c$ does not depend on the time parameters $n$ and $p$, on the
number $N$ of walkers, nor on the initial distribution $\eta_0$. Nor does it depend on the length
$\ell$ of the windows, on the positions $k,\tau,\ell-k$ in the windows, on the choice $\ell_0\in\{0,\ell\}$ of the particle measure, on the McKean interpretation or on the test function. For a parameter $a$, we let $c_a$
denote such a constant that also depends on $a$. The influence of
$\eta_0$ is always written explicitly.

Throughout this section, we let $\rho>0$ be the
exponential stability rate of Lemma~\ref{lem:stability}, $\kappa>0$ be as in Assumption \ref{A:ground}, and, under Assumption~\ref{A:mom}$_{m}$, we let $\bar V$ be  the function of the moment assumption
in force. We also fix $0\le k\le\ell$ and $F\in\mathcal B_{[k,\ell]}$. Thus $F$ has depth $\ell-k$ and does not depend on the first $k$ coordinates. As in Section~\ref{sec:comparison}, this is the origin of the factors $e^{-\rho k}$ below.

\subsection{Uniform-in-time \texorpdfstring{$\L_m$}{Lm} estimates}\label{sec:results-lagged}

We start with a lemma that controls the finite $n$ bias of the limiting distributions $\Phi^{(\ell_0,n)}_{0,\ell}$, as $N\rightarrow\infty$, of the particle measures.
\begin{lemma}\label{lem:mixture0}
Assume that \ref{A:lyap} holds, that \ref{A:ground} holds for some $\kappa>0$, and that $\eta_0\in\PV$. Then, for any
 $\ell_0\in\{0,\ell\}$, any $n\ge1$, any $0\le k\le\ell$, and any function $F\in\mathcal B_{[k,\ell]}$, we have
\begin{equation}\label{eq:bias-mixture}
  \big|\Phi^{(\ell_0,n)}_{0,\ell}(F)-\Phi_{0,\ell}(\eta_\infty)(F)\big|
  \le c\,\eta_0(V)^{5+3\kappa}\,\frac{e^{-\rho k}}{n}.
\end{equation}
\end{lemma}
\begin{proof}
The proof is given in Appendix~\ref{sec:proof-cor-lagged}.
\end{proof}

Theorems~\ref{thm:lagged-Lm} and~\ref{ta:thm-lagged-20} below state bounds for the $\L_m$-error
\begin{align*}
\norm{\widehat\Phi^{(\ell_0,n,N)}_{0,\ell}(F)-\Phi^{(\ell_0,n)}_{0,\ell}(F)}_{\L_m}
\end{align*}
which are  expressed in terms of the parameters $(n,N,\ell,k)$, for both the forward walking particle measures ($\ell_0=\ell$) and the lagged particle measures ($\ell_0=0$). By Lemma~\ref{lem:h} and Lemma~\ref{lem:mixture0}, these bounds provide non-asymptotic guarantees for the estimation of the path measure  $\Phi_{0,\ell}(\eta_\infty)$ 
as well as for the estimation of $\PP^h_{\tau}$, the law of a segment of length $\tau$ of the stationary $h$-process. Indeed,  Lemma~\ref{lem:mixture0} gives 
\begin{align*}
\norm{\widehat\Phi^{(\ell_0,n,N)}_{0,\ell}(F)-\Phi_{0,\ell}(\eta_\infty)(F)}_{\L_m}\leq   \norm{\widehat\Phi^{(\ell_0,n,N)}_{0,\ell}(F)-\Phi^{(\ell_0,n)}_{0,\ell}(F)}_{\L_m}+ c\,\eta_0(V)^{5+3\kappa}\,\frac{e^{-\rho k}}{n} 
\end{align*}
and, combining this inequality with Lemma \ref{lem:h}, for $\ell\geq k+\tau$ and $f\in\mathcal B_1(E_\tau)$,
\begin{equation}\label{eq:h-process-error}
\begin{aligned}
\norm{\widehat\Phi^{(\ell_0,n,N)}_{0,\ell}(f_{[k,k+\tau]})-\PP^h_{\tau}(f)}_{\L_m}&\leq   \norm{\widehat\Phi^{(\ell_0,n,N)}_{0,\ell}(f_{[k,k+\tau]})-\Phi^{(\ell_0,n)}_{0,\ell}(f_{[k,k+\tau]})}_{\L_m}\\
&\quad+ c\left(\,\eta_0(V)^{5+3\kappa}\,\frac{e^{-\rho k}}{n}+  e^{-\rho (\ell-k-\tau)}\right).
\end{aligned}
\end{equation}

For any $j\ge0$ and $n,N\ge1$ we let
\begin{equation}\label{ta:def-sigma}
  \sigma_n(j):=\sqrt{(1+j)\,\big(1+j\wedge n\big)}
=\min\left( 1+j ,\ \sqrt{ (n+1)(1+j) }\right).
\end{equation}
The following theorem is the first main result of this article.
\begin{theorem}\label{thm:lagged-Lm}
Let $m\ge2$, assume that \ref{A:lyap} holds, that \ref{A:ground} holds for some $\kappa>0$, and that
$\eta_0(V)<\infty$, and let
\begin{align*}
  \upsilon&:=\eta_0(V),\\
  C_{1,m}&:=c_m\,\upsilon^{\varpi_{1,m}}\quad\text{ with }\quad  \varpi_{1,m}:=\max\big(8+28\,m\kappa+1/m,\ 16\,m^2\kappa\big).
\end{align*}
Then, for any   $\ell_0\in\{0,\ell\}$, any $n,N\geq 1$, any $0\le k\le \ell$, and any function  $F\in\mathcal B_{[k,\ell]}$, we have 
\begin{equation}\label{eq:lagged-Lm}
  \norm{\widehat\Phi^{(\ell_0,n,N)}_{0,\ell}(F)-\Phi^{(\ell_0,n)}_{0,\ell}(F)}_{\L_m}
  \le C_{1,m}\left(\frac{\sigma_{n}(\ell-k)}{\sqrt{n N}}+\frac{1+\ell-(\ell_0\wedge k)}{N}\right).
\end{equation}
In addition, there exists a constant $\rho_m>0$  such that, for any
$n\geq 1$, any $N\geq \ell\,\upsilon^{32m^2\kappa}$, any $0\le k\le\ell$,
and any function $F\in\mathcal B_{[k,\ell]}$, the   lagged particle measures satisfy
\begin{equation}\label{eq:lagged-Lm-refined}
  \norm{\WW^{(n,N)}_{0,\ell}(F)-\Phi_{0,\ell}(\overline\eta_n)(F)}_{\L_m}
  \le C_{2,m}\left(\frac{\sigma_{n}(\ell-k)}{\sqrt{nN}}+\frac{e^{-\rho_m k}}{N}
  +\frac{\sigma_{n}(\ell)^2}{nN}+\frac1{N^2}\right)
\end{equation}
where
\[
  C_{2,m}:=c_m\,\upsilon^{\varpi_{2,m}}\with \varpi_{2,m}:=10+72\,m\kappa+1/m.
\]
\end{theorem}
\begin{proof}
The proof is given in Appendix~\ref{ta:proof-lagged-Lm-main}.
\end{proof}

Theorem~\ref{thm:lagged-Lm} only requires Assumptions \ref{A:lyap} and \ref{A:ground} and the integrability of the Lyapunov
function $V$ with respect to $\eta_0$. However, this result has three drawbacks. First, the exponent $\varpi_{1,m}$ of $\eta_0(V)$ in the constant $C_{1,m}$ grows quadratically with $m$. Second, the lower bound on $N$ required for \eqref{eq:lagged-Lm-refined} increases as $m^2$. Third, the dependence of $\rho_m$ on $m$ in \eqref{eq:lagged-Lm-refined} is unknown.

The condition $N\geq \ell\,\upsilon^{32m^2\kappa}$ ensures that the moments of the weights of the lagged particle measures remain bounded (Lemma~\ref{lem:trunc}). These weights are products of $\ell$ empirical mean potentials, each with fluctuations of order $1/\sqrt N$. It is thus natural that $N$ is at least of order $\ell$. By contrast, we believe that the large exponent of $\upsilon$ is technical. It comes from the lower bound on $h$ used on the localisation events, and from the application of Theorem~\ref{ta:thm-lagged-20} to a small power of $V$.

As shown in the next result, under the additional condition \ref{A:mom}, that is under additional moment conditions on $\eta_0$ and $P$, these three limitations of  Theorem~\ref{thm:lagged-Lm} can be attenuated.

\begin{theorem}\label{ta:thm-lagged-20}
Let  $m\ge2$ and assume that \ref{A:lyap} holds, and that \ref{A:ground} holds for some $\kappa>0$.
\begin{enumerate}[label=(\roman*),leftmargin=*]
\item Assume that \ref{A:mom}$_{2m}$   holds, and let 
\begin{align*}
 C_{3,m}:=c_m\, \eta_0(\bar V)^{\varpi_{3,m}}\quad\text{ with }\quad  \varpi_{3,m}:=\max\big(8+7\kappa+1/m,\ 4m\kappa\big).
 \end{align*}
Then, for
any $\ell_0\in\{0,\ell\}$, any $n,N\geq 1$, any $0\le k\le \ell$, and any
function $F\in\mathcal B_{[k,\ell]}$, we have
\begin{equation}\label{eq:lagged-Lm-A3}
  \norm{\widehat\Phi^{(\ell_0,n,N)}_{0,\ell}(F)-\Phi^{(\ell_0,n)}_{0,\ell}(F)}_{\L_m}
  \le C_{3,m}\left(\frac{\sigma_{n}(\ell-k)}{\sqrt{n N}}+\frac{1+\ell-(\ell_0\wedge k)}{N}\right).
\end{equation}
\item Assume that \ref{A:mom}$_{4m}$ holds, and let
\begin{align*}
 C_{4,m}:=c_m\, \eta_0(\bar V)^{\varpi_{4,m}}\quad\text{ with }\quad  \varpi_{4,m}:=10+9\kappa+1/m.
 \end{align*}
Then, for any $n\geq 1$, any $N\geq \ell\,\eta_0(\bar V)^{4m\kappa}$, any $0\le k\le\ell$, and any   function  $F\in\mathcal B_{[k,\ell]}$, the  lagged particle measures satisfy
\begin{equation}\label{eq:end-refined}
  \hspace{-0.2cm}\norm{\WW^{(n,N)}_{0,\ell}(F)-\Phi_{0,\ell}(\overline\eta_n)(F)}_{\L_m}
  \le C_{4,m}\left(\frac{\sigma_{n}(\ell-k)}{\sqrt{nN}}+\frac{e^{-\rho k}}{N}
  +\frac{\sigma_{n}(\ell)^2}{nN}+\frac1{N^2}\right).
\end{equation}
\end{enumerate}
\end{theorem}
\begin{proof}
The proofs of (i) and (ii) are given in Appendices~\ref{app:proof-thm-i}
and~\ref{ta:proof-lagged-20} respectively.
\end{proof}

Observe that the lower bound on $N$   imposed by the theorem for  \eqref{eq:end-refined}  to hold increases linearly with $m$ (and not as $m^2$, as in Theorem \ref{thm:lagged-Lm}). In addition, the bound \eqref{eq:end-refined} depends on $m$ only through the multiplicative constant $C_{4,m}$.

\subsection{Forward walking and lagged particle measures}\label{sec:results-consequences}

The bounds stated in \eqref{eq:lagged-Lm} and \eqref{eq:lagged-Lm-A3} are smaller for the forward walking particle measures ($\ell_0=\ell$) than for the lagged particle measures ($\ell_0=0$), since their second order term is $(1+\ell-k)/N$ instead of $(1+\ell)/N$. For the forward walking particle measure, the estimate \eqref{eq:lagged-Lm-A3} also holds with the much smaller exponent $\varpi_{5,m}=3+3\kappa+1/m$ of the Lyapunov moment (Proposition~\ref{ta:prop-fw-weighted}(i) in Appendix~\ref{ta:proof-fw}, with $\beta_p=1$). Hence, Lemma~\ref{lem:mixture0} combined with either   Theorem \ref{thm:lagged-Lm} or Theorem~\ref{ta:thm-lagged-20} yields, for any $F\in\mathcal B_{[k,\ell]}$,
\begin{equation}\label{eq:bound_froward}
  \norm{\overline{\QQ}^{\,(n,N)}_{0,\ell}(F)-\Phi_{0,\ell}(\eta_\infty)(F)}_{\L_m}
  \lesssim \frac{\sigma_n(\ell-k)}{\sqrt{n N}}+\frac{1+\ell-k}{N}+\frac{e^{-\rho\, k}}{n}.
\end{equation}
In particular, take $\ell=k=0$ and consider the time average
\[
  \overline\eta_n^N:=\frac1n\sum_{0\leq p<n}\eta_p^N.
\]
For any $n,N\geq 1$ and any function $f\in\mathcal{B}_1(E)$, we have
\begin{equation*}
  \norm{ \big(\overline\eta_n^N -\eta_\infty\big)(f)}_{\L_m} \lesssim\frac{1}{\sqrt{n N}}+\frac{1}{N}+\frac{1}{n}.
\end{equation*}

For the  lagged particle measures (i.e.~when $\ell_0=0$), Lemma~\ref{lem:mixture0} combined, for instance, with Theorem~\ref{ta:thm-lagged-20}(ii) yields, for any function $F\in\mathcal B_{[k,\ell]}$ and $N\ge\ell\,\eta_0(\bar{V})^{4m\kappa}$,
\begin{align}\label{eq:bound_lagg}
 \norm{\WW^{(n,N)}_{0,\ell}(F)-\Phi_{0,\ell}(\eta_\infty)(F)}_{\L_m}
  \lesssim \frac{\sigma_{n}(\ell-k)}{\sqrt{nN}}+\frac{e^{-\rho k}}{N}
  +\frac{\sigma_{n}(\ell)^2}{nN}+\frac1{N^2}+\frac{e^{-\rho\, k}}{n}.
\end{align}
 Note that, for any $f\in \mathcal{B}_1(E)$, the inequality in \eqref{eq:bound_lagg} with $k=\ell$ gives
\begin{align*}
 \norm{\WW^{(n,N)}_{0,\ell}(f_{[\ell]})-\eta_\infty(f)}_{\L_m}
 \lesssim \frac{1}{\sqrt{nN}}+\frac{e^{-\rho \ell}}{N}
  +\frac{\sigma_{n}(\ell)^2}{nN}+\frac1{N^2}+\frac{e^{-\rho\, \ell}}{n}.
\end{align*}

Compared with the bound \eqref{eq:bound_froward} for the forward walking particle measures, the second order term $(1+\ell-k)/N$ is replaced in \eqref{eq:bound_lagg} by the sum
\[
  \frac{e^{-\rho k}}{N}+\frac{\sigma_{n}(\ell)^2}{nN}+\frac1{N^2}\with \sigma_n(\ell)\le1+\ell.
\]
This sum is much smaller than $(1+\ell-k)/N$ when $k$ and $N$ are large, and $n$ is large compared with $(1+\ell)^2$. However, Theorem~\ref{ta:thm-lagged-20} only shows that the inequality \eqref{eq:bound_lagg} holds for $N$ large enough, that is when $N\geq \ell\,\eta_0(\bar V)^{4m\kappa}$, and under stronger moment conditions.

\subsection{Long-time behaviour with a finite number of walkers}\label{sec:results-fixed-N}
 
In this subsection, the number $N$ of walkers is fixed. The following proposition gives, at a fixed time and in $\L_1$, a time-uniform $1/N$ estimate of the bias of the walkers.

\begin{proposition}\label{ta:cor-bias}
Assume that \ref{A:lyap} and \ref{A:mom}$_{2}$ hold, that \ref{A:ground} holds for some $\kappa>0$, and let
$C_1:=c\,\eta_0(\bar{V})^{4+3\kappa}$. Then, for any $n\ge0$ and $N\ge1$, and any function  $f\in\mathcal B_{V,1}(E)$, we have
\[
  \Big|\E\big(\eta^N_n(f)\big)-\eta_n(f)\Big|\le \frac{C_1}{N} .
\]
\end{proposition}
\begin{proof}
The proof is given in Appendix~\ref{41-prop-dmc}.
\end{proof}

We now study the almost sure behaviour of the particle measures as the time horizon $n$
tends to infinity.  For $x=(x^1,\ldots,x^N)\in E^N$ we write
\[
  W_N(x):=\sum_{i=1}^NV(x^i)\andd m(x):=\frac1N\sum_{i=1}^N\delta_{x^i} 
\]
and we remind the reader that $\widehat\Phi^{(\ell_0,n,N)}_{0,\ell}$ is the forward walking particle measure when $\ell_0=\ell$ and the lagged particle measure when $\ell_0=0$, that is 
\begin{align*}
\overline{\QQ}^{\,(n,N)}_{0,\ell}=\widehat\Phi^{(\ell,n,N)}_{0,\ell}\quad\text{and}\quad \WW^{(n,N)}_{0,\ell}=\widehat\Phi^{(0,n,N)}_{0,\ell}.
 \end{align*}
Under Assumption~\ref{A:lyap}, the walkers $(\xi_n)_{n\ge0}$ have a unique
invariant probability measure $\Pi^N$ on $E^N$ (Theorem~\ref{thm:fixed-N}(i) below).
We denote by $\E_s$ the expectation when the walkers are in their stationary
regime, that is $\xi_0\sim\Pi^N$, and by
\[
  \pi^N:=\int\Pi^N(dx)\,m(x)
\]
the one-walker marginal of $\Pi^N$. For any bounded measurable function $F$
on $E_\ell$, we set
\[
  \Phi^{(0,\infty,N)}_{0,\ell}(F):=\Phi_{0,\ell}(\pi^N)(F)
  \andd
  \Phi^{(\ell,\infty,N)}_{0,\ell}(F):=\E_s\big(\QQ^N_{0,\ell}(F)\big)=\E_s\big(\QQ^N_{p,p+\ell}(F)\big),
\]
where the last equality holds for every $p\ge0$ by stationarity.

\begin{theorem}\label{thm:fixed-N}
Assume \ref{A:lyap} and let $N\ge1$ and $\ell\ge0$.
\begin{enumerate}[label=(\roman*)]
  \item The walkers $(\xi_n)_{n\ge0}$ form a $W_N$-geometrically ergodic
        Markov chain on $E^N$, with a unique invariant probability measure
        $\Pi^N$. In addition, we have $\pi^N(V)\le a_V$, with $a_V$ as in \eqref{eq:def-aU}.
  \item For any $\ell_0\in\{0,\ell\}$ and any bounded
        measurable function $F$ on $E_\ell$, we have almost surely
        \[
          \lim_{n\to\infty}\widehat\Phi^{(\ell_0,n,N)}_{0,\ell}(F)=\Phi^{(\ell_0,\infty,N)}_{0,\ell}(F).
        \]
  \item Assume moreover that \ref{A:ground} holds, and that $V^4\le\bar V$ for some
        $Q$-Lyapunov function $\bar V$. Then we have
        \[
          \vnorm{\pi^N-\eta_\infty}_V\le \frac{c}{N}.
        \]
        In addition, for all $0\le k\le \ell$ and $F\in\mathcal B_{[k,\ell]}$, we have
        \[
          \big|\Phi^{(0,\infty,N)}_{0,\ell}(F)-\Phi_{0,\ell}(\eta_\infty)(F)\big|\le c\,\frac{e^{-\rho k}}{N}
          \andd
          \big|\Phi^{(\ell,\infty,N)}_{0,\ell}(F)-\Phi_{0,\ell}(\eta_\infty)(F)\big|\le c\,\frac{1+\ell-k}{N}.
        \]
\end{enumerate}
\end{theorem}
\begin{proof}
The proof of the theorem is given in Appendix~\ref{app:fixed-N}.
\end{proof}

Observe in particular that, under the assumptions of Theorem~\ref{thm:fixed-N}(iii), we have the following almost sure convergence guarantee for the estimation of $\eta_\infty$: for any $\ell_0\in\{0,\ell\}$ and any function $f\in\mathcal{B}_b(E)$, almost surely
\[
  \lim_{n\to\infty}\widehat\Phi^{(\ell_0,n,N)}_{0,\ell}(f_{[\ell]})=\phi^{\ell-\ell_0}(\pi^N)(f)
  \andd
  \big|\phi^{\ell-\ell_0}(\pi^N)(f)-\eta_\infty(f)\big|\le c\,\norm{f}_\infty\,\frac{e^{-\rho (\ell-\ell_0)}}{N}.
\]
This result follows by applying Theorem~\ref{thm:fixed-N}(ii)--(iii) with $F=f_{[\ell]}$ (i.e.\ $k=\ell$), and by using the following three facts:
\begin{enumerate}[label=(\alph*),itemsep=0pt,topsep=2pt]
\item $\Phi_{0,\ell}(\mu)(f_{[\ell]})=\phi^{\ell}(\mu)(f)$ for any probability measure $\mu$;
\item $\eta_\infty=\phi(\eta_\infty)$;
\item $\E_s\big(\QQ^N_{0,\ell}(f_{[\ell]})\big)=\E_s\big(\eta^N_\ell(f)\big)=\pi^N(f)$, by stationarity.
\end{enumerate}

Combining Lemma~\ref{lem:h} and Theorem~\ref{thm:fixed-N}(iii), we obtain the following almost sure convergence result for estimating $\PP^h_{\tau}$, the law of a segment of length $\tau$ of the stationary $h$-process.
\begin{corollary}\label{cor:fixed-N}
Under the assumptions of Theorem~\ref{thm:fixed-N}(iii), for any $\ell_0\in\{0,\ell\}$, any integers $k,\tau\ge0$ and $\ell\geq k+\tau$, and any function
$f\in\mathcal B_b(E_\tau)$, we have almost surely
\[
  \limsup_{n\to\infty}\big|\widehat\Phi^{(\ell_0,n,N)}_{0,\ell}\big(f_{[k,k+\tau]}\big)-\PP^h_{\tau}(f)\big|
  \le c\,\norm{f}_\infty\,\varepsilon^{(\ell_0)}_{k,\tau,\ell}
\]
where
\[
  \varepsilon^{(0)}_{k,\tau,\ell}:=\frac{e^{-\rho k}}{N}+e^{-\rho (\ell-k-\tau)}
  \andd
  \varepsilon^{(\ell)}_{k,\tau,\ell}:=\frac{1+\ell-k}{N}+e^{-\rho (\ell-k-\tau)}.
\]
\end{corollary}
\begin{proof}
The proof is given in Appendix~\ref{sec:proof-thm-fixed-N}.
 \end{proof}

\subsection{A numerical illustration}\label{sec:num-oscillator}

We illustrate Theorem~\ref{thm:fixed-N} with the one-dimensional harmonic oscillator
\[
  P(x,\cdot):=\mathcal N\big(0.98\,x,\ 0.1\big)\andd G(x):=e^{-x^2/20}.
\]
This model satisfies our assumptions \cite[Section~7.4]{DMsharp}. We use the multinomial selection and the test function $f(x):=\cos(x)$. In this model, all the measures are Gaussian. We have $\eta_\infty=\mathcal N(0,v)$, where $v\simeq0.863$ is the positive solution of
\[
  v=\frac{(0.98)^2\,v}{1+v/10}+\frac1{10}.
\]
In addition, for any $0\le k\le\ell$ we have
\[
  \Phi_{0,\ell}(\eta_\infty)(f_{[k]})=\exp{\Big(-\frac12\,\big(v^{-1}+w_{\ell-k}\big)^{-1}\Big)}
\]
with $w_0:=0$ and, for any $j\ge0$,
\[
  w_{j+1}:=\frac1{10}+\frac{(0.98)^2\,w_j}{1+w_j/10}.
\]
The bias of the particle measures is thus computed without any discretisation error. The eigenvalues of $Q$ are $\lambda\,r^i$, with $i\ge0$ and $r\simeq0.902$. Since $f$ is even, only the even values of $i$ contribute, and the exponential decay in Theorem~\ref{thm:fixed-N}(iii) is expected at the rate $e^{-\rho}=r^2\simeq0.814$.

\begin{figure}[!h]
\centering
\includegraphics[width=\textwidth]{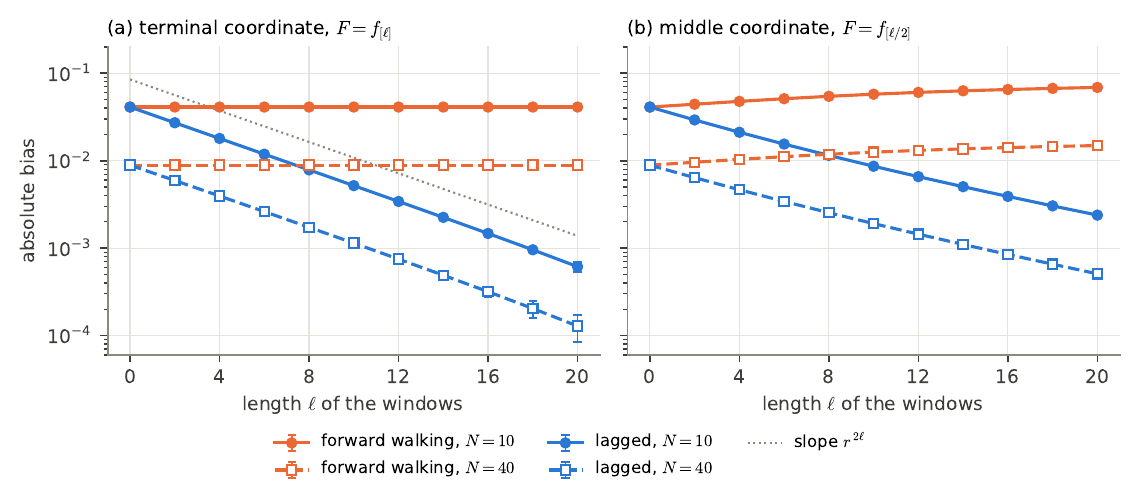}
\caption{Harmonic oscillator: absolute value of the bias
$\Phi^{(\ell_0,\infty,N)}_{0,\ell}(F)-\Phi_{0,\ell}(\eta_\infty)(F)$ of the forward walking ($\ell_0=\ell$) and
lagged ($\ell_0=0$) particle measures, as a function of the length $\ell$ of the windows. The error bars are two standard errors.
The dotted line has slope $r^{2\ell}$.}
\label{fig:bias-oscillator}
\end{figure}

Figure~\ref{fig:bias-oscillator} shows the bias of the two particle measures with $N=10$ and $N=40$ walkers, for $F=f_{[\ell]}$ and $F=f_{[\ell/2]}$. The limits as $n\to\infty$ are estimated with $64$ independent runs of $n=4\cdot10^6$ windows, after $2000$ initial steps.

For the terminal coordinate, the bias of the forward walking particle measures does not depend on $\ell$. The bias of the lagged particle measures decreases like $r^{2\ell}$, in agreement with the factor $e^{-\rho k}/N$ for $k=\ell$. For $N=10$ and $\ell=20$, it is about $65$ times smaller.

For the middle coordinate, we have $k=\ell-k=\ell/2$. The bias of the forward walking particle measures now increases with the depth $\ell-k$. In this example it seems to level off, so that the linear upper bound $(1+\ell-k)/N$ is pessimistic for large depths. The bias of the lagged particle measures still decreases exponentially fast. For $N=10$ and $\ell=20$, it is about $30$ times smaller.

In all cases, the bias is divided by a factor between $4$ and $5$ when $N$ goes from $10$ to $40$, which is consistent with the order $1/N$.

\phantomsection

\clearpage
\appendix
\numberwithin{equation}{section}
\phantomsection
\addcontentsline{toc}{section}{Appendix}
\addtocontents{toc}{\protect\setcounter{tocdepth}{-1}}

\section{Proofs}\label{app:proofs}

\subsection{Strategy of the proofs}\label{sec:ideas}

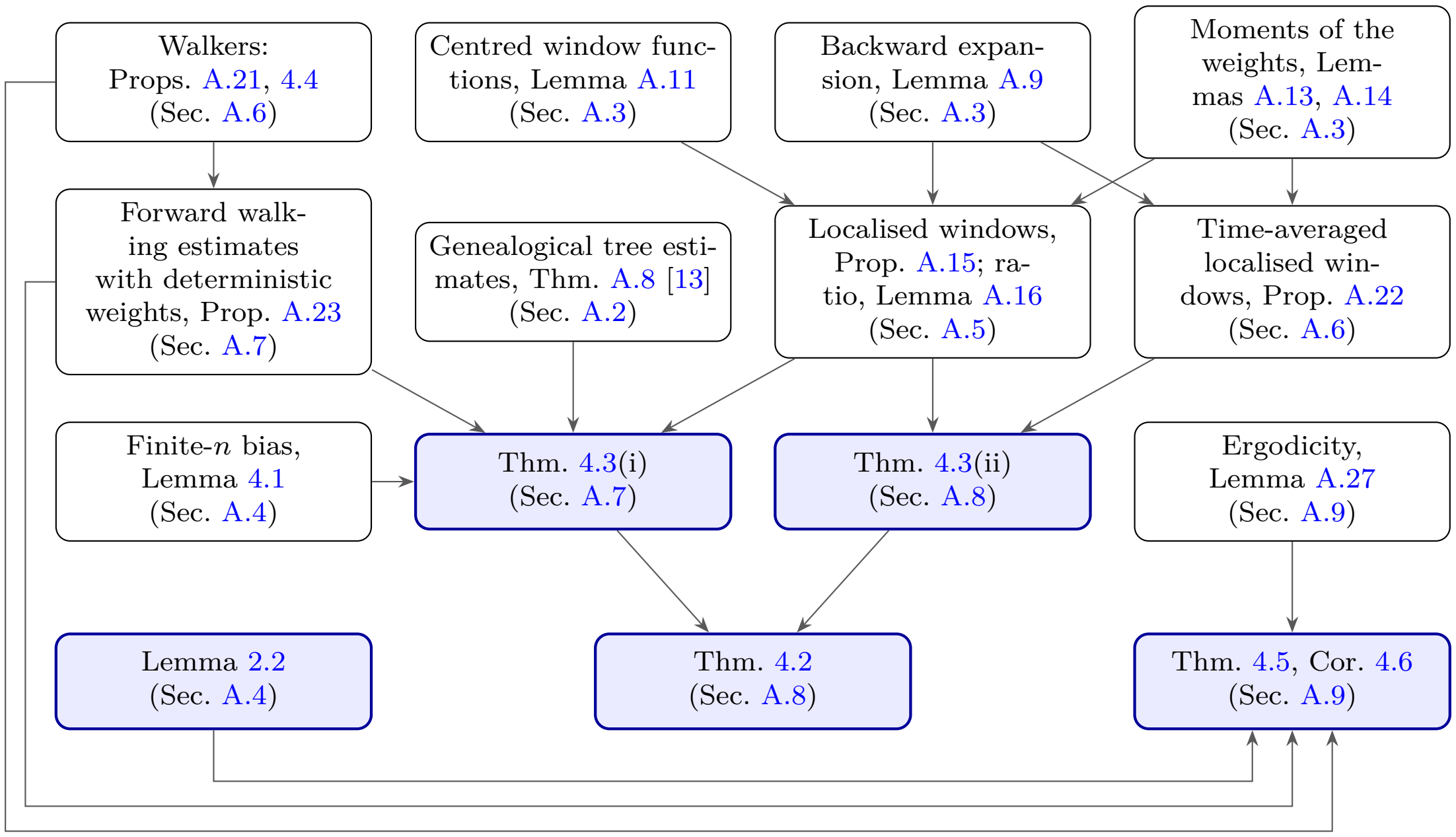
\begin{figure}[ht]
\centering
\begin{tikzpicture}[
  box/.style={draw,rounded corners,align=center,font=\scriptsize,text width=2.9cm,minimum height=0.95cm,fill=white},
  main/.style={box,fill=blue!8,draw=blue!60!black,thick},
  arr/.style={-{Stealth[length=1.6mm]},gray!70!black},
  node distance=0.5cm and 0.45cm]
\node[box] (dmc) at (0,0) {Walkers: Props.~\ref{ta:prop-dmc}, \ref{ta:cor-bias}\\(Sec.~\ref{ta:app})};
\node[box] (cen) at (3.6,0) {Centred window functions, Lemma~\ref{lem:centred}\\(Sec.~\ref{sec:weights})};
\node[box] (tel) at (7.2,0) {Backward expansion, Lemma~\ref{lem:telescope}\\(Sec.~\ref{sec:weights})};
\node[box] (wei) at (10.8,0) {Moments of the weights, Lemmas~\ref{lem:trunc}, \ref{lem:first-moment}\\(Sec.~\ref{sec:weights})};
\node[box] (fw)  at (0,-2.0) {Forward walking estimates with deterministic weights, Prop.~\ref{ta:prop-fw-weighted}\\(Sec.~\ref{app:proof-thm-i})};
\node[box] (gen) at (3.6,-2.0) {Genealogical tree estimates, Thm.~\ref{thm:genealogy} \cite{DMsharp}\\(Sec.~\ref{sec:tools})};
\node[box] (win) at (7.2,-2.0) {Localised windows, Prop.~\ref{prop:lagged-window}; ratio, Lemma~\ref{lem:ratio}\\(Sec.~\ref{app:lagged})};
\node[box] (hxz) at (10.8,-2.0) {Time-averaged localised windows, Prop.~\ref{ta:prop-hatXZ}\\(Sec.~\ref{ta:app})};
\node[box] (mix) at (0,-4.0) {Finite-$n$ bias, Lemma~\ref{lem:mixture0}\\(Sec.~\ref{app:centred})};
\node[main] (t1) at (3.6,-4.0) {Thm.~\ref{ta:thm-lagged-20}(i)\\(Sec.~\ref{app:proof-thm-i})};
\node[main] (t2) at (7.2,-4.0) {Thm.~\ref{ta:thm-lagged-20}(ii)\\(Sec.~\ref{app:proof-thm-ii})};
\node[box] (erg) at (10.8,-4.0) {Ergodicity, Lemma~\ref{lem:ergodic}\\(Sec.~\ref{app:fixed-N})};
\node[main] (lh) at (0,-6.0) {Lemma~\ref{lem:h}\\(Sec.~\ref{app:centred})};
\node[main] (tl) at (5.4,-6.0) {Thm.~\ref{thm:lagged-Lm}\\(Sec.~\ref{app:proof-thm-ii})};
\node[main] (tf) at (10.8,-6.0) {Thm.~\ref{thm:fixed-N}, Cor.~\ref{cor:fixed-N}\\(Sec.~\ref{app:fixed-N})};
\draw[arr] (dmc) -- (fw);
\draw[arr] (cen) -- (win); \draw[arr] (tel) -- (win); \draw[arr] (wei) -- (win);
\draw[arr] (tel) -- (hxz); \draw[arr] (wei) -- (hxz);
\draw[arr] (fw) -- (t1); \draw[arr] (gen) -- (t1); \draw[arr] (win) -- (t1); \draw[arr] (mix) -- (t1);
\draw[arr] (win) -- (t2); \draw[arr] (hxz) -- (t2);
\draw[arr] (t1) -- (tl); \draw[arr] (t2) -- (tl);
\draw[arr] (erg) -- (tf);
\draw[arr] (dmc.west) -- ++(-0.5,0) |- ([xshift=4mm]tf.south |- 0,-7.5) -- ([xshift=4mm]tf.south);
\draw[arr] (fw.west) -- ++(-0.3,0) |- (tf.south |- 0,-7.25) -- (tf.south);
\draw[arr] (lh.south) |- ([xshift=-4mm]tf.south |- 0,-7.0) -- ([xshift=-4mm]tf.south);
\end{tikzpicture}
\caption{Dependencies between the main results (shaded) and the intermediate estimates, with the sections of Appendix~\ref{app:proofs} in which they are proved. Lemmas~\ref{lem:mixture0} and~\ref{lem:h} are also used to pass from the estimates of Theorems~\ref{thm:lagged-Lm}--\ref{thm:fixed-N} to the targets $\Phi_{0,\ell}(\eta_\infty)$ and $\PP^h_\tau$.}
\label{fig:proof-map}
\end{figure}

The proofs use two ingredients of \cite{DMsharp}: the estimates for genealogical
trees (Theorem~\ref{thm:genealogy}) and the localisation events of
Section~\ref{sec:product}. The four key steps below are new.
\begin{enumerate}[label=(\arabic*),leftmargin=*]
  \item \emph{Backward expansion.} The unnormalised window measures admit an exact
        backward semigroup expansion into locally centred terms
        (Lemma~\ref{lem:telescope}). After centring, the terms before the support of
        the functional decay exponentially fast (Lemma~\ref{lem:centred}), so that the
        length $\ell$ of the windows only enters through the depth $\ell-k$ and through
        the normalising constant of the weights.
  \item \emph{Moments of the weights.} The weights are written as products of factors
        with conditional mean one, built on the ground state \eqref{eq:hproduct}. These
        factors have fluctuations of order $N^{-1/2}$ on localisation events
        (Lemma~\ref{lem:trunc}), whose complements have a probability decaying as an
        arbitrarily large power of $1/N$; off these events, only first moments are
        needed, and they are computed exactly by unbiasedness
        (Lemma~\ref{lem:first-moment}).
  \item \emph{Time averages.} The local sampling errors of the overlapping windows are
        reordered according to the time at which they occur, which yields a single sum
        of locally centred terms and the rate $\sigma_n(\ell-k)/\sqrt{nN}$
        (Propositions~\ref{ta:prop-hatXZ} and~\ref{ta:prop-fw-weighted}). For the
        lagged particle measures, a second order expansion of the ratio gives the term
        $(1+\ell)/N$ (Theorem~\ref{ta:thm-lagged-20}), and
        Theorem~\ref{thm:lagged-Lm} follows by applying
        Theorem~\ref{ta:thm-lagged-20} to a small power of $V$.
  \item \emph{Fixed number of walkers.} The walkers satisfy a drift and a minorisation
        condition, hence are geometrically ergodic (Lemma~\ref{lem:ergodic}). The
        almost sure limits are identified by unbiasedness in the stationary regime, and
        their bias comes from $\pi^N-\eta_\infty$, which is of order $1/N$
        (Proposition~\ref{ta:cor-bias}).
\end{enumerate}
Figure~\ref{fig:proof-map} summarises the dependencies between the main results and the intermediate estimates, with the sections of this appendix in which they are proved.

\subsection{Review of Feynman--Kac particle models}\label{sec:tools}

\paragraph{Normalisation.} Replacing $G$ by $G/\lambda$ replaces $Q$ by $Q/\lambda$ and the leading
eigen-triple $(\lambda,\eta_\infty,h)$ by $(1,\eta_\infty,h)$. It does not
change the normalised flows, the particle model (up to the parameter
$\epsilon$ of the acceptance--rejection selections), the forward walking and lagged
particle measures, nor Assumptions~\ref{A:lyap}--\ref{A:mom}. Hence, in
all of Appendix~\ref{app:proofs}, we
assume without loss of generality that $\lambda=1$; the estimates on
$\widehat\Phi^{(\ell_0,n,N)}_{0,\ell}(G_{[\ell]})$ follow by homogeneity. In this case, the
potentials~\eqref{eq:eta_inftyH} reduce to
\begin{equation}\label{HG1}
  H_l=Q^l(1)\qquad\text{so that}\qquad H_0=1\andd H_1=Q(1)=G.
\end{equation}
Moreover, the eigen-equation $\eta_\infty Q=\lambda\,\eta_\infty=\eta_\infty$
implies $\eta_\infty Q^l=\eta_\infty$ for every $l\ge0$. Hence
\[
  \eta_\infty(H_l)=\eta_\infty\big(Q^l(1)\big)=\eta_\infty(1)=1
  \qquad\text{and in particular}\qquad \eta_\infty(G)=1.
\]

This section recalls the results of \cite{DMsharp} used in the proofs, with
the numbering of that article. Their proofs are not repeated.
Section~\ref{sec:ground} proves two properties of the ground state.

\subsubsection{Local sampling errors}\label{sec:tools-MZ}

For any $k\ge0$, the local sampling errors of the walkers and of the genealogical tree are
\[
  D^N_k:=\eta^N_k-\phi(\eta^N_{k-1})
  \implies D^N_0=\eta^N_0-\eta_0 ,
\]
and
\[
  \DD^N_n:=\QQ^N_n-\Phi_n(\QQ^N_{n-1})\andd\DD^N_0:=\QQ^N_0-\eta_0
  \implies \DD^N_n(f_{[n]})=D^N_n(f).
\]

\begin{lemma}[{\cite[Lemma~D.1 and eq.~(64)]{DMsharp}}]\label{lem:MZ}
For every $m\ge2$ there exists $c_m<\infty$ such that, for every $k\ge0$ and
every $\Ta_{k-1}$-measurable random function $F$ on $E$,
\[
  \E\Big(|D^N_k(F)|^m\,\Big|\,\Ta_{k-1}\Big)
  \le\frac{c_m}{N^{m/2}}\,\phi(\eta^N_{k-1})\big(|F|^m\big).
\]
For the genealogical tree, for all $n\ge0$ and
$\La_{n-1}$-measurable random functions $F_n$ on $E_n$,
\[
  \E\Big(|\DD^N_n(F_n)|^m\,\Big|\,\La_{n-1}\Big)
  \le\frac{c_m}{N^{m/2}}\,\Phi_n(\QQ^N_{n-1})\big(|F_n|^m\big).
\]
\end{lemma}

The conditional independence of the walkers and \eqref{eq:defmu} also give the
following identities. For every $\Ta_{k-1}$-measurable random function
$F\ge0$,
\begin{equation}\label{eq:cond-mean}
  \E\big(\eta^N_k(F)\,\big|\,\Ta_{k-1}\big)=\phi(\eta^N_{k-1})(F)\in[0,\infty],
\end{equation}
and $\E(D^N_k(F)\,|\,\Ta_{k-1})=0$ as soon as $\phi(\eta^N_{k-1})(|F|)<\infty$.
In the same way, for every $\La_{n-1}$-measurable random function $F_n\ge0$ on
$E_n$ \cite[Appendix~D]{DMsharp},
\begin{equation}\label{eq:path-MZ}
  \E\big(\QQ^N_n(F_n)\,\big|\,\La_{n-1}\big)=\Phi_n(\QQ^N_{n-1})(F_n)\in[0,\infty],
\end{equation}
and $\DD^N_n(F_n)$ is conditionally centred as soon as
$\Phi_n(\QQ^N_{n-1})(|F_n|)<\infty$. For functions of the terminal state, we
have
\[
  \Phi_n(\QQ^N_{n-1})(f_{[n]})=\phi(\eta^N_{n-1})(f).
\]
These properties do not depend on the initial distribution of the
walkers. Finally, a sequence of integrable random
variables $(M_j)_{j\ge1}$ is \emph{locally centred} with respect to a
filtration $(\mathcal H_j)_{j\ge0}$ if $M_j$ is $\mathcal H_j$-measurable and
$\E(M_j\,|\,\mathcal H_{j-1})=0$ for every $j\ge1$. For such a sequence and every $m\ge2$ \cite[Theorem~2.1]{Rio2009},
\begin{equation}\label{eq:Rio}
  \Big\|\sum_{j=1}^lM_j\Big\|_{\L_m}^2\le(m-1)\sum_{j=1}^l\norm{M_j}_{\L_m}^2 .
\end{equation}

\subsubsection{Deterministic estimates}\label{sec:tools-det}

\paragraph{Further notation.} For $l\ge0$, we let $P_l$ be the Markov operators
\[
  P_l(f)(x):=\frac{Q^l(f)(x)}{Q^l(1)(x)}=\phi^l(\delta_x)(f),
\]
so that $P_1=P$; note that $P_l$ is not the $l$-th iterate of $P$. The normalised potentials $H_l$ of \eqref{eq:eta_inftyH} and the Markov operators $P_l$ are related by
\begin{equation}\label{eq:HlPl}
  \lambda^{-l}Q^l=H_l\,P_l
  \andd \phi^l(\mu)=\psi_{H_l}(\mu)\,P_l .
\end{equation}
Since $Q^l(h)=\lambda^lh$, for every probability measure $\mu$ with
$\mu(h)<\infty$ we have \cite[eq.~(13)]{DMsharp}
\begin{equation}\label{eq:Hident}
  \mu(H_l)=\frac{\mu(h)}{\phi^l(\mu)(h)}
  \implies
  H_l=\frac{h}{P_l(h)}.
\end{equation}
In particular, for $\ell\ge0$ and every probability measure $\mu$ on $E$, the normalising constant of the path measure \eqref{eq:def-QQnu} is
$\mu\,\Qa_{0,\ell}(1)=\mu Q^\ell(1)=\lambda^\ell\,\mu(H_\ell)$. More generally, by the Markov property, the path-space operators \eqref{eq:Qapath} satisfy \cite[eq.~(8)]{DMsharp}, for any $0\leq q\leq n$,
\begin{equation}\label{eq:Gqn}
  \Qa_{q,n}(1)(\bfx_q)=Q^{n-q}(1)(x_q).
\end{equation}

The results of this subsection hold under Assumption~\ref{A:lyap}, for any
$Q$-Lyapunov function $V$, and are proved in \cite[Section~4]{DMsharp}.

\begin{lemma}[{\cite[Lemmas~4.1 and~4.2]{DMsharp}}]\label{lem:lyap}
Let $U$ be a $Q$-Lyapunov function, with $a_U$ as in \eqref{eq:def-aU}.
\begin{enumerate}[label=(\roman*)]
  \item For every probability measure $\mu$ and every $l\ge0$,
        \begin{equation}\label{eq:lstep}
          \phi^l(\mu)(U)\le\epsilon_U^l\,\mu(U)+(1-\epsilon_U^l)\,a_U\le\mu(U)+a_U .
        \end{equation}
  \item Under \ref{A:mom}$_{m}$, for all $0<q\le2m$, $k,l\ge0$ and $N\ge1$,
        \begin{equation}\label{eq:mom-upsilon}
          \E\big(\phi^l(\eta^N_k)(V^q)\big)\le c\,\eta_0(\bar V)
          \andd \phi^l(\eta_0)(V^q)\le c\,\eta_0(\bar V) .
        \end{equation}
\end{enumerate}
\end{lemma}

\begin{lemma}[{\cite[Lemma~4.3]{DMsharp}}]\label{lem:H}
\begin{enumerate}[label=(\roman*)]
  \item We have $\sup_{l\ge0}\norm{H_l}_V<\infty$.
  \item Under Assumption~\ref{A:ground}, for every $r\ge1$,
        \[
          \varsigma(r):=\inf_{l\ge0}\ \inf_{\{V\le r\}}H_l\ \ge\ c\,r^{-(1+\kappa)} .
        \]
\end{enumerate}
\end{lemma}

By definition of $\varsigma(r)$, for all probability measures $\mu$, $l\ge0$, $r\ge1$,
we have \cite[eq.~(27)]{DMsharp}
\begin{equation}\label{eq:muHV}
  \mu(H_l)\ge\varsigma(r)\,\mu(V\le r).
\end{equation}
Taking $r:=2\mu(V)$ in \eqref{eq:muHV} and using Markov's inequality, we obtain under
Assumption~\ref{A:ground} \cite[eq.~(27) and proof of Lemma~4.7]{DMsharp}, for any $l\ge0$ and $\mu\in\PV$,
\begin{equation}\label{eq:mass}
  \frac{1}{\mu(H_l)}\le c\,\mu(V)^{1+\kappa}.
\end{equation}

For $\mu,\eta\in\PV$, $l\ge0$ and $f\in\BV$, we have the
decomposition \cite[eq.~(24)]{DMsharp}
\begin{equation}\label{eq:local}
\phi^l(\mu)(f)-\phi^l(\eta)(f)=\frac{1}{\mu(H_l)}~(\mu-\eta)J^{\eta}_l(f)
\end{equation}
with the operator
$$
  J^{\eta}_l(f):=H_l\,\big[P_l(f)-\phi^l(\eta)(f)\big]
  \implies\eta J^\eta_l=0.
$$

\begin{lemma}[{\cite[Lemmas~4.5, 4.6 and~4.7]{DMsharp}}]\label{lem:stability}
There exist $c<\infty$ and $\rho>0$ such that, for every $\eta\in\PV$
and $l\ge0$,
\begin{equation}\label{Feta-v}
  \vnorm{J^{\eta}_l}_V\leq c\,e^{-\rho l}\,\Big(1+\frac{\eta(V)}{\eta(H_l)}\Big) .
\end{equation}
Under Assumption~\ref{A:ground}, for all $\mu\in\PV$ and $n\ge0$,
\begin{equation}\label{3rd-expo}
  \vnorm{\phi^n(\mu)-\eta_\infty}_V\le c\,e^{-\rho n}\,\mu(V)^{1+\kappa}\,\vnorm{\mu-\eta_\infty}_V .
\end{equation}
\end{lemma}

The rate $\rho$ is the one of \cite[Theorem~4.2]{DelMoralHortonJasra2023},
and \eqref{Feta-v} and \eqref{3rd-expo} are \cite[eqs.~(26) and~(30)]{DMsharp}.

\subsubsection{Two properties of the ground state}\label{sec:ground}

The first property is the exponential convergence of the normalised
semigroup to the rank one operator $h\otimes\eta_\infty$
\cite[Theorem~3.1]{ArnaudonDelMoralOuhabaz2023},
\cite[Section~4.3.1]{DelMoralHortonJasra2023}; in the present setting, it
follows in a few lines from \eqref{Feta-v}, with the same rate $\rho$.

\begin{lemma}\label{lem:gap}
Under Assumption~\ref{A:lyap}, for every $l\ge0$,
\begin{equation}\label{eq:gap}
  \vnorm{Q^l-h\otimes\eta_\infty}_V\le c\,e^{-\rho l}
  \with
  (h\otimes\eta_\infty)(f):=\eta_\infty(f)\,h.
\end{equation}
In particular,
\begin{equation}\label{eq:H-to-h}
  \norm{H_l-h}_V\le c\,e^{-\rho l} .
\end{equation}
\end{lemma}

\begin{proof}
Let $f\in\BV$. Since $\phi^l(\eta_\infty)=\eta_\infty$ and $Q^l=H_lP_l$, the
function $J^{\eta_\infty}_l(f)$ of \eqref{eq:local} is
\[
  J^{\eta_\infty}_l(f)=H_l\,\big[P_l(f)-\eta_\infty(f)\big]
  =Q^l(f)-H_l\,\eta_\infty(f).
\]
For $f=h$, since $Q^l(h)=h$ and $\eta_\infty(h)=1$, this gives
$J^{\eta_\infty}_l(h)=h-H_l$. Hence
\[
  Q^l(f)-h\,\eta_\infty(f)
  =J^{\eta_\infty}_l(f)-\eta_\infty(f)\,J^{\eta_\infty}_l(h).
\]
Since $\eta_\infty(H_l)=1$, estimate \eqref{Feta-v} with $\eta=\eta_\infty$
gives
\[
  \norm{J^{\eta_\infty}_l(f)}_V\le c\,e^{-\rho l}\big(1+\eta_\infty(V)\big)\norm{f}_V.
\]
This ends the proof of \eqref{eq:gap}, and \eqref{eq:H-to-h} is \eqref{eq:gap}
applied to $f=1$.
\end{proof}

The second property is that the ground state is bounded. It follows from
the monotonicity condition (iii) of Definition~\ref{def:QLyap}: outside a
compact set, the potential is smaller than its mean value $\lambda$ under
$\eta_\infty$, so that paths started far away lose weight until they reach
this set.

\begin{lemma}\label{lem:h-bounded}
Under Assumption~\ref{A:lyap}, the ground state $h$ is bounded.
\end{lemma}

\begin{proof}
By condition (iii) of Definition~\ref{def:QLyap}
applied to $V$, for every $x\notin\Lambda_V$ we have $G(x)\le G(y)$ for every
$y\in\Lambda_V$, and for every $y\notin\Lambda_V$ with $V(y)<V(x)$. We set
$g_\infty:=\inf_EG$ and distinguish two cases.

Assume first that $g_\infty\ge1$. Since $\eta_\infty Q=\eta_\infty$ and $p>0$
by Assumption~\ref{A:lyap}, the measure $\eta_\infty$ has a positive density
with respect to $\nu$. Since $\eta_\infty(G)=1$, we get $G=1$
$\nu$-almost everywhere. Thus $Q^l(1)=G$ for every $l\ge1$. By
\eqref{eq:H-to-h}, we conclude that $h=G$ is bounded.

Assume now that $g_\infty<1$. Fix $\delta\in(g_\infty,1)$ and set
\[
  \Lambda:=\{G\ge\delta\}.
\]
We first show that $\Lambda$ is compact. Suppose that $\Lambda\setminus\Lambda_V$
contains points with arbitrarily large values of $V$. The monotonicity
property above then gives $G\ge\delta$ on $E$. This contradicts $\delta>g_\infty$.
Hence, there exists $r\ge1$ such that
\[
  \Lambda\subset\Lambda_V\cup\{V\le r\}.
\]
Since $G$ is continuous, $\Lambda$ is closed, and thus compact.

Let $T:=\inf\{k\ge0\,:\,X_k\in\Lambda\}$. For every $n\ge1$, the eigen-equation
$Q^n(h)=h$ and the strong Markov property at time $T$ give
\[
  h(x)=\E_x\Big(\prod_{0\le k<T}G(X_k)\;h(X_T)\,;\,T<n\Big)
  +\E_x\Big(\prod_{0\le k<n}G(X_k)\;h(X_n)\,;\,T\ge n\Big).
\]
Since $G<\delta<1$ outside $\Lambda$, the first term is bounded by $\sup_\Lambda h$. By
$P(V)\le\epsilon_VV+c_V$, the second one is bounded by
\[
  \delta^n\,\norm{h}_V\,\E_x\big(V(X_n)\big)
  \le\delta^n\,\norm{h}_V\,\Big(V(x)+\frac{c_V}{1-\epsilon_V}\Big).
\]
Letting $n\to\infty$, we conclude that $h\le\sup_\Lambda h\le\norm{h}_V\,\sup_\Lambda V<\infty$.
\end{proof}

\subsubsection{Particle estimates}

\begin{theorem}[{\cite[Theorem~3.10]{DMsharp}}]\label{thm:main}
Let $m\ge2$ and assume \ref{A:lyap}, \ref{A:ground} and \ref{A:mom}$_{m}$. For every $f\in\mathcal B_{V,1}(E)$ and every $N\ge1$,
\[
  \sup_{n\ge0}\ \norm{\eta^N_n(f)-\eta_n(f)}_{\L_m}
  \le\frac{c_m}{\sqrt N}\,\upsilon^{2+2\kappa+1/m}.
\]
\end{theorem}

\begin{theorem}[{\cite[Theorem~3.13]{DMsharp}}]\label{thm:genealogy}
Let $m\ge2$ and assume \ref{A:lyap}, \ref{A:ground} and \ref{A:mom}$_{m}$.
For the genealogical tree model, for all $0\le k\le n$,
$f\in\mathcal B_1(E_{n-k})$ and $N\ge1$,
\begin{equation}\label{eq:genealogy-sqrt}
  \norm{\QQ^N_n(f_{[k,n]})-\QQ_n(f_{[k,n]})}_{\L_m}
  \le c_m\,\upsilon^{3+3\kappa+1/m}\,\sqrt{\frac{1+n-k}{N}} .
\end{equation}
\end{theorem}

Only the earliest coordinate $k$ on which $f_{[k,n]}$ depends enters the bound:
the constant depends neither on the later coordinates nor on their number
(see the discussion after \cite[Theorem~3.13]{DMsharp}).

\subsection{Stochastic perturbation analysis}\label{sec:weights}

Unless otherwise stated, the initial distribution of the walkers is
arbitrary.

This section is a stochastic perturbation analysis of the
unnormalised window measures, in the sense of \cite[Chapter~2]{DelMoral2013}
and \cite{DelMoralSingh2022}: the backward expansion
(Section~\ref{sec:weights-telescope}), the stability of the propagation of the
local errors (Section~\ref{sec:det}), the moments of the weights
(Section~\ref{sec:product}); they are combined into estimates of the
localised window measures in Section~\ref{sec:lagged}. Two properties of the
ground state used throughout are proved in Section~\ref{sec:ground}. The proofs of the moment estimates on the weights are given in Section~\ref{app:weights}.

\subsubsection{A backward semigroup expansion}\label{sec:weights-telescope}

The following expansion is purely algebraic: it holds pathwise, for every
realisation of the walkers, and only uses the one-step recursion of the
normalised path measures. By the Markov property at time $p$, for every
function $F$ on $E_\ell$ and with the window functions $F_{[p,p+\ell]}$ of
Section~\ref{sec:notation},
\begin{equation}\label{eq:Markov-p}
  \Qa_{p,p+\ell}(F_{[p,p+\ell]})(\bfx_p)=\Qa_{0,\ell}(F)(x_p)
  \andd
  \QQ^N_{p}\left(\Qa_{p,p+\ell}(F_{[p,p+\ell]})\right)=\eta^N_p\big(\Qa_{0,\ell}(F)\big).
\end{equation}
In the same vein, for $p\le q\le p+\ell$ and with the convention $y_q:=x_q$, we set
\begin{eqnarray}
   F^{(\ell)}_{p,q}(\bfx_q)&:=& \Qa_{q,p+\ell}(F_{[p,p+\ell]})(\bfx_q)\label{eq:def-Fpj}\\
   &=&\int
   F(x_p,\ldots,x_q,y_{q+1},\ldots,y_{p+\ell})\prod_{q\le r<p+\ell}Q(y_r,dy_{r+1})\nonumber.
\end{eqnarray}
Thus $F^{(\ell)}_{p,p+\ell}=F_{[p,p+\ell]}$ and, when $F$ is bounded, we have the estimate
\begin{equation}\label{eq:def-Fpj2}
  |F^{(\ell)}_{p,q}|\le\norm{F}_\infty\,\Qa_{q,p+\ell}(1).
\end{equation}

\begin{lemma}\label{lem:telescope}
Let $\ell\ge0$, $p\ge0$, and let $F$ be a bounded measurable function on $E_\ell$.
\begin{enumerate}[label=(\roman*)]
  \item We have the backward semigroup expansion
        \begin{equation}\label{eq:lagged-decomp}
    \Gamma^N_{p,p+\ell}(F)=\gamma^N_{p,p+\ell}(1)\,\QQ^N_{p+\ell}(F_{[p,p+\ell]})=\eta^N_p\,\Qa_{0,\ell}(F)
          +\sum_{p<q\le p+\ell}\gamma^N_{p,q}(1)\;\DD^N_{q}\big(F^{(\ell)}_{p,q}\big) .
        \end{equation}
  \item If $F\ge0$, then
        \begin{equation}\label{eq:unbiased}
          \E\Big(\Gamma^N_{p,p+\ell}(F)\,\Big|\,\La_p\Big)
          =\eta^N_p\,\Qa_{0,\ell}(F)\in[0,\infty).
        \end{equation}
\end{enumerate}
\end{lemma}

\begin{proof}
(i) We have the telescoping sum, between measures on $E_{p+\ell}$,
\[
 \gamma^N_{p,p+\ell}(1)\,\QQ^N_{p+\ell}
 =\QQ^N_{p}\,\Qa_{p,p+\ell}
  +\sum_{p<q\le p+\ell}\Big(\gamma^N_{p,q}(1)\,\QQ^N_{q}-\gamma^N_{p,q-1}(1)\,\QQ^N_{q-1}\,\Qa_{q-1,q}\Big)\,\Qa_{q,p+\ell}.
\]
By the definition of $\Phi_q$, we have
\[
  \QQ^N_{q-1}\,\Qa_{q-1,q}=\eta^N_{q-1}(G)\;\Phi_q\big(\QQ^N_{q-1}\big)
  \andd
  \gamma^N_{p,q-1}(1)\,\eta^N_{q-1}(G)=\gamma^N_{p,q}(1),
\]
so that the term in brackets is
\[
  \gamma^N_{p,q}(1)\,\QQ^N_{q}-\gamma^N_{p,q-1}(1)\,\QQ^N_{q-1}\,\Qa_{q-1,q}
  =\gamma^N_{p,q}(1)\;\DD^N_{q}.
\]
Applying this identity to $F_{[p,p+\ell]}$, \eqref{eq:lagged-decomp} follows
from \eqref{eq:Markov-p} and \eqref{eq:def-Fpj}.

(ii) By \eqref{eq:path-MZ} and the definition of $\Phi_q$, for every
non-negative function $F_q$ on $E_q$ we have
$$
  \E\Big(\gamma^N_{p,q}(1)\,\QQ^N_q(F_q)\,\Big|\,\La_{q-1}\Big)
  =\gamma^N_{p,q-1}(1)~\QQ^N_{q-1}\left(\Qa_{q-1,q}(F_q)\right).
$$
Iterating this identity from $q=p+\ell$ down to $q=p+1$ with the semigroup
property gives
$$\E\big(\Gamma^N_{p,p+\ell}(F)\,|\,\La_p\big)=\QQ^N_p\,\Qa_{p,p+\ell}(F_{[p,p+\ell]}),
$$
and \eqref{eq:unbiased} follows from \eqref{eq:Markov-p}.
\end{proof}

Lemma~\ref{lem:telescope} is the stochastic perturbation analysis of
\cite[Section~2.1]{DelMoral2013}, written as an interpolating telescoping sum
as in \cite[Section~1.1.2]{DelMoralSingh2022}, for the linear semigroup of
the unnormalised particle measures restarted at time $p$, together with the
unbiasedness property \cite[Lemmas~5.3 and~5.4]{DelMoral1996},
\cite[Proposition~14.7.3]{DelMoral2013} on path space. Since this semigroup
is linear, the expansion is exact; second order terms only appear in the
ratio \eqref{eq:err-ratio}.

\subsubsection{Deterministic estimates on the window functionals}\label{sec:det}

\paragraph{Reduction to the first coordinate of the support.}

Let $k,t\ge0$ and $F=f_{[k,k+t]}$, for some bounded measurable
function $f$ on $E_{t}$. We have, by \eqref{eq:Qapath},
\begin{equation}\label{eq:Q0l-Markov}
\begin{array}{l}
\displaystyle F(\bfx_{k+t})=f_{[k,k+t]}(\bfx_{k+t})=f(x_k,\ldots,x_{k+t})\\
\\
\displaystyle \Longrightarrow
  \Qa_{0,k+t}(F)=Q^k\big(\Qa_{0,t}(f)\big)
  \andd
  \Qa_{0,k+t}(1)=Q^k\big(\Qa_{0,t}(1)\big).
  \end{array}
\end{equation}
By \eqref{eq:phil} and \eqref{eq:def-QQnu}, we obtain for every $\mu\in\PV$
\begin{equation}\label{eq:QQnu-reduction}
  \Phi_{0,k+t}(\mu)(F)
  =\frac{\phi^k(\mu)\,\Qa_{0,t}(f)}{\phi^k(\mu)\,\Qa_{0,t}(1)}
  =\Phi_{0,t}\big(\phi^k(\mu)\big)(f).
\end{equation}

\begin{lemma}\label{lem:bias}
Assume \ref{A:lyap} and \ref{A:ground}. For all $\mu\in\PV$, $0\le k\le \ell$
and $F\in\mathcal B_{[k,\ell]}$,
\begin{equation}\label{eq:bias-init}
  \big|\Phi_{0,\ell}(\mu)(F)-\Phi_{0,\ell}(\eta_\infty)(F)\big|
  \le c\,\phi^k(\mu)(V)^{1+\kappa}\,\vnorm{\phi^k(\mu)-\eta_\infty}_V.
\end{equation}
\end{lemma}

The proof is given in Section~\ref{app:centred}.

\paragraph{Centred window functions.}

Let $0\le k\le \ell=k+t$ and let $F=f_{[k,k+t]}$, for some
 function $f$ on $E_{t}$.
For $p\geq 0$, we have
\[
  F_{[p,p+\ell]}(\bfx_{p+\ell})=F(x_p,\ldots,x_{p+\ell})
  =f(x_{p+k},\ldots,x_{p+k+t})=f_{[p+k,p+k+t]}(\bfx_{p+\ell}).
\]
By \eqref{eq:Qapath}, its integral over the future
after time $p+k$ only depends on the terminal state $x_{p+k}$:
\[
  \Qa_{p+k,p+\ell}(F_{[p,p+\ell]})(\bfx_{p+k})=\Qa_{0,t}(f)(x_{p+k}).
\]
For $0\le j\le k$, recalling \eqref{eq:def-Fpj} and combining  the semigroup property
$$\Qa_{p+j,p+\ell}=\Qa_{p+j,p+k}\Qa_{p+k,p+\ell}$$ with the formula \eqref{eq:Qapath} we check that
\begin{equation}\label{eq:Fpj-Markov}
  F^{(\ell)}_{p,p+j}(\bfx_{p+j})=\Qa_{p+j,p+\ell}(F_{[p,p+\ell]})(\bfx_{p+j})
  =Q^{k-j}\big(\Qa_{0,t}(f)\big)(x_{p+j}).
\end{equation}
Note that \eqref{eq:Fpj-Markov} with $p=j=0$ is \eqref{eq:Q0l-Markov}.
For $k<j\le \ell$, $F^{(\ell)}_{p,p+j}$ depends on the coordinates of the
paths at the times $p+k,\ldots,p+j$.

\begin{lemma}\label{lem:centred}
Assume \ref{A:lyap} and \ref{A:ground}. Let
$\eta_0\in\PV$, $n\ge1$, $0\le k\le\ell$ and
$F\in\mathcal B_{[k,\ell]}$ be fixed, and let
$\bar F^{(\ell)}_{p,q}$ be the functions
\eqref{eq:def-Fpj} associated with
\[
  \bar F:=F-\Phi_{0,\ell}(\overline\eta_n)(F).
\]
For all $p\ge0$ and $\bfx_{p+j}\in E_{p+j}$:
\begin{enumerate}[label=(\roman*)]
  \item For $0\le j\le k$,
        \begin{equation}\label{eq:gs-decay}
          \big|\bar F^{(\ell)}_{p,p+j}(\bfx_{p+j})\big|
          \le c\,e^{-\rho(k-j)}\,\eta_0(V)^{2+\kappa}\,V(x_{p+j}) .
        \end{equation}
  \item For $k<j\le \ell$,
        \[
          \big|\bar F^{(\ell)}_{p,p+j}(\bfx_{p+j})\big|\le2\,H_{\ell-j}(x_{p+j})\le c\,V(x_{p+j}) .
        \]
\end{enumerate}
\end{lemma}

The proof is given in Section~\ref{app:centred}. In other words, for all
$p\ge0$ and $1\le j\le\ell$ we have
\begin{equation}\label{eq:def-ajk}
\big|\bar F^{(\ell)}_{p,p+j}(\bfx_{p+j})\big|\le a_{j,k}\,V(x_{p+j})
\end{equation}
with the parameters
$$
  a_{j,k}:=c\,e^{-\rho(k-j)}\,\eta_0(V)^{2+\kappa}\quad\mbox{for $j\le k$}
 \andd a_{j,k}:=c~\mbox{for $j>k$}.
$$
Observe that
$$
\eqref{eq:def-QQnu}\Longrightarrow\Phi_{0,\ell}(\overline\eta_n)(F)=\overline\eta_n\Qa_{0,\ell}(F)/\overline\eta_n\Qa_{0,\ell}(1)
\andd
\eqref{eq:Markov-p}\Longrightarrow \bar F^{(\ell)}_{p,p}(\bfx_p)=\Qa_{0,\ell}(\bar F)(x_p).
$$
Combining the above with \eqref{eq:gs-decay} we find that
\begin{equation}\label{eq:Q0l-centred}
  \overline\eta_n\Qa_{0,\ell}(\bar F)=0
  \andd
  \norm{\Qa_{0,\ell}(\bar F)}_V\le c\,e^{-\rho k}\,\eta_0(V)^{2+\kappa}.
\end{equation}
\subsubsection{A ground state product martingale and moments of the weights}\label{sec:product}

By \eqref{HG1}, the identity \eqref{eq:Hident} with $l=1$ gives, for every
probability measure $\mu$ with $\mu(h)<\infty$,
\begin{equation}\label{eq:G-h}
  \mu(G)={\mu(h)}/{\phi(\mu)(h)} .
\end{equation}
For $q\ge0$ we set
\[
  \varepsilon^N_q(h):=\frac{D^N_q(h)}{\phi(\eta^N_{q-1})(h)}
  \implies 1+\varepsilon^N_q(h)=\frac{\eta^N_q(h)}{\phi(\eta^N_{q-1})(h)}>0 .
\]
Applying \eqref{eq:G-h} 
we obtain the formulae
\begin{equation}\label{eq:hproduct}
\begin{aligned}
  \gamma^N_{p,p+j}(1)&=\prod_{p\le q<p+j}\eta^N_q(G)
  =\prod_{p\le q<p+j}\frac{\eta^N_q(h)}{\phi(\eta^N_q)(h)}\\
  &=\frac{\eta^N_p(h)}{\phi(\eta^N_{p+j-1})(h)}
  \prod_{p<q<p+j}\frac{\eta^N_q(h)}{\phi(\eta^N_{q-1})(h)}
  =\frac{\eta^N_p(h)}{\phi(\eta^N_{p+j-1})(h)}
  \prod_{p<q<p+j}(1+\varepsilon^N_q(h)).
\end{aligned}
\end{equation}
\paragraph{The product martingale.} For $j\ge1$, the definition
\eqref{eq:def-gammaNpn} and \eqref{eq:G-h} with $\mu=\eta^N_{p+j-1}$ give
the one-step recursion
\[
  \gamma^N_{p,p+j}(1)\,\eta^N_{p+j}(h)
  =\gamma^N_{p,p+j-1}(1)\,\frac{\eta^N_{p+j-1}(h)}{\phi(\eta^N_{p+j-1})(h)}\,\eta^N_{p+j}(h)
  =\gamma^N_{p,p+j-1}(1)\,\eta^N_{p+j-1}(h)\,\big(1+\varepsilon^N_{p+j}(h)\big).
\]
Recalling that $\gamma^N_{p,p}(1)=1$ and using \eqref{eq:def-gammaNpn}, we obtain by induction on $j$
\begin{equation}\label{eq:hmart}
  \gamma^N_{p,p+j}(h)=\gamma^N_{p,p+j}(1)\,\eta^N_{p+j}(h)=\eta^N_p(h)\prod_{p<q\le p+j}(1+\varepsilon^N_q(h)).
\end{equation}
Dividing by $\eta^N_{p+j}(h)$, we recover \eqref{eq:hproduct}. By
\eqref{eq:cond-mean}, the factors $1+\varepsilon^N_q(h)$ have conditional mean
$1$ given $\Ta_{q-1}$. Hence, when $\eta_0(V)<\infty$, the sequence
$j\mapsto\gamma^N_{p,p+j}(h)$ is a positive martingale with respect to the
filtration $(\Ta_{p+j})_{j\ge0}$.
The localisation events below bound the denominators
$\phi(\eta^N_{q-1})(h)$ from below.

\paragraph{Localisation events.} We use the localisation events of
\cite[Sections~5.2 and~5.3]{DMsharp}. They are defined for every initial
distribution with $\eta_0(V)<\infty$, and their constants only depend on the
model and on the parameter $\iota$ introduced below. Let $\iota\ge2$ be a real
number. It can be chosen arbitrarily: the larger $\iota$, the
smaller the probability that the localisation fails, see
\eqref{eq:concentration-prime}, at the price of larger constants; it is
fixed in each proof as a function of the moment order only. We set
\begin{equation}\label{U-V-tau}
  U:=V^{1/\iota},
\end{equation}
which is a $Q$-Lyapunov function \cite[Prop.~3.8(i)]{DMsharp}. With
$a_U$ as in \eqref{eq:def-aU} and $\upsilon_U:=\eta_0(U)+a_U$, we set \cite[eq.~(40)]{DMsharp}
\begin{equation}\label{eq:def-upsUprime}
\begin{aligned}
  &\chi_U:=\max\big(\upsilon_U,\ \epsilon_U(\upsilon_U+1)+(1-\epsilon_U)a_U\big)
  \andd r_U:=(2\chi_U)^\iota\\
  &\implies \chi_U\le c\,\eta_0(V)^{1/\iota}\andd r_U\le c\,\eta_0(V).
\end{aligned}
\end{equation}
Consider the collection of events \cite[eq.~(42)]{DMsharp} defined for any $k\geq 0$ by
\begin{equation}\label{eq:defOmegaprime}
  A_k:=\big\{\phi(\eta^N_{k-1})(U)\le\chi_U\big\}\in\Ta_{k-1}.
\end{equation}
On these events, the walkers charge a fixed compact set, and they fail with a
probability which decays as an arbitrarily large power of $1/N$. In \cite{DMsharp}, the parameter $\iota$, the quantities $\chi_U$ and $r_U$, and the events $A_k$ are denoted by $\tau$, $\upsilon'_U$, $r'_*$ and $\Omega'_k$.

\begin{proposition}[{\cite[eq.~(44) and Lemma~5.3(ii)]{DMsharp}}]\label{prop:concentration}
Assume \ref{A:lyap}, \ref{A:ground} and $\eta_0(V)<\infty$. For all $k\ge0$
and $N\ge1$, we have
\begin{equation}\label{eq:concentration-prime}
  \P\left(A_k^c\right)\le c_\iota\,\eta_0(V)/N^{\iota/2},
\end{equation}
with $\iota\ge2$ as in \eqref{U-V-tau}. In addition, on the event $A_k$ we have
\[
  \phi(\eta^N_{k-1})(V\le r_U)\ge\frac12 .
\]
\end{proposition}

\paragraph{Localised martingales.} With the events \eqref{eq:defOmegaprime},
we set
$$\teps^N_q(h):=\varepsilon^N_q(h)\,\ind_{A_q}.$$
The factors $1+\teps^N_q(h)\ge0$ still have conditional mean $1$ given
$\Ta_{q-1}$, so that $$j\mapsto\eta^N_p(h)\prod_{p<q\le p+j}(1+\teps^N_q(h))$$ is
the localised version of the positive martingale above. We define the
localised weights by setting, for $p\ge0$ and $j\ge1$,
\begin{equation}\label{eq:def-hw}
  w^N_{p,p+j}:=\ind_{A_{p+j}}\,
  \frac{\eta^N_p(h)}{\phi(\eta^N_{p+j-1})(h)}\,
  \prod_{p<q<p+j}(1+\teps^N_q(h))
  \andd w^N_{p,p}:=1 .
\end{equation}
 Hence
\begin{equation}\label{eq:Apj}
  w^N_{p,p+j}=\gamma^N_{p,p+j}(1)\qquad\text{on the event}\qquad
  A_{p,p+j}:=\bigcap_{p<q\le p+j}A_q\in\Ta_{p+j-1} .
\end{equation}
With the convention $A_{p,p}:=\Omega$, this identity also holds for $j=0$,
since $w^N_{p,p}=1=\gamma^N_{p,p}(1)$. Moreover, we have
\[
  1+\teps^N_{p+j}(h)=\frac{\eta^N_{p+j}(h)}{\phi(\eta^N_{p+j-1})(h)}
  \qquad\text{on the event}\qquad A_{p+j}.
\]
Combining this identity with \eqref{eq:def-hw}, we obtain, for $j\ge1$,
\[
  w^N_{p,p+j}\;\eta^N_{p+j}(h)
  =\ind_{A_{p+j}}\;\eta^N_p(h)\prod_{p<q\le p+j}\big(1+\teps^N_q(h)\big),
\]
where the product on the right hand side is the localised version of the
martingale \eqref{eq:hmart}.
\begin{lemma}\label{lem:trunc}
Assume \ref{A:lyap}, \ref{A:ground} and $\eta_0(V)<\infty$. For all $r\ge2$
and $\iota\ge2$ there exists $c_{r,\iota}<\infty$ such that, for all $p\ge0$,
$j\ge0$ and $N\ge1$,
\begin{equation}\label{eq:trunc}
  \E\big((w^N_{p,p+j})^r\big)
  \le c_{r,\iota}\,\eta_0(V)^{r\kappa}\,
  \exp\Big(c_{r,\iota}\eta_0(V)^{r\kappa}\,{j}/{N}\Big).
\end{equation}
\end{lemma}

The proof is given in Section~\ref{app:weights}.

\paragraph{First moments off the localisation events.} On the complements
of the events $A_{p,p+\ell}$, the first moments of the weights are small,
with a polynomial dependence on the lag.

\begin{lemma}\label{lem:first-moment}
Assume \ref{A:lyap}, \ref{A:ground} and \ref{A:mom}$_{2}$. For every
$\iota\ge2$ there exists $c_\iota<\infty$ such that, for all $p\ge0$, $\ell\ge1$
and $N\ge1$,
\[
  \E\big(\gamma^N_{p,p+\ell}(1)\,\ind_{A_{p,p+\ell}^c}\big)
  \le c_\iota\,\ell\,\upsilon^{2/3+\kappa}\,
  \exp\Big(c_\iota\,{\ell\,\upsilon^{3\kappa}}/{N}\Big)/N^{\iota/6}.
\]
\end{lemma}

The proof is given in Section~\ref{app:weights}.

\subsubsection{Proofs of Lemmas~\ref{lem:trunc} and~\ref{lem:first-moment}}\label{app:weights}

\begin{proof}[Proof of Lemma~\ref{lem:trunc}]
Since $w^N_{p,p}=1$, we may assume $j\ge1$. We recall that $U=V^{1/\iota}$
is the $Q$-Lyapunov function \eqref{U-V-tau}, and that $\chi_U$, $r_U$ and
the events $A_q$ are defined in \eqref{eq:def-upsUprime} and
\eqref{eq:defOmegaprime}. Throughout the proof, $c$ denotes a constant
which may depend on $r$ and $\iota$.

 On the event $A_q$,
Proposition~\ref{prop:concentration} gives
$$\phi(\eta^N_{q-1})(V\le r_U)\ge1/2.
$$ By Assumption~\ref{A:ground},
$h\ge c_h(r_U)^{-\kappa}$ on $\{V\le r_U\}$, and $r_U\le c\,\eta_0(V)$ by
\eqref{eq:def-upsUprime}. On the event $A_q$, this implies that
\begin{equation}\label{eq:h-lower}
  \phi(\eta^N_{q-1})(h)\ge\frac{1}{2}~c_h~(r_U)^{-\kappa}\ge c\,\eta_0(V)^{-\kappa}.
\end{equation}
By Lemma~\ref{lem:h-bounded}, for $s\in\{2,r\}$ we have
$\phi(\eta^N_{q-1})(h^s)\le\norm{h}_\infty^s$.
For $x\ge-1$ and $r\ge2$ we have
\begin{equation}\label{eq:power}
  (1+x)^r\le1+r\,x+c_r\big(x^2+|x|^r\big):
\end{equation}
for $|x|\le1$ this is Taylor's formula, and for $x>1$ we have
$(1+x)^r\le2^rx^r$. 
Applying \eqref{eq:power}, the linear term
vanishes in conditional expectation, and Lemma~\ref{lem:MZ} with the exponents $s\in\{2,r\}$, applied
to the  function $\ind_{A_q}h/\phi(\eta^N_{q-1})(h)$,
gives the estimate
\[
  \E\big(|\teps^N_q(h)|^s\,\big|\,\Ta_{q-1}\big)
  \le c\,\ind_{A_q}\,\frac{\phi(\eta^N_{q-1})(h^s)}{N^{s/2}\,\phi(\eta^N_{q-1})(h)^s} .
\]
On the event $A_q$, by \eqref{eq:h-lower}, and since $s\le r$ and $N^{-s/2}\le N^{-1}$, we have
$$\frac{\phi(\eta^N_{q-1})(h^s)}{N^{s/2}\,\phi(\eta^N_{q-1})(h)^s}\leq c\,\eta_0(V)^{s\kappa}N^{-s/2}\le c\,\frac{\eta_0(V)^{r\kappa}}{N}.
$$
Therefore
\begin{align*}
  \E\big((1+\teps^N_q(h))^r\,\big|\,\Ta_{q-1}\big)
  &\le1+c\,\frac{\eta_0(V)^{r\kappa}}{N}.
\end{align*}
Conditioning successively on $\Ta_{p+j-2},\ldots,\Ta_p$, we obtain
\begin{equation}\label{eq:prod-moment}
  \E\Big(~\prod_{p<q<p+j}(1+\teps^N_q(h))^r\,\Big|\,\Ta_p~\Big)
  \le\Big(1+c\,{\eta_0(V)^{r\kappa}}/{N}\Big)^{j-1}
  \le\exp\Big(c\,{j\,\eta_0(V)^{r\kappa}}/{N}\Big).
\end{equation}

By \eqref{eq:def-hw} and \eqref{eq:h-lower} with $q=p+j$, we conclude that
\[
\begin{array}{l}
 \displaystyle  w^N_{p,p+j}\le c\,\eta_0(V)^{\kappa}\,\eta^N_p(h)\prod_{p<q<p+j}(1+\teps^N_q(h))\\
  \\
 \displaystyle \implies   \E\big((w^N_{p,p+j})^r\big)\le c\,\eta_0(V)^{r\kappa}\,
  \E\big(\eta^N_p(h)^r\big)\,\exp\Big(c\,{j\,\eta_0(V)^{r\kappa}}/{N}\Big).
\end{array}\]
We conclude with $\eta^N_p(h)\le\norm{h}_\infty$ (Lemma~\ref{lem:h-bounded}).
\end{proof}

\begin{proof}[Proof of Lemma~\ref{lem:first-moment}]
We decompose $A_{p,p+\ell}^c$ according to the first time $s+1$ at which
the localisation fails, that is into the disjoint union
\[
  A_{p,p+\ell}^c=\bigcup_{p\le s<p+\ell}B_s
  \with
  B_s:=A_{p,s}\cap A_{s+1}^c\in\Ta_s .
\]
Fix some $s$, set $j:=(p+\ell-s-1)\ge0$, and write
\[
  \gamma^N_{p,p+\ell}(1)=\gamma^N_{p,s}(1)\;\eta^N_s(G)\;\gamma^N_{s+1,p+\ell}(1).
\]
Combining \eqref{HG1} with \eqref{eq:unbiased-q} and \eqref{eq:cond-mean}  we check that
\[
  \E\big(\gamma^N_{s+1,p+\ell}(1)\,\big|\,\Ta_s\big)
  =\E\big(\eta^N_{s+1}(H_j)\,\big|\,\Ta_s\big)=\phi(\eta^N_s)(H_j)
  \andd
  \eta^N_s(G)\,\phi(\eta^N_s)(H_j)=\eta^N_s(H_{j+1}).
\]
Recall that $B_s\in\Ta_s$ and $\gamma^N_{p,s}(1)$ is $\Ta_s$-measurable and
coincides with $w^N_{p,s}$ on $A_{p,s}\supset B_s$. Combining the above with \eqref{eq:Apj},
we obtain the identity
\begin{equation}\label{eq:first-bad}
  \E\big(\gamma^N_{p,p+\ell}(1)\,\ind_{B_s}\big)
  =\E\big(w^N_{p,s}\;\eta^N_s(H_{p+\ell-s})\;\ind_{B_s}\big).
\end{equation}
Combining H\"older's inequality with the uniform estimate
$H_{p+\ell-s}\le c\,V$ and Jensen's inequality we prove that
\[
  \E\big(\gamma^N_{p,p+\ell}(1)\,\ind_{B_s}\big)
  \le c\,\norm{w^N_{p,s}}_{\L_3}\;\E\big(\eta^N_s(V^3)\big)^{1/3}\;\P(B_s)^{1/3}.
\]
Recalling that $(s-p)<\ell$ and $\eta_0(V)\le\upsilon$, by Lemma~\ref{lem:trunc}   the first factor is bounded by
\[
  c\,\upsilon^{\kappa}\exp\Big(c\,{\ell\,\upsilon^{3\kappa}}/{N}\Big).
\]
By \eqref{eq:mom-upsilon}, the second one is bounded by
$c\,\upsilon^{1/3}$. By \eqref{eq:concentration-prime},
\[
  \P(B_s)\le\P\big(A_{s+1}^c\big)\le c\,\upsilon/N^{\iota/2}.
\]
We conclude by summing over $s$.
\end{proof}

\subsection{Proofs of the deterministic estimates}\label{app:centred}

\subsubsection{Proof of Lemma~\ref{lem:h}}\label{sec:proof-lem-h}

Recall that $\lambda=1$ (Section~\ref{sec:tools}). Let $k,\tau,d\ge0$,
$\ell:=k+\tau+d$ and $f\in\mathcal B_1(E_\tau)$. Since $\eta_\infty Q=\eta_\infty$, we
have $\eta_\infty Q^l=\eta_\infty$ for every $l\ge0$, and therefore
\[
  \eta_\infty\Qa_{0,\ell}(1)=\eta_\infty Q^\ell(1)=\eta_\infty(H_\ell)=1.
\]
The function
$f_{[k,k+\tau]}$ does not depend on the coordinates $x_0,\ldots,x_{k-1}$, so
that, by \eqref{eq:Q0l-Markov},
\[
  \eta_\infty\Qa_{0,\ell}\big(f_{[k,k+\tau]}\big)
  =\eta_\infty Q^k\Big(\Qa_{0,\tau+d}\big(f_{[0,\tau]}\big)\Big)
  =\eta_\infty\Qa_{0,\tau+d}\big(f_{[0,\tau]}\big).
\]
By \eqref{eq:Qapath} and \eqref{eq:Gqn}, and by the semigroup property
$\Qa_{0,\tau+d}=\Qa_{0,\tau}\Qa_{\tau,\tau+d}$, we have
\[
  \Qa_{\tau,\tau+d}(1)(\bfx_\tau)=Q^d(1)(x_\tau)=H_d(x_\tau)
  \implies
  \Qa_{0,\tau+d}(f_{[0,\tau]})=\Qa_{0,\tau}\big(f\,(H_d)_{[\tau]}\big).
\]
By the definition
\eqref{eq:def-QQnu}, we conclude that
\[
  \Phi_{0,\ell}(\eta_\infty)\big(f_{[k,k+\tau]}\big)
  =\eta_\infty\Qa_{0,\tau}\big(f\,(H_d)_{[\tau]}\big).
\]
On the other hand, by \eqref{eq:def-pij},
$\PP^h_{\tau}(f)=\eta_\infty\Qa_{0,\tau}\big(f\,h_{[\tau]}\big)$. Since $|f|\le1$ and
$\eta_\infty Q^\tau=\eta_\infty$, we obtain
\[
  \big|\Phi_{0,\ell}(\eta_\infty)\big(f_{[k,k+\tau]}\big)-\PP^h_{\tau}(f)\big|
  \le\eta_\infty\Qa_{0,\tau}\big(|H_d-h|_{[\tau]}\big)
  =\eta_\infty Q^\tau\big(|H_d-h|\big)=\eta_\infty\big(|H_d-h|\big),
\]
and \eqref{eq:bias-end} follows from \eqref{eq:H-to-h}, since
$\eta_\infty(V)<\infty$.

\hfill$\qed$

\subsubsection{Proofs of Lemmas~\ref{lem:bias} and~\ref{lem:centred}}

Throughout this subsection, $0\le k\le\ell=k+t$, and
$F=f_{[k,k+t]}\in\mathcal B_{[k,k+t]}$, for some $f\in\mathcal B_1(E_t)$.
Using \eqref{eq:QQnu-reduction} we check that $$
\Phi_{0,k+t}(\eta_\infty)(F)=\Phi_{0,t}(\eta_\infty)(f) \andd
|\Qa_{0,t}(f)|\le\Qa_{0,t}(1)=H_{t}\le c\,V.
$$

\begin{proof}[Proof of Lemma~\ref{lem:bias}]
Applying \eqref{eq:QQnu-reduction}
 to $\mu$ and to $\eta_\infty$ gives
\begin{eqnarray*}
  \Phi_{0,k+t}(\mu)(F)-\Phi_{0,k+t}(\eta_\infty)(F)
  &=&
  \frac{(\phi^k(\mu)-\eta_\infty)\,\Qa_{0,t}(f-\Phi_{0,t}(\eta_\infty)(f))}{\phi^k(\mu)(H_{t})} .
\end{eqnarray*}
Since we have
$$|\Qa_{0,t}(f-\Phi_{0,t}(\eta_\infty)(f))|\le2H_{t}\le c\,V,
$$ the estimate
\eqref{eq:bias-init} follows from \eqref{eq:mass}.
\end{proof}

\begin{proof}[Proof of Lemma~\ref{lem:centred}]
 By   \eqref{eq:QQnu-reduction} we have
$$
\displaystyle F(\bfx_{k+t})=f_{[k,k+t]}(\bfx_{k+t})=f(x_k,\ldots,x_{k+t})\Longrightarrow \displaystyle\Phi_{0,k+t}(\overline\eta_n)(F)=\Phi_{0,t}\big(\phi^k(\overline\eta_n)\big)(f).
$$ 
Consider the centred functions
$$
\begin{array}{l}
\displaystyle
\bar f:=f-\Phi_{0,t}\big(\phi^k(\overline\eta_n)\big)(f)\andd \bar F:=F-\Phi_{0,k+t}(\overline\eta_n)(F)\\
\\
\displaystyle\Longrightarrow\quad |\Qa_{0,t}(\bar f)|\le2H_{t}\le c\,V\andd
  \phi^k(\overline\eta_n)\Qa_{0,t}(\bar f)=0=\overline\eta_n\Qa_{0,k+t}(\bar F)
\end{array}
$$ 
(i) Let $0\le j\le k=j+s$.  Combining
\eqref{eq:Fpj-Markov} applied to $\bar F$ with
\eqref{eq:HlPl} and \eqref{eq:local}, we check that
\begin{eqnarray*}
  \bar F^{(\ell)}_{p,p+j}(\bfx_{p+j})
  &=&Q^s\big(\Qa_{0,t}(\bar f)\big)(x_{p+j})
  =H_s(x_{p+j})\,P_s\big(\Qa_{0,t}(\bar f)\big)(x_{p+j})\\
  &=&H_s(x_{p+j})\,\Big[P_s\big(\Qa_{0,t}(\bar f)\big)(x_{p+j})
      -\phi^s\big(\phi^j(\overline\eta_n)\big)\Qa_{0,t}(\bar f)\Big]\\
      &=&J^{\phi^j(\overline\eta_n)}_s\big(\Qa_{0,t}(\bar f)\big)(x_{p+j}) .
\end{eqnarray*}
Since $\norm{\Qa_{0,t}(\bar f)}_V\le c$, \eqref{Feta-v} gives
$$
  \big|\bar F^{(\ell)}_{p,p+j}(\bfx_{p+j})\big|
  \le c\,e^{-\rho s}\,\Big(1+\frac{\phi^j(\overline\eta_n)(V)}{\phi^j(\overline\eta_n)(H_s)}\Big)\,V(x_{p+j}).
$$
On the other hand, by \eqref{eq:lstep} we have
$$
  \phi^j(\overline\eta_n)(V)\le\overline\eta_n(V)+a_V\le\eta_0(V)+2a_V\le(1+2a_V)\,\eta_0(V),
$$
and \eqref{eq:gs-decay} follows directly from \eqref{eq:mass}.

(ii) Combining 
\eqref{eq:Gqn} with \eqref{eq:def-Fpj2} and Lemma~\ref{lem:H}(i) we check that
\begin{eqnarray*}
  |\bar F^{(\ell)}_{p,p+j}|&\le&2\,\Qa_{p+j,p+\ell}(1)\\
  \Qa_{p+j,p+\ell}(1)(\bfx_{p+j})&=&Q^{\ell-j}(1)(x_{p+j})
  =H_{\ell-j}(x_{p+j})\le c\,V(x_{p+j}) .
\end{eqnarray*}
\end{proof}
\subsubsection{Proof of Lemma~\ref{lem:mixture0}}\label{sec:proof-cor-lagged}

We prove \eqref{eq:bias-mixture} together with the following estimate, used
in Section~\ref{ta:proof-lagged-general}: for all $n\ge1$, $\ell_0\in\{0,\ell\}$,
$0\le k\le\ell$, $F\in\mathcal B_{[k,\ell]}$ and $p\ge0$,
\begin{equation}\label{eq:bias-mixture-p}
  \big|\Phi_{0,\ell}(\eta_p)(F)-\Phi^{(\ell_0,n)}_{0,\ell}(F)\big|
  \le c\,\eta_0(V)^{5+3\kappa}\,e^{-\rho k}\Big(e^{-\rho p}+\frac1n\Big).
\end{equation}

\begin{proof}[Proof of Lemma~\ref{lem:mixture0} and of \eqref{eq:bias-mixture-p}]
Let $p\ge0$. Since $\phi^k(\eta_p)=\eta_{p+k}$ and, by \eqref{eq:lstep},
\[
  \eta_{p+k}(V)\le\eta_0(V)+a_V\le c\,\eta_0(V),
\]
the estimate \eqref{eq:bias-init} with $\mu=\eta_p$ gives
\[
  \big|\Phi_{0,\ell}(\eta_p)(F)-\Phi_{0,\ell}(\eta_\infty)(F)\big|
  \le c\,\eta_0(V)^{1+\kappa}\,\vnorm{\eta_{p+k}-\eta_\infty}_V .
\]
By \eqref{3rd-expo} with $\mu=\eta_0$, and since $\vnorm{\eta_0-\eta_\infty}_V\le c\,\eta_0(V)$, we
obtain
\begin{equation}\label{eq:bias-p-mix}
  \big|\Phi_{0,\ell}(\eta_p)(F)-\Phi_{0,\ell}(\eta_\infty)(F)\big|
  \le c\,e^{-\rho(p+k)}\,\eta_0(V)^{3+2\kappa}.
\end{equation}
By \eqref{eq:def-lagged2}, $\Phi^{(\ell_0,n)}_{0,\ell}(F)$ is the average of the
quantities $\Phi_{0,\ell}(\eta_p)(F)$, $0\le p<n$, with the weights
\[
  w_p:=\frac{\eta_{p+\ell_0}\big(Q^{\ell_1}(1)\big)}{\sum_{0\le q<n}\eta_{q+\ell_0}\big(Q^{\ell_1}(1)\big)}
  =\frac{\eta_{p+\ell_0}(H_{\ell_1})}{\sum_{0\le q<n}\eta_{q+\ell_0}(H_{\ell_1})},
  \with \ell_1:=\ell-\ell_0\in\{0,\ell\},
\]
so that $w_p=1/n$ for $\ell_0=\ell$.
By Lemma~\ref{lem:H}(i) and \eqref{eq:lstep} for the first estimate, and by
\eqref{eq:mass} and \eqref{eq:lstep} for the second one, we have
\begin{align*}
  \eta_{p+\ell_0}(H_{\ell_1})&\le c\,\eta_{p+\ell_0}(V)\le c\,\eta_0(V),\\
  \eta_{q+\ell_0}(H_{\ell_1})&\ge c\,\eta_{q+\ell_0}(V)^{-(1+\kappa)}\ge c\,\eta_0(V)^{-(1+\kappa)}.
\end{align*}
Hence $w_p\le c\,\eta_0(V)^{2+\kappa}/n$, and \eqref{eq:bias-p-mix} gives
\[
  \big|\Phi^{(\ell_0,n)}_{0,\ell}(F)-\Phi_{0,\ell}(\eta_\infty)(F)\big|
  \le\sum_{0\le p<n}w_p\,\big|\Phi_{0,\ell}(\eta_p)(F)-\Phi_{0,\ell}(\eta_\infty)(F)\big|
  \le c\,\eta_0(V)^{5+3\kappa}\,\frac{e^{-\rho k}}{n}\sum_{p\ge0}e^{-\rho p},
\]
which is \eqref{eq:bias-mixture}. The estimate \eqref{eq:bias-mixture-p}
follows from \eqref{eq:bias-p-mix}, \eqref{eq:bias-mixture} and the triangle
inequality.
\end{proof}

\subsection{Localised window measures}\label{app:lagged}

In this section, we consider the lagged particle measures, that is
$\ell_0=0$, and we write
\begin{equation}\label{eq:def-Gamma-avg}
  \WW^{(n,N)}_{0,\ell}=\frac{\Gamma^{(\ell,N)}_{n}}{\Gamma^{(\ell,N)}_{n}(1)}
  \with
  \Gamma^{(\ell,N)}_{n}:=\frac1n\sum_{0\le p<n}\Gamma^N_{p,p+\ell},
\end{equation}
with the unnormalised window measures \eqref{eq:def-GammaNpn}. By
\eqref{eq:eta_bar}, the limit of $\WW^{(n,N)}_{0,\ell}$ as $N\to\infty$ is
$\Phi_{0,\ell}(\overline\eta_n)$. The second estimate of Proposition~\ref{prop:lagged-window}
is also used in Section~\ref{ta:proof-lagged-general}. All the estimates of this section are uniform with respect to
the starting times of the windows.

Throughout this section and Sections~\ref{ta:app}--\ref{app:proof-thm-ii}, $\iota\ge2$ is the localisation
parameter of Section~\ref{sec:product}, $U=V^{1/\iota}$ is the $Q$-Lyapunov
function \eqref{U-V-tau}, and $A_k$ and $r_U$ are the events and the radius
defined in \eqref{eq:defOmegaprime} and \eqref{eq:def-upsUprime}. Unless
otherwise stated, the results of these sections hold for every
$\iota\ge2$, with constants depending on $\iota$; the parameter $\iota$ is
chosen as a function of the moment order in the proofs of the main results.

\subsubsection{Localised unnormalised window measures}\label{sec:lagged}

Throughout this subsection, $0\le k\le \ell$,
$F\in\mathcal B_{[k,\ell]}$ and $n\ge1$ are fixed,
the walkers are i.i.d.\ with law $\eta_0$ at time
$0$, and $\bar F$ is the centred function of
Lemma~\ref{lem:centred}. Since $\WW^{(n,N)}_{0,\ell}$
is a probability measure, we have
\[
  \WW^{(n,N)}_{0,\ell}(\bar F)=\WW^{(n,N)}_{0,\ell}(F)-\Phi_{0,\ell}(\overline\eta_n)(F),
\]
and the first order expansion
\begin{equation}\label{eq:err-ratio}
\begin{array}{l}
 \displaystyle  \WW^{(n,N)}_{0,\ell}(\bar F)
  ={\Gamma^{(\ell,N)}_{n}(\bar F)}/{\Gamma^{(\ell,N)}_{n}(1)}\\
  \\
 \displaystyle \Longrightarrow \quad\overline\eta_n(H_\ell)~  \WW^{(n,N)}_{0,\ell}(\bar F)
=\Gamma^{(\ell,N)}_{n}(\bar F)- \WW^{(n,N)}_{0,\ell}(\bar F)\,\big(\Gamma^{(\ell,N)}_{n}(1)-\overline\eta_n(H_\ell)\big).
  \end{array}
\end{equation}
By \cite[Lemma~4.1(ii), eq.~(27) and proof of Lemma~4.7]{DMsharp}, recalled in \eqref{eq:lstep}
and \eqref{eq:mass} (Section~\ref{sec:tools}), for every $p$, we have the estimate
\begin{equation}\label{eq:z-lower}
\eta_p(H_\ell)\ge c\,\eta_0(V)^{-(1+\kappa)}\implies
  \frac{1}{\overline\eta_n(H_\ell)}\le c\,\eta_0(V)^{1+\kappa}.
\end{equation}

Now we turn to $\L_r$-estimates. Let $\iota\ge2$, to be chosen later as a
function of $m$ only, and let $w^N_{p,p+j}$ and $A_{p,p+j}$ be the localised
weights and the events of Section~\ref{sec:product}. Replacing in
\eqref{eq:lagged-decomp} the weights $\gamma^N_{p,q}(1)$ by the localised
weights, we define the localised unnormalised window measures by setting, for
$p\ge0$ and every bounded measurable function $F$ on $E_\ell$,
\begin{equation}\label{eq:def-hatY}
  \widehat\Gamma^N_{p,p+\ell}(F):=\eta^N_p\,\Qa_{0,\ell}(F)
  +\sum_{j=1}^\ell\,w^N_{p,p+j}\,\DD^N_{p+j}\big(F^{(\ell)}_{p,p+j}\big)
  \andd
  \widehat\Gamma^{(\ell,N)}_{n}:=\frac1n\sum_{0\le p<n}\widehat\Gamma^N_{p,p+\ell}.
\end{equation}
For the constant function $1$, we have $$\Qa_{0,\ell}(1)=H_\ell\andd\DD^N_{p+j}\big(\Qa_{p+j,p+\ell}(1)\big)=D^N_{p+j}(H_{\ell-j}).$$ By
\eqref{eq:lagged-decomp}, written with $q=p+j$, and \eqref{eq:Apj}, and since
$A_{p,p+\ell}\subset A_{p,p+j}$ for $j\le \ell$, we have
\begin{equation}\label{eq:Y-hatY}
  \Gamma^N_{p,p+\ell}=\widehat\Gamma^N_{p,p+\ell}
  \qquad\text{on the event}\qquad A_{p,p+\ell}.
\end{equation}
Averaging \eqref{eq:def-hatY} over $0\le p<n$, we have, for every bounded
measurable function $F$ on $E_\ell$,
\[
  \widehat\Gamma^{(\ell,N)}_{n}(F)-\overline\eta_n\Qa_{0,\ell}(F)
  =\frac1n\sum_{0\le p<n}\big(\widehat\Gamma^N_{p,p+\ell}-\eta_p\Qa_{0,\ell}\big)(F).
\]
When we take $\bar F$ in place of $F$, we have $\overline\eta_n\Qa_{0,\ell}(\bar F)=0$
by \eqref{eq:Q0l-centred}, and when we take the constant function $1$, we have
$\overline\eta_n\Qa_{0,\ell}(1)=\overline\eta_n(H_\ell)$. Hence
\begin{equation}\label{eq:hatY-centred}
\begin{aligned}
  \widehat\Gamma^{(\ell,N)}_{n}(\bar F)
  &=\frac1n\sum_{0\le p<n}\big(\widehat\Gamma^N_{p,p+\ell}-\eta_p\Qa_{0,\ell}\big)(\bar F),\\
  \widehat\Gamma^{(\ell,N)}_{n}(1)-\overline\eta_n(H_\ell)
  &=\frac1n\sum_{0\le p<n}\big(\widehat\Gamma^N_{p,p+\ell}-\eta_p\Qa_{0,\ell}\big)(1).
\end{aligned}
\end{equation}

\begin{proposition}\label{prop:lagged-window}
Let $r\ge2$ and assume \ref{A:lyap}, \ref{A:ground} and \ref{A:mom}$_{r}$.
For all $0\le k\le\ell$, $F\in\mathcal B_{[k,\ell]}$, $n\ge1$, $p\ge0$ and
$N\ge1$ such that $\ell\,\upsilon^{2r\kappa}\le N$, the centred function
$\bar F$ of Lemma~\ref{lem:centred} satisfies
\[
  \norm{\big(\widehat\Gamma^N_{p,p+\ell}-\eta_p\Qa_{0,\ell}\big)(\bar F)}_{\L_r}
  \le c_{r,\iota}\,\upsilon^{4+3\kappa+1/r}\,\sqrt{\frac{1+\ell-k}{N}}.
\]
In addition, we have
\[
  \norm{\big(\widehat\Gamma^N_{p,p+\ell}-\eta_p\Qa_{0,\ell}\big)(1)}_{\L_r}
  \le c_{r,\iota}\,\upsilon^{2+2\kappa+1/r}\,\frac{1+\sqrt \ell}{\sqrt N}.
\]
\end{proposition}

\subsubsection{Proof of Proposition~\ref{prop:lagged-window}}

\begin{proof}
By \eqref{eq:def-hatY}, we have
$$
\begin{array}{l}
  \displaystyle \widehat\Gamma^N_{p,p+\ell}(\bar F)-\eta_p\Qa_{0,\ell}(\bar F)\\
\\ \displaystyle =(\eta^N_p-\eta_p)\Qa_{0,\ell}(\bar F)
  +\sum_{j=1}^\ell\,M^{(\ell)}_{p,p+j}\with
    M^{(\ell)}_{p,p+j}:=w^N_{p,p+j}\,\DD^N_{p+j}\big(\bar F^{(\ell)}_{p,p+j}\big).
\end{array}
$$
Combining Theorem~\ref{thm:main} with \eqref{eq:Q0l-centred} and Lemma~\ref{lem:H}(i), we check that
$$
  \norm{(\eta^N_p-\eta_p)\Qa_{0,\ell}(\bar F)}_{\L_r}\leq c_r\,\upsilon^{4+3\kappa+1/r}N^{-1/2}\andd
  \norm{(\eta^N_p-\eta_p)(H_\ell)}_{\L_r}\leq c_r\,\upsilon^{2+2\kappa+1/r}N^{-1/2}.
$$
By \eqref{eq:def-ajk}, Lemma~\ref{lem:MZ} and the identity
\[
  \Phi_{p+j}(\QQ^N_{p+j-1})(V^r_{[p+j]})=\phi(\eta^N_{p+j-1})(V^r),
\]
we have
$$
  \norm{M^{(\ell)}_{p,p+j}}_{\L_r}^r
  \le c_{r}\,\frac{a_{j,k}^r}{N^{r/2}}\,
  \E\Big((w^N_{p,p+j})^r\,\phi(\eta^N_{p+j-1})(V^r)\Big).
$$
Note that
$$
 j\,\eta_0(V)^{2r\kappa}\le\ell\,\upsilon^{2r\kappa}\le N.
$$
Thus, by Lemma~\ref{lem:trunc} with the exponent $2r$ and by
\eqref{eq:mom-upsilon} with $q=2r$ we have
$$\E\big((w^N_{p,p+j})^{2r}\big)^{1/2}\le c_{r,\iota}\,\upsilon^{r\kappa}\andd \E\big(\phi(\eta^N_{p+j-1})(V^{2r})\big)^{1/2}\le c\,\upsilon^{1/2}.
$$ By the
Cauchy--Schwarz inequality, this yields
$$
  \norm{M^{(\ell)}_{p,p+j}}_{\L_r}\le c_{r,\iota}\,a_{j,k}~{\upsilon^{\kappa+1/(2r)}}/{\sqrt N}.
$$
Applying \eqref{eq:Rio} and recalling the definition of the parameters $a_{j,k}$, we conclude that
\[
 \sqrt N \Big\|\sum_{j=1}^{\ell}M^{(\ell)}_{p,p+j}\Big\|_{\L_r}~\le~c_{r,\iota}\,\upsilon^{\kappa+1/(2r)}\Big(\sum_{j=1}^{\ell}a_{j,k}^2\Big)^{1/2}
  \le c_{r,\iota}~\upsilon^{\kappa+1/(2r)}\Big(\upsilon^{2(2+\kappa)}+\ell-k\Big)^{1/2}.
\]
Since $\kappa+1/(2r)\le2+2\kappa+1/r$ and $\upsilon\ge1$, this gives the first estimate. The second one
follows in the same way, with a constant $c$ in place of $a_{j,k}$ for all $1\le j\le \ell$,
since we have $\Qa_{p+j,p+\ell}(1)=H_{\ell-j}\le c\,V$ by Lemma~\ref{lem:H}(i).
\end{proof}

\subsubsection{Second order expansion of the ratio}\label{sec:proof-lagged-Lm}

\begin{lemma}\label{lem:ratio}
Let $m\ge2$ and $\iota\ge2$, and assume \ref{A:lyap}, \ref{A:ground} and
\ref{A:mom}$_{2m}$. For all $\ell\ge1$, $0\le k\le\ell$, $F\in\mathcal B_{[k,\ell]}$ and
$n,N\ge1$ such that $\ell\,\upsilon^{4m\kappa}\le N$, we have the
second order expansion
\begin{equation}\label{eq:expansion}
  |\WW^{(n,N)}_{0,\ell}(\bar F)|
  \le a^{(\ell,N)}_{n}(\bar F)+a^{(\ell,N)}_{n}(\bar F)\,b^{(\ell,N)}_{n}+2\,\big(b^{(\ell,N)}_{n}\big)^2
\end{equation}
with
$$
a^{(\ell,N)}_{n}(\bar F):=\frac{|\widehat\Gamma^{(\ell,N)}_{n}(\bar F)|}{\overline\eta_n(H_\ell)}
+\Big(2\wedge\frac{R^{(\ell,N)}_{n}}{\overline\eta_n(H_\ell)}\Big)\andd
b^{(\ell,N)}_{n}:=\frac{|\widehat\Gamma^{(\ell,N)}_{n}(1)-\overline\eta_n(H_\ell)|}{\overline\eta_n(H_\ell)},
$$
and a non-negative remainder term $R^{(\ell,N)}_{n}$ such that
\begin{equation}\label{eq:ER}
  {\E\big(R^{(\ell,N)}_{n}\big)}/{\overline\eta_n(H_\ell)}\le c_{m,\iota}\,\upsilon^{6+4\kappa+1/(2m)}\;\ell/N^{\iota/6} .
\end{equation}
\end{lemma}

\begin{proof}
Since $\upsilon\ge1$, we have $\ell\le\ell\,\upsilon^{4m\kappa}\le N$. We define the contributions
of the windows on which the localisation fails, that is on the events
$A_{p,p+\ell}^c$, by
\[
  \Gamma^{(\ell,N)}_{n,{\rm b}}:=\frac1n\sum_{0\le p<n}\ind_{A_{p,p+\ell}^c}\,\Gamma^N_{p,p+\ell}
  \andd
  \widehat\Gamma^{(\ell,N)}_{n,{\rm b}}:=\frac1n\sum_{0\le p<n}\ind_{A_{p,p+\ell}^c}\,\widehat\Gamma^N_{p,p+\ell},
\]
with the localised unnormalised window measures $\widehat\Gamma^N_{p,p+\ell}$ defined
in~\eqref{eq:def-hatY}, which coincide with $\Gamma^N_{p,p+\ell}$ on $A_{p,p+\ell}$
by \eqref{eq:Y-hatY}. Thus, for every $p\ge0$ we have
\[
  \Gamma^N_{p,p+\ell}
  =\ind_{A_{p,p+\ell}}\,\widehat\Gamma^N_{p,p+\ell}+\ind_{A_{p,p+\ell}^c}\,\Gamma^N_{p,p+\ell}
  =\widehat\Gamma^N_{p,p+\ell}+\ind_{A_{p,p+\ell}^c}\,\Gamma^N_{p,p+\ell}
  -\ind_{A_{p,p+\ell}^c}\,\widehat\Gamma^N_{p,p+\ell}.
\]
Averaging over $0\le p<n$ we conclude that
\[
  \Gamma^{(\ell,N)}_{n}=\widehat\Gamma^{(\ell,N)}_{n}+\Gamma^{(\ell,N)}_{n,{\rm b}}-\widehat\Gamma^{(\ell,N)}_{n,{\rm b}} .
\]
Observe that 
$$|\Gamma^{(\ell,N)}_{n,{\rm b}}(\bar F)|\le2\,\Gamma^{(\ell,N)}_{n,{\rm b}}(1)\andd |\WW^{(n,N)}_{0,\ell}(\bar F)|\le2.
$$ 
Therefore, combining the above decomposition with \eqref{eq:err-ratio} we check that
\begin{equation}\label{eq:key}
\overline\eta_n(H_\ell)\,|\WW^{(n,N)}_{0,\ell}(\bar F)|\le\big|\widehat\Gamma^{(\ell,N)}_{n}(\bar F)\big|+|\WW^{(n,N)}_{0,\ell}(\bar F)|\,\big|\widehat\Gamma^{(\ell,N)}_{n}(1)-\overline\eta_n(H_\ell)\big|+R^{(\ell,N)}_{n}
\end{equation}
with the remainder term
$$
R^{(\ell,N)}_{n}:=4\,\Gamma^{(\ell,N)}_{n,{\rm b}}(1)+\big|\widehat\Gamma^{(\ell,N)}_{n,{\rm b}}(\bar F)\big|+2\,\big|\widehat\Gamma^{(\ell,N)}_{n,{\rm b}}(1)\big|.
$$
The remainder $R^{(\ell,N)}_{n}$ contains the weights on the events $A_{p,p+\ell}^c$, for which
we only control first moments. Set $I:=|\WW^{(n,N)}_{0,\ell}(\bar F)|$, and write
$a$ and $b$ for $a^{(\ell,N)}_{n}(\bar F)$ and $b^{(\ell,N)}_{n}$. 

Dividing
\eqref{eq:key} by $\overline\eta_n(H_\ell)$, we may replace
$R^{(\ell,N)}_{n}/\overline\eta_n(H_\ell)$ by
$2\wedge R^{(\ell,N)}_{n}/\overline\eta_n(H_\ell)$. To check this claim note that  $I\le2$ and the
resulting inequality is trivial when we have
$R^{(\ell,N)}_{n}/\overline\eta_n(H_\ell)>2$. 
We also have
\begin{equation}\label{eq:key2}
  I\le a+b\,I\le a+2b
  \implies
  I\le a+b\,(a+2b)=a+a\,b+2\,b^2\Longrightarrow  \eqref{eq:expansion}.
\end{equation}

Recalling that $\Gamma^N_{p,p+\ell}(1)=\gamma^N_{p,p+\ell}(1)$ and
$\ell\,\upsilon^{3\kappa}\le\ell\,\upsilon^{4m\kappa}\le N$,  using Lemma~\ref{lem:first-moment} we check that
\[
  \E\big(\Gamma^{(\ell,N)}_{n,{\rm b}}(1)\big)\le c_\iota\,\ell\,\upsilon^{2/3+\kappa}/N^{\iota/6}.
\]
On the other hand by
\eqref{eq:Q0l-centred} we have the rather crude estimate
\begin{equation}\label{eq:PApj-0}
|\eta_p\Qa_{0,\ell}(\bar F)|\le\norm{\Qa_{0,\ell}(\bar F)}_V\,\eta_p(V)\le c\,\upsilon^{3+\kappa}\andd|\eta_p(H_\ell)|\le c\,\eta_p(V)\le c\,\upsilon.
\end{equation}
In addition we have
\begin{equation}\label{eq:PApj}
A_{p,p+\ell}^c=\bigcup_{p<q\le p+\ell}A_q^c\andd
\eqref{eq:concentration-prime}\Longrightarrow
  \P\big(A_{p,p+\ell}^c\big)\le c_\iota\,\ell\,\eta_0(V)/N^{\iota/2}.
\end{equation}
By the Cauchy--Schwarz inequality, the estimate \eqref{eq:PApj-0}, \eqref{eq:PApj},
Proposition~\ref{prop:lagged-window} with $r=2m$ and $\ell\le N$, we have
\begin{align*}
  \E\big|\widehat\Gamma^{(\ell,N)}_{n,{\rm b}}(\bar F)\big|+\E\big|\widehat\Gamma^{(\ell,N)}_{n,{\rm b}}(1)\big|&\le\sup_{p\ge0}\Big[\P\big(A_{p,p+\ell}^c\big)^{1/2}
  \Big(c\,\upsilon^{3+\kappa}+\norm{\widehat\Gamma^N_{p,p+\ell}(\bar F)-\eta_p\Qa_{0,\ell}(\bar F)}_{\L_{2m}}\\
  &\hspace{6cm}+\norm{\widehat\Gamma^N_{p,p+\ell}(1)-\eta_p(H_\ell)}_{\L_{2m}}\Big)\Big]\\
  &\le c_{m,\iota}\,\big(\ell\,\upsilon\,N^{-\iota/2}\big)^{1/2}\,\upsilon^{4+3\kappa+1/(2m)} .
\end{align*}
Combining these estimates with \eqref{eq:z-lower}, we obtain \eqref{eq:ER}.
\end{proof}

The truncated remainder terms are controlled with the following elementary
estimate. For any $r\ge1$ and any non-negative random variable $X$, since
$(2\wedge x)^r\le2^{r-1}x$ for $x\ge0$, we have
\begin{equation}\label{eq:trunc-moment}
  \norm{2\wedge X}_{\L_r}\le2\,\E(X)^{1/r}.
\end{equation}

\subsection{Time-averaged decompositions}\label{ta:app}

Recall that $\lambda=1$. The walkers
are i.i.d.\ with law $\eta_0$ at time $0$. With $\sigma_n$ as in
\eqref{ta:def-sigma}, we set, for any $j\ge0$ and $n,N\ge1$,
\begin{equation}\label{eq:sigma-nN}
  \sigma_{n,N}(j):=\frac{\sigma_n(j)}{\sqrt{n\,N}}\andd
  \overline\eta^N_n:=\frac1n\sum_{0\le p<n}\eta^N_p.
\end{equation}
This section is organised as follows. Section~\ref{ta:sec-second} writes the
errors $\eta^N_p-\eta_p$ as telescoping sums of the local sampling errors.
Section~\ref{ta:sec-loc} introduces the localisation events and the moment
estimates. Section~\ref{ta:sec-first-second} bounds the first and second order
terms of these sums. Section~\ref{41-prop-dmc} deduces the estimates of the time
averages $\overline\eta^N_n$ and of the bias of the walkers. Finally,
Section~\ref{ta:sec-reorder} writes the local errors of the windows as a
martingale in the terminal time.

\subsubsection{A telescoping decomposition}\label{ta:sec-second}

For $k\ge0$ we set
\[
  \mu^N_k:=\phi(\eta^N_{k-1})\implies D^N_k=\eta^N_k-\mu^N_k
  \andd \mu^N_0=\eta_0 .
\]
The measure $\mu^N_k$ is a $\Ta_{k-1}$-measurable random probability measure. By \eqref{eq:lstep}, it belongs to $\PV$. For
$0\le k\le p$, we set $l:=p-k$. We consider the random signed measures $\Delta^N_{k,p}$
and the $\Ta_{k-1}$-measurable random operators $J^N_{k,p}$ defined by
\[
  \Delta^N_{k,p}:=\phi^{l}(\eta^N_k)-\phi^{l}(\mu^N_k)
  \andd J^N_{k,p}:=J^{\mu^N_k}_{l},
\]
where $J^\eta_l$ are the operators \eqref{eq:local}. Since
$\phi^{l}(\mu^N_k)=\phi^{l+1}(\eta^N_{k-1})$ and $\mu^N_0=\eta_0$, we have the
telescoping sum between signed measures 
\begin{equation}\label{ta:telescope}
  \eta^N_p-\eta_p=\sum_{k=0}^p\Delta^N_{k,p}
  \andd
  \Delta^N_{k,p}=\frac{D^N_kJ^N_{k,p}}{\eta^N_k(H_{l})}.
\end{equation}
With the events $A_k$ and the radius $r_U$ recalled above, we also consider the events
\begin{equation}\label{ta:def-G}
  A^+_k:=A_k\cap\Big\{\eta^N_k\big(V\le r_U\big)\ge 1/4\Big\}\in\Ta_k .
\end{equation}
For $f\in\BV$ and $0\le k\le p$, we define
\begin{equation}\label{ta:def-L}
  L^N_{k,p}(f):=\ind_{A_k}\,\frac{J^N_{k,p}(f)}{\mu^N_k(H_{l})}
  \andd
  B^N_{k,p}(f):=\Delta^N_{k,p}(f)-D^N_k\big(L^N_{k,p}(f)\big).
\end{equation}
The function $L^N_{k,p}(f)$ is $\Ta_{k-1}$-measurable, and we have the
decomposition
\begin{equation}\label{ta:Delta-LB}
\eqref{ta:def-L} \Longleftrightarrow \Delta^N_{k,p}(f)=D^N_k\big(L^N_{k,p}(f)\big)+B^N_{k,p}(f).
\end{equation}
For $n\ge1$ and $0\le k<n$, we also set
\begin{equation}\label{ta:def-Lk}
  L^N_k(f):=\sum_{k\le p<n}L^N_{k,p}(f),
\end{equation}
which is a $\Ta_{k-1}$-measurable random function. Exchanging the sums over $k$ and $p$, we have
\begin{equation}\label{ta:sum-Lk}
  \sum_{0\le p<n}\ \sum_{k=0}^pD^N_k\big(L^N_{k,p}(f)\big)=\sum_{0\le k<n}D^N_k\big(L^N_k(f)\big).
\end{equation}
On the other hand, we have
\[
  \frac{1}{\eta^N_k(H_{l})}=\frac{1}{\mu^N_k(H_{l})}
  -\frac{D^N_k(H_{l})}{\eta^N_k(H_{l})\,\mu^N_k(H_{l})} .
\]
Multiplying by $D^N_k(J^N_{k,p}(f))$ and using \eqref{ta:telescope}, we obtain
\begin{equation}\label{rerefBL}
  \Delta^N_{k,p}(f)=\frac{D^N_k\big(J^N_{k,p}(f)\big)}{\mu^N_k(H_l)}
  -\frac{D^N_k\big(J^N_{k,p}(f)\big)\,D^N_k(H_l)}{\eta^N_k(H_l)\,\mu^N_k(H_l)}.
\end{equation}
By \eqref{ta:def-L}, we also have
\begin{equation}\label{rerefBL-2}
D^N_k\big(L^N_{k,p}(f)\big)=\ind_{A_k}\,\frac{D^N_k\big(J^N_{k,p}(f)\big)}{\mu^N_k(H_l)}.
\end{equation}
On the event $A_k^c$, we have $L^N_{k,p}(f)=0$, so that $B^N_{k,p}(f)=\Delta^N_{k,p}(f)$.
On the event $A_k$, we subtract \eqref{rerefBL-2} from \eqref{rerefBL}.
By \eqref{ta:Delta-LB}, we conclude that
\[
  B^N_{k,p}(f)=\ind_{A_k^c}\,\Delta^N_{k,p}(f)
  -\ind_{A_k}\,\frac{D^N_k\big(J^N_{k,p}(f)\big)\,D^N_k(H_l)}{\eta^N_k(H_l)\,\mu^N_k(H_l)} .
\]

The event $A^+_k\subset A_k$ is only used to bound $\eta^N_k(H_l)$ from below
(Lemma~\ref{ta:lem-loc}(ii)). We split $B^N_{k,p}(f)$ according to this event:
\begin{equation}\label{ta:B}
  B^N_{k,p}(f)=B^{N,{\rm a}}_{k,p}(f)+B^{N,{\rm b}}_{k,p}(f),
\end{equation}
where, since $A^+_k\subset A_k$, the last display and \eqref{rerefBL-2} give
\begin{equation}\label{ta:B-1}
  B^{N,{\rm a}}_{k,p}(f):=\ind_{A^+_k}\,B^N_{k,p}(f)
  =-\ind_{A^+_k}\,\frac{D^N_k\big(J^N_{k,p}(f)\big)\,D^N_k(H_l)}{\eta^N_k(H_l)\,\mu^N_k(H_l)}=-\ind_{A^+_k}\,\frac{D^N_k\big(L^N_{k,p}(f)\big)\,D^N_k(H_l)}{\eta^N_k(H_l)},
\end{equation}
and, by \eqref{ta:Delta-LB},
\begin{equation}\label{ta:B-2}
  B^{N,{\rm b}}_{k,p}(f):=\ind_{(A^+_k)^c}\,B^N_{k,p}(f)
  =\ind_{(A^+_k)^c}\,\Big(\Delta^N_{k,p}(f)-D^N_k\big(L^N_{k,p}(f)\big)\Big).
\end{equation}

\subsubsection{Localisation and moment estimates}\label{ta:sec-loc}

This subsection collects the estimates on the events $A_k$ and $A^+_k$
defined in \eqref{eq:defOmegaprime} and \eqref{ta:def-G}, and on the random
operators $J^N_{k,p}$, the random functions $L^N_{k,p}(f)$ and the random
signed measures $\Delta^N_{k,p}$ introduced in Section~\ref{ta:sec-second},
together with the moment estimates used in Section~\ref{ta:sec-first-second}.

\begin{lemma}\label{ta:lem-loc}
Assume \ref{A:lyap}, \ref{A:ground} and $\eta_0(V)<\infty$, and let $\iota\ge2$.
There exists $c_\iota<\infty$ such that, for all $f\in\mathcal B_{V,1}(E)$,
$k,l\ge0$ and $N\ge1$:
\begin{enumerate}[label=(\roman*)]
  \item On the event $A_k$, we have
        \begin{equation}\label{ta:J-loc}
          \frac{1}{\mu^N_k(H_l)}\le c_\iota\,\eta_0(V)^{1+\kappa}
          \andd
          \norm{J^N_{k,k+l}(f)}_V\le c_\iota\,e^{-\rho l}\,\eta_0(V)^{1+\kappa}\,\mu^N_k(V).
        \end{equation}
  \item On the event $A^+_k$, we have $1/\eta^N_k(H_l)\le c_\iota\,\eta_0(V)^{1+\kappa}$.
  \item We have
        \begin{equation}\label{ta:L-bound}
          \norm{L^N_{k,k+l}(f)}_V\le c_\iota\,e^{-\rho l}\,\eta_0(V)^{2+2\kappa}\,\mu^N_k(V).
        \end{equation}
  \item We have
        \begin{equation}\label{ta:PG}
          \P\big((A^+_k)^c\big)\le c_\iota\,\eta_0(V)/N^{\iota/2}.
        \end{equation}
\end{enumerate}
\end{lemma}

\begin{proof}
(i) By Proposition~\ref{prop:concentration}, on $A_k$ we have
$\mu^N_k(V\le r_U)\ge1/2$. Therefore, on this event the inequality
\eqref{eq:muHV} combined with
Lemma~\ref{lem:H}(ii) and \eqref{eq:def-upsUprime} ensures that
\[
  \mu^N_k(H_l)\ge\frac12\,\varsigma(r_U)\ge c\,(r_U)^{-(1+\kappa)}\ge c_\iota\,\eta_0(V)^{-(1+\kappa)} .
\]
The bound on $J^N_{k,k+l}(f)$ then follows from \eqref{Feta-v} with
$\eta=\mu^N_k$.

(ii) In the same way, on $A^+_k$ we have
$$
\eta^N_k(H_l)\ge\varsigma(r_U)/4\ge c_\iota\,\eta_0(V)^{-(1+\kappa)}.
$$

(iii) Since $L^N_{k,k+l}(f)=0$ on $A_k^c$, this follows from (i).

(iv) By Proposition~\ref{prop:concentration}, on the event $A_k\in\Ta_{k-1}$, we have
\[
  \E\big(\eta^N_k(V\le r_U)\,\big|\,\Ta_{k-1}\big)=\mu^N_k(V\le r_U)\geq 1/2 .
\]
On $A_k$, Hoeffding's inequality for sums of independent
$[0,1]$-valued random variables thus gives
\[
  \P\Big(\eta^N_k(V\le r_U)<\frac14\,\Big|\,\Ta_{k-1}\Big)
  \le\P\Big(\eta^N_k(V\le r_U)-\mu^N_k(V\le r_U)<-\frac14\,\Big|\,\Ta_{k-1}\Big)
  \le e^{-N/8}.
\]
By \eqref{eq:concentration-prime}, we also have $\P(A_k^c)\le c_\iota\,\eta_0(V)/N^{\iota/2}$. Hence
\[
  \P\big((A^+_k)^c\big)\leq \P(A_k^c)+\P(A_k\setminus A^+_k)\leq c_\iota\,\eta_0(V)/N^{\iota/2}+e^{-N/8},
\]
which gives \eqref{ta:PG}.
\end{proof}

Off the event $A^+_k$, we only use the following crude estimate. With $a_V$ as in \eqref{eq:def-aU}, we set
\[
  C^N_k:=\eta^N_k(V)+\mu^N_k(V)+2a_V\geq 2 .
\]
\begin{lemma}\label{ta:lem-crude}
Assume \ref{A:lyap} and \ref{A:ground}, and set $\vartheta:=1/(4+2\kappa)$. For all $f\in\mathcal B_{V,1}(E)$,
$k,l\ge0$ and $N\ge1$, we have the estimate
\begin{equation}\label{ta:crude}
  \big|\Delta^N_{k,k+l}(f)\big|\le c\,e^{-\vartheta\rho\,l}\,(C^N_k)^2 .
\end{equation}
\end{lemma}

\begin{proof}
By \eqref{eq:lstep}, we have
$|\Delta^N_{k,k+l}(f)|\le C^N_k$. By
\eqref{Feta-v} and \eqref{eq:mass}, we also have
\[
  \norm{J^N_{k,k+l}(f)}_V\le c\,e^{-\rho l}\,\Big(1+\frac{\mu^N_k(V)}{\mu^N_k(H_l)}\Big)
  \le c\,e^{-\rho l}\,(C^N_k)^{2+\kappa}.
\]
This implies that
\[
  |D^N_k(J^N_{k,k+l}(f))|\le\norm{J^N_{k,k+l}(f)}_V\,\big(\eta^N_k(V)+\mu^N_k(V)\big)\le c\,e^{-\rho l}(C^N_k)^{3+\kappa}.
\]
By \eqref{ta:telescope} and \eqref{eq:mass}, we find
\[
  \big|\Delta^N_{k,k+l}(f)\big|\le c\,e^{-\rho l}\,(C^N_k)^{3+\kappa}\,\eta^N_k(V)^{1+\kappa}
  \le c\,e^{-\rho l}\,(C^N_k)^{4+2\kappa}.
\]
Since $a\wedge b\le a^{1-\vartheta}b^{\vartheta}$ for $a,b\ge0$, the two bounds
give
\[
  \big|\Delta^N_{k,k+l}(f)\big|\le (C^N_k)^{1-\vartheta}\,\Big(c_1\,e^{-\rho l}\,(C^N_k)^{4+2\kappa}\Big)^{\vartheta}
  =c_2\,e^{-\vartheta\rho l}\,(C^N_k)^{2-\vartheta}
  \le c_2\,e^{-\vartheta\rho l}\,(C^N_k)^{2},
\]
since $\vartheta\,(4+2\kappa)=1$ and $C^N_k\ge1$.
\end{proof}

The moments of the first and second order terms of Section~\ref{ta:sec-first-second}
and Section~\ref{ta:proof-fw} are controlled by the following two estimates. By Lemma~\ref{lem:MZ}, for all $m\ge2$, $k\ge0$ and
every $\Ta_{k-1}$-measurable random function $g$ with $\norm{g}_V<\infty$,
\begin{equation}\label{ta:MZ-V}
  \E\Big(|D^N_k(g)|^m\,\Big|\,\Ta_{k-1}\Big)
  \le\frac{c_m}{N^{m/2}}\,\norm{g}_V^m\,\mu^N_k(V^m).
\end{equation}

We also use the following consequence of Jensen's inequality
and of \eqref{eq:mom-upsilon}. Assume \ref{A:mom}$_{m}$. For all $a,b\ge0$
with $1\le a+b\le2m$ and all $k\ge0$, we have
\begin{equation}\label{ta:mom}
  \E\Big(\mu^N_k(V)^a\,\mu^N_k(V^b)\Big)\le\E\Big(\mu^N_k(V^{a+b})\Big)\le c\,\upsilon
  \andd
  \E\big((C^N_k)^{a+b}\big)\le c\,\upsilon .
\end{equation}

The first estimate follows from Jensen's inequality, which gives
\[
\mu^N_k(V)^a\le\mu^N_k(V^{a+b})^{a/(a+b)}\andd
\mu^N_k(V^b)\le\mu^N_k(V^{a+b})^{b/(a+b)}.
\]
For the second one, we use convexity and Jensen's inequality. For any $q\ge1$, they give
\[
  (C^N_k)^{q}\le3^{q-1}\big(\eta^N_k(V^q)+\mu^N_k(V^q)+(2a_V)^q\big).
\]
We conclude with $\upsilon\ge1$. For $k=0$, we have $\mu^N_0=\eta_0$, and we use the
second part of \eqref{eq:mom-upsilon}.
\subsubsection{The first and second order terms}\label{ta:sec-first-second}

We now bound the two terms of the decomposition \eqref{ta:Delta-LB}.

\begin{lemma}\label{ta:lem-first}
Assume \ref{A:lyap} and \ref{A:ground}, let $\iota\ge2$,
$f\in\mathcal B_{V,1}(E)$ and $r\ge2$, and assume \ref{A:mom}$_{r}$. For all $0\le k<n$ and
$N\ge1$, the function $L^N_k(f)$ defined in \eqref{ta:def-Lk}
satisfies 
\begin{equation}\label{ta:first-order}
\E\big(D^N_k(L^N_k(f))\,\big|\,\Ta_{k-1}\big)=0\andd
  \norm{D^N_k\big(L^N_k(f)\big)}_{\L_r}
  \le c_{r,\iota}\,{\upsilon^{2+2\kappa+1/r}}/{\sqrt N}.
\end{equation}
\end{lemma}

\begin{proof}
We write $\upsilon_0:=\eta_0(V)\le\upsilon$.
By \eqref{ta:L-bound} we have
\[
  \norm{L^N_k(f)}_V\le c_\iota\,\upsilon_0^{2+2\kappa}\,\mu^N_k(V) .
\]
 With \eqref{ta:MZ-V} and \eqref{ta:mom} for $a=b=r$, this yields
\[
  \E\Big(\big|D^N_k(L^N_k(f))\big|^r\Big)
  \le\frac{c_{r,\iota}}{N^{r/2}}\,\upsilon_0^{r(2+2\kappa)}\,
  \E\Big(\mu^N_k(V)^r\,\mu^N_k(V^r)\Big)
  \le\frac{c_{r,\iota}}{N^{r/2}}\,\upsilon_0^{r(2+2\kappa)}\,\upsilon .
\]
The conditional centring follows from \eqref{eq:cond-mean}, since
$L^N_k(f)$ is $\Ta_{k-1}$-measurable.
\end{proof}

\begin{lemma}\label{ta:lem-second-order}
Let $r\ge1$ and assume \ref{A:lyap}, \ref{A:ground} and \ref{A:mom}$_{2r}$.
With $\iota:=4r$ in \eqref{ta:def-G} and \eqref{ta:def-L}, for all
$f\in\mathcal B_{V,1}(E)$, $0\le k\le p$ and $N\ge1$, we have
\begin{equation}\label{ta:second-order}
  \norm{B^N_{k,p}(f)}_{\L_r}\le c_r\,e^{-\vartheta\rho(p-k)}~{\upsilon^{3+3\kappa+1/r}}/{N},
\end{equation}
with $\vartheta$ as in Lemma~\ref{ta:lem-crude}.
\end{lemma}

\begin{proof}
We set $l:=p-k$ and $\upsilon_0:=\eta_0(V)\le\upsilon$. The constants may
depend on $r$. We bound the two terms of \eqref{ta:B}.

\emph{The term $B^{N,{\rm a}}_{k,p}(f)$.} By \eqref{ta:B-1} and Lemma~\ref{ta:lem-loc}(ii), we have
\[
  \big|B^{N,{\rm a}}_{k,p}(f)\big|
  \le c\,\upsilon_0^{1+\kappa}\,\big|D^N_k\big(L^N_{k,p}(f)\big)\big|\,\big|D^N_k(H_l)\big| .
\]
We use the conditional Cauchy--Schwarz inequality, \eqref{ta:MZ-V} with
the exponent $2r$, \eqref{ta:L-bound} and $\norm{H_l}_V\le c$. This yields
\[
  \E\Big(\big|D^N_k\big(L^N_{k,p}(f)\big)\big|^r\,\big|D^N_k(H_l)\big|^r\,\Big|\,\Ta_{k-1}\Big)
  \le\frac{c}{N^{r}}\,e^{-r\rho l}\,\upsilon_0^{r(2+2\kappa)}\,\mu^N_k(V)^r\,\mu^N_k\big(V^{2r}\big).
\]
By \eqref{ta:mom} with $a=r$ and $b=2r$, we conclude that
\[
  \norm{B^{N,{\rm a}}_{k,p}(f)}_{\L_r}\le c_r\,e^{-\rho l}\,{\upsilon^{3+3\kappa+1/r}}/{N}.
\]

\emph{The term $B^{N,{\rm b}}_{k,p}(f)$.} By \eqref{ta:L-bound}, we have
\[
  \big|D^N_k\big(L^N_{k,p}(f)\big)\big|
  \le\norm{L^N_{k,p}(f)}_V\,\big(\eta^N_k(V)+\mu^N_k(V)\big)
  \le c\,e^{-\rho l}\,\upsilon_0^{2+2\kappa}\,(C^N_k)^2 .
\]
By \eqref{ta:B-2}, \eqref{ta:crude}, $\vartheta\le1$ and
$\upsilon_0\ge1$, this gives
\begin{equation}\label{ta:Bb-pointwise}
  \big|B^{N,{\rm b}}_{k,p}(f)\big|\le c\,e^{-\vartheta\rho l}\,\upsilon_0^{2+2\kappa}\,
  \ind_{(A^+_k)^c}\,(C^N_k)^2 .
\end{equation}
By the Cauchy--Schwarz inequality, we have
\[
  \norm{B^{N,{\rm b}}_{k,p}(f)}_{\L_r}
  \le c_r\,e^{-\vartheta\rho l}\,\upsilon_0^{2+2\kappa}\,
  \P\big((A^+_k)^c\big)^{1/(2r)}\,\E\big((C^N_k)^{4r}\big)^{1/(2r)} .
\]
Since $\iota=4r$, \eqref{ta:PG} and \eqref{ta:mom} with $a+b=4r$ give
\[
  \P\big((A^+_k)^c\big)^{1/(2r)}\le c_r\,{\upsilon^{1/(2r)}}/{N}
  \andd
  \E\big((C^N_k)^{4r}\big)^{1/(2r)}\le c_r\,\upsilon^{1/(2r)} .
\]
Inserting these two bounds in the last estimate, we conclude that
\[
  \norm{B^{N,{\rm b}}_{k,p}(f)}_{\L_r}
  \le c_r\,e^{-\vartheta\rho l}~{\upsilon^{2+2\kappa+1/r}}/{N} .
\]
\end{proof}

\subsubsection{Time averages and bias of the walkers}\label{41-prop-dmc}

\begin{proposition}\label{ta:prop-dmc}
Let $r\ge2$ and assume \ref{A:lyap}, \ref{A:ground} and
\ref{A:mom}$_{2r}$. Then, for every $f\in\mathcal B_{V,1}(E)$ and every $n,N\ge1$,
\begin{equation}\label{ta:dmc}
  \norm{\big(\overline\eta^N_n-\overline\eta_n\big)(f)}_{\L_r}
  \le c_r\,\upsilon^{3+3\kappa+1/r}\,\left(\frac{1}{\sqrt{n\,N}}+\frac1N\right).
\end{equation}
\end{proposition}

\begin{proof}[Proof of Proposition~\ref{ta:prop-dmc}]
We apply the results of Sections~\ref{ta:sec-second}--\ref{ta:sec-first-second} with $\iota:=4r$. By
\eqref{ta:telescope}, \eqref{ta:Delta-LB} and \eqref{ta:sum-Lk}, we have the decomposition
\begin{equation}\label{ta:dmc-decomp}
  \sum_{0\le p<n}\big(\eta^N_p-\eta_p\big)(f)
  =\sum_{0\le k<n}D^N_k\big(L^N_k(f)\big)+\sum_{0\le p<n}\ \sum_{k=0}^pB^N_{k,p}(f),
\end{equation}
with $L^N_k$ and $B^N_{k,p}$ defined in \eqref{ta:def-Lk} and \eqref{ta:def-L}. By Lemma~\ref{ta:lem-first},
the variables $D^N_k(L^N_k(f))$, $0\le k<n$, are locally centred with respect
to $(\Ta_k)_{k\ge-1}$. By \eqref{eq:Rio} and
\eqref{ta:first-order}, we thus obtain
\[
  \norm{\sum_{0\le k<n}D^N_k\big(L^N_k(f)\big)}_{\L_r}
  \le c_r\,\upsilon^{2+2\kappa+1/r}\,\sqrt{{n}/{N}} .
\]
By Minkowski's inequality and \eqref{ta:second-order}, we also have
\[
  \norm{\sum_{0\le p<n}\ \sum_{k=0}^pB^N_{k,p}(f)}_{\L_r}
  \le c_{1,r}\,\frac{\upsilon^{3+3\kappa+1/r}}{N}\,
  \sum_{0\le p<n}\ \sum_{k=0}^pe^{-\vartheta\rho(p-k)}
  \le c_{2,r}~\upsilon^{3+3\kappa+1/r}~\frac{n}{N} .
\]
Dividing by $n$ and using $\upsilon\ge1$ gives \eqref{ta:dmc}.
\end{proof}

\begin{proof}[Proof of Proposition~\ref{ta:cor-bias}]
We apply the results of Sections~\ref{ta:sec-second}--\ref{ta:sec-first-second} with $\iota:=4$. Let $f\in\mathcal B_{V,1}(E)$ and $n\ge0$. By \eqref{ta:telescope} and
\eqref{ta:Delta-LB} with $p=n$, we have
\[
  \eta^N_n(f)-\eta_n(f)=\sum_{k=0}^n\Big(D^N_k\big(L^N_{k,n}(f)\big)+B^N_{k,n}(f)\Big).
\]
For every $0\le k\le n$, the function $L^N_{k,n}(f)$ is $\Ta_{k-1}$-measurable. By \eqref{ta:L-bound}, it satisfies
\[
  \mu^N_k\big(|L^N_{k,n}(f)|\big)\le c\,\upsilon^{2+2\kappa}\,\mu^N_k(V)^2<\infty.
\]
By \eqref{eq:cond-mean}, the variable $D^N_k(L^N_{k,n}(f))$ is thus conditionally centred given $\Ta_{k-1}$. It is integrable by \eqref{ta:MZ-V}, \eqref{ta:L-bound} and \eqref{ta:mom} with $a=b=2$. Hence
\[
  \E\big(D^N_k(L^N_{k,n}(f))\big)=0 .
\]
Lemma~\ref{ta:lem-second-order} with $r=1$ holds under \ref{A:mom}$_{2}$ with $\iota=4$. It gives
\[
  \Big|\E\big(\eta^N_n(f)\big)-\eta_n(f)\Big|
  \le\sum_{k=0}^n\norm{B^N_{k,n}(f)}_{\L_1}
  \le c\,\frac{\upsilon^{4+3\kappa}}{N}\,\sum_{l\ge0}e^{-\vartheta\rho\,l}.
\]
\end{proof}

\subsubsection{The local errors of the windows as a martingale in the terminal time}\label{ta:sec-reorder}

By \eqref{eq:def-hatY}, for every bounded measurable function $F$ on $E_\ell$
and every $p\ge0$, we have
\[
  \widehat\Gamma^N_{p,p+\ell}(F)-\eta_p\Qa_{0,\ell}(F)
  =\big(\eta^N_p-\eta_p\big)\Qa_{0,\ell}(F)
  +\sum_{j=1}^\ell w^N_{p,p+j}\,\DD^N_{p+j}\big(F^{(\ell)}_{p,p+j}\big),
\]
with the functions $F^{(\ell)}_{p,p+j}$ defined in \eqref{eq:def-Fpj}.
Averaging over $0\le p<n$, we obtain
\begin{equation}\label{ta:XZ-split}
  \widehat\Gamma^{(\ell,N)}_{n}(F)-\overline\eta_n\Qa_{0,\ell}(F)
  =T^{(\ell,N)}_{n}(F)+S^{(\ell,N)}_{n}(F),
\end{equation}
with the time average of the walkers and the average of the local errors of
the windows
\begin{equation}\label{ta:def-TS}
  T^{(\ell,N)}_{n}(F):=\big(\overline\eta^N_n-\overline\eta_n\big)\Qa_{0,\ell}(F)
  \andd
  S^{(\ell,N)}_{n}(F):=\frac1n\sum_{0\le p<n}\ \sum_{j=1}^\ell
  w^N_{p,p+j}\,\DD^N_{p+j}\big(F^{(\ell)}_{p,p+j}\big).
\end{equation}

We use \eqref{ta:XZ-split} with $\bar F$ in place of $F$, and with the
constant function $1$. Using \eqref{HG1}, \eqref{eq:Markov-p} and \eqref{eq:def-Fpj} we check that
\[
  T^{(\ell,N)}_{n}(1)=\big(\overline\eta^N_n-\overline\eta_n\big)(H_\ell)
  \andd
  S^{(\ell,N)}_{n}(1)=\frac1n\sum_{0\le p<n}\ \sum_{j=1}^\ell
  w^N_{p,p+j}\,D^N_{p+j}\big(H_{\ell-j}\big).
\]
\begin{proposition}\label{ta:prop-hatXZ}
Let $0\le k\le \ell$, $F\in\mathcal B_{[k,\ell]}$, $n\ge1$, $N\ge1$ and
$\iota\ge2$.
\begin{enumerate}[label=(\roman*)]
  \item Let $r\ge2$ and assume \ref{A:lyap}, \ref{A:ground},
        \ref{A:mom}$_{r}$ and $\ell\,\upsilon^{2r\kappa}\le N$. Then, with the
        notation \eqref{ta:def-sigma},
        \[
          \norm{S^{(\ell,N)}_{n}(\bar F)}_{\L_r}\le c_{r,\iota}\,\upsilon^{2+2\kappa+1/(2r)}\;\sigma_{n,N}(\ell-k)
          \andd
          \norm{S^{(\ell,N)}_{n}(1)}_{\L_r}\le c_{r,\iota}\,\upsilon^{\kappa+1/(2r)}\;\sigma_{n,N}(\ell).
        \]
  \item Let $r\ge2$ and assume \ref{A:lyap}, \ref{A:ground} and
        \ref{A:mom}$_{2r}$. Then
        \[
          \norm{T^{(\ell,N)}_{n}(\bar F)}_{\L_r}\le c_r\,\upsilon^{5+4\kappa+1/r}\,e^{-\rho k}\Big(\frac{1}{\sqrt{n\,N}}+\frac1N\Big)
        \]
        and
        \[
          \norm{T^{(\ell,N)}_{n}(1)}_{\L_r}\le c_r\,\upsilon^{3+3\kappa+1/r}\Big(\frac{1}{\sqrt{n\,N}}+\frac1N\Big).
        \]
\end{enumerate}
\end{proposition}

\begin{proof}
(i) For $\ell=0$, we have $S^{(\ell,N)}_{n}=0$. We thus assume $\ell\ge1$. The constants $c_1,c_2,\ldots$ may depend on $r$ and $\iota$. We write $a_j$ instead of $a_{j,k}$ for the parameters \eqref{eq:def-ajk}.

We start with $S^{(\ell,N)}_{n}(\bar F)$. For $1\le q<n+\ell$, let $I_q$ be the set of parameters $p$ with $0\le p<n$ and $q-\ell\le p<q$. Reordering the sums according to the index $q=p+j$, we have
\[
  n\,S^{(\ell,N)}_{n}(\bar F)=\sum_{1\le q<n+\ell}~\Big(\sum_{p\in I_q}w^N_{p,q}\,\DD^N_q(\bar F^{(\ell)}_{p,q})\Big)=\sum_{1\le q<n+\ell}~\DD^N_q\Big(\sum_{p\in I_q}w^N_{p,q}\,\bar F^{(\ell)}_{p,q}\Big).
\]
The weights $w^N_{p,q}$ are $\Ta_{q-1}$-measurable. The function in brackets is thus $\La_{q-1}$-measurable. By \eqref{eq:def-ajk}, it satisfies
\[
  \Big|\sum_{p\in I_q}w^N_{p,q}\,\bar F^{(\ell)}_{p,q}(\bfx_q)\Big|\leq \sum_{p\in I_q}a_{q-p}\,w^N_{p,q}\,V(x_q).
\]
By \eqref{eq:path-MZ}, the terms of the sum over $q$ are locally centred. By
Lemma~\ref{lem:MZ} and Minkowski's inequality, their $\L_r$-norms are bounded by
\[
  \frac{c_r}{\sqrt N}\sum_{p\in I_q}a_{q-p}~\E\Big((w^N_{p,q})^r\,\phi(\eta^N_{q-1})(V^r)\Big)^{1/r}
  \le\frac{c}{\sqrt N}~\upsilon^{\kappa+1/(2r)}\,b_q
  \with
  b_q:=\sum_{p\in I_q}a_{q-p}.
\]
In the last estimate, we used the Cauchy--Schwarz inequality, Lemma~\ref{lem:trunc} and \eqref{eq:mom-upsilon} with the exponent $2r$. Since $0<q-p\leq \ell$ and $\ell\,\upsilon^{2r\kappa}\le N$, the exponential factor of \eqref{eq:trunc} is bounded, and we obtain
\[
  \E\Big((w^N_{p,q})^r\,\phi(\eta^N_{q-1})(V^r)\Big)
  \le\E\big((w^N_{p,q})^{2r}\big)^{1/2}\,\E\big(\phi(\eta^N_{q-1})(V^{2r})\big)^{1/2}
  \le c_{r,\iota}\,\upsilon^{1/2+r\kappa}.
\]
By \eqref{eq:Rio}, we obtain
\[
  n\,\norm{S^{(\ell,N)}_{n}(\bar F)}_{\L_r}\le c_{r,\iota}\,\frac{\upsilon^{\kappa+1/(2r)}}{\sqrt N}\,\Big(\sum_{1\le q<n+\ell}b_q^2\Big)^{1/2}
  \le c_{r,\iota}\,\frac{\upsilon^{\kappa+1/(2r)}}{\sqrt N}\,\Big((\max_{q}b_q)~\sum_{1\le q<n+\ell}b_q\Big)^{1/2}.
\]
The map $p\in I_q\mapsto q-p\in\{1,\ldots,\ell\}$ is one to one. In addition,
we have $|I_q|\le n$, and at most $(\ell-k)\wedge n$ of its values are larger
than $k$. By \eqref{eq:def-ajk}, this implies that
\[
  b_q\le\sum_{1\le j\le k}a_j+c\,\big((\ell-k)\wedge n\big)
  \implies
  \max_qb_q\le c\,\upsilon^{2+\kappa}\big(1+(\ell-k)\wedge n\big).
\]
The pairs $(p,q)$ with $1\le q<n+\ell$ and $p\in I_q$ are exactly the pairs
$(p,p+j)$ with $0\le p<n$ and $1\le j\le\ell$. Since the parameters $a_j$ do
not depend on $p$, we have
\[
  \sum_{1\le q<n+\ell}b_q
  =\sum_{0\le p<n}\ \sum_{1\le j\le\ell}a_j
  =n\sum_{1\le j\le k}a_j+n\sum_{k<j\le\ell}a_j .
\]
By \eqref{eq:def-ajk} and $\upsilon\ge1$, this implies that
\[
  \sum_{1\le q<n+\ell}b_q\le n\,\frac{c_1}{1-e^{-\rho}}\,\upsilon^{2+\kappa}+c_2\,n\,(\ell-k)
  \le c_3\,n\,\upsilon^{2+\kappa}\,(1+\ell-k).
\]
By \eqref{ta:def-sigma}, this gives the bound on $S^{(\ell,N)}_{n}(\bar F)$.

The bound on $S^{(\ell,N)}_{n}(1)$ follows in the same way. We use $H_{\ell-j}\le c\,V$ (Lemma~\ref{lem:H}(i)) in place of \eqref{eq:def-ajk}, that is $a_j=c$ for all $1\le j\le\ell$. This is the case $k=0$ without the factor $\upsilon^{2+\kappa}$.

(ii) By \eqref{eq:Q0l-centred} and Lemma~\ref{lem:H}(i), we have
\[
  \norm{\Qa_{0,\ell}(\bar F)}_V\le c\,e^{-\rho k}\,\upsilon^{2+\kappa}
  \andd
  \norm{H_\ell}_V\le c .
\]
The estimates (ii) thus follow from Proposition~\ref{ta:prop-dmc}, proved in
Section~\ref{41-prop-dmc}.
\end{proof}

\subsection{Proof of Theorem~\ref{ta:thm-lagged-20}(i)}\label{app:proof-thm-i}

This section proves the estimate \eqref{eq:lagged-Lm-A3}. Section~\ref{ta:proof-fw} gives a forward walking estimate with deterministic weights, which is \eqref{eq:lagged-Lm-A3} for the forward walking particle measures, and which is used in Section~\ref{ta:proof-lagged-general} for the lagged particle measures.

\subsubsection{Forward walking estimates with deterministic weights}\label{ta:proof-fw}

Throughout this subsection, the walkers are i.i.d.\ with law $\eta_0$ at
time $0$. We fix $0\le k\le\ell$, $F\in\mathcal B_{[k,\ell]}$ and $n\ge1$, and we set
$\upsilon_0:=\eta_0(V)\le\upsilon$. We also fix a bounded deterministic
sequence of real weights $(\beta_p)_{p\ge0}$, and we set $\bar\beta:=\sup_{p\ge0}|\beta_p|$.

\needspace{8\baselineskip}
\begin{proposition}\label{ta:prop-fw-weighted}
Assume \ref{A:lyap} and \ref{A:ground}.
\begin{enumerate}[label=(\roman*)]
  \item Let $m\ge2$, assume \ref{A:mom}$_{2m}$, and
set
\[
  \varpi_{5,m}:=3+3\kappa+1/m.
\]
Then, for every $N\ge1$,
\[
  \norm{\frac1n\sum_{0\le p<n}\beta_p\Big(\QQ^N_{p,p+\ell}(F)-\Phi_{0,\ell}(\eta_p)(F)\Big)}_{\L_m}
  \le c_m\,\bar\beta\,\upsilon^{\varpi_{5,m}}\left(\sigma_{n,N}(\ell-k)+\frac{1+\ell-k}{N}\right).
\]
  \item Assume \ref{A:mom}$_{2}$. Then, for every $N\ge1$,
\begin{equation}\label{eq:fw-averaged-L1}
  \E\left(\Big|\frac1n\sum_{0\le p<n}\beta_p\Big(\QQ^N_{p,p+\ell}(F)-\Phi_{0,\ell}(\eta_p)(F)\Big)\Big|\right)
  \le c\,\bar\beta\,\upsilon^{4+3\kappa}\left(\sigma_{n,N}(\ell-k)+\frac{1+\ell-k}{N}\right).
\end{equation}
\end{enumerate}
\end{proposition}

By \eqref{eq:def-fw} and \eqref{eq:lim-fw}, the case $\beta_p=1$ of
Proposition~\ref{ta:prop-fw-weighted} is an estimate for the forward walking
particle measures $\overline{\QQ}^{\,(n,N)}_{0,\ell}$. The proof follows Sections~\ref{ta:sec-second}--\ref{41-prop-dmc} on path space. The
local sampling errors $D^N_k$ of the walkers and the filtration $\Ta_k$ are
replaced by the local sampling errors $\DD^N_q$ of the genealogical tree and
the filtration $\La_q$. We use the convention $\Phi_0(\QQ^N_{-1}):=\eta_0$. We
keep the measures $\mu^N_q=\phi(\eta^N_{q-1})$, the events $A_q$ and $A^+_q$,
the variables $C^N_q$ and the exponent $\vartheta$ of
Sections~\ref{ta:sec-second} and~\ref{ta:sec-loc}. The terminal
marginal of $\Phi_q(\QQ^N_{q-1})$ is $\mu^N_q$.
For all $l\ge0$ and $r\ge1$, we thus have
\begin{equation}\label{ta:fw-marginal}
  \Phi_q(\QQ^N_{q-1})\big((H_l)_{[q]}\big)=\mu^N_q(H_l)
  \andd
  \Phi_q(\QQ^N_{q-1})\big(V^r_{[q]}\big)=\mu^N_q(V^r).
\end{equation}
In addition, Lemma~\ref{lem:MZ} gives the path-space version of \eqref{ta:MZ-V}. For
every $r\ge2$ and every $\La_{q-1}$-measurable random function $F_q$ on
$E_q$, we have
\begin{equation}\label{ta:fw-MZ}
  \E\Big(|\DD^N_q(F_q)|^r\,\Big|\,\La_{q-1}\Big)
  \le\frac{c_r}{N^{r/2}}\,\norm{F_q/V_{[q]}}_\infty^r\,\mu^N_q(V^r).
\end{equation}

\paragraph{A path-space telescoping sum.} For $p\ge0$ and $0\le q\le p+\ell$,
we set $l:=p+\ell-q$ and we consider the $\La_{q-1}$-measurable random
function on $E_q$
\[
  J^{N,\ell}_{p,q}(F):=\Qa_{q,p+\ell}\Big(F_{[p,p+\ell]}
  -\Phi_{q,p+\ell}\big(\Phi_q(\QQ^N_{q-1})\big)\big(F_{[p,p+\ell]}\big)\Big)
  \implies\Phi_q(\QQ^N_{q-1})\big(J^{N,\ell}_{p,q}(F)\big)=0 .
\]
This yields the telescoping sum
\begin{equation}\label{ta:fw-telescope}
  \QQ^N_{p,p+\ell}(F)-\Phi_{0,\ell}(\eta_p)(F)=\sum_{q=0}^{p+\ell}\Delta^{N,\ell}_{p,q}(F)
  \with
  \Delta^{N,\ell}_{p,q}(F):={\DD^N_q\big(J^{N,\ell}_{p,q}(F)\big)}/{\eta^N_q(H_l)}.
\end{equation}
The
time $q$ plays the role of the time $k$ of Section~\ref{ta:sec-second}, and
the end $p+\ell$ of the window plays the role of the terminal time $p$. The decay
$e^{-\rho l}$ is replaced by a decay in the distance $(p+k-q)_+$ to the
support of the functional.

\begin{lemma}\label{ta:lem-fw-J}
Assume \ref{A:lyap} and \ref{A:ground}, and let $\iota\ge2$. For all
$p\ge0$, $0\le q\le p+\ell$, $\bfx_q\in E_q$ and $N\ge1$, we have
\begin{equation}\label{ta:fw-J}
  |J^{N,\ell}_{p,q}(F)(\bfx_q)|\le c\,e^{-\rho(p+k-q)_+}\,(C^N_q)^{2+\kappa}\,V(x_q)
  \andd
  |\Delta^{N,\ell}_{p,q}(F)|\le c\,e^{-\vartheta\rho(p+k-q)_+}\,C^N_q .
\end{equation}
On the event $A_q$, the factor $(C^N_q)^{2+\kappa}$ in the first estimate can
be replaced by $\upsilon_0^{1+\kappa}\,\mu^N_q(V)$.
\end{lemma}

\begin{proof}
\emph{The case $q>p+k$.} The first estimate follows from
\[
  |J^{N,\ell}_{p,q}(F)|\le2\,\Qa_{q,p+\ell}(1)=2\,(H_l)_{[q]}\le c\,V_{[q]}.
\]
\emph{The case $q\le p+k$.} We set $s:=p+k-q$ and
$t:=\ell-k$, and we write $F=f_{[k,\ell]}$ with $f\in\mathcal B_1(E_t)$. As
in \eqref{eq:QQnu-reduction} and \eqref{eq:Fpj-Markov}, and by
\eqref{eq:local}, we have
\[
  J^{N,\ell}_{p,q}(F)(\bfx_q)
  =J^{\mu^N_q}_s\Big(\Qa_{0,t}\big(f-\Phi_{0,t}\big(\phi^s(\mu^N_q)\big)(f)\big)\Big)(x_q).
\]
The function in brackets is bounded by $2H_t\le c\,V$. The first
estimate follows from \eqref{Feta-v} and the bound
$1/\mu^N_q(H_s)\le c\,(C^N_q)^{1+\kappa}$ given by \eqref{eq:mass}.
On $A_q$, we use instead the bound $1/\mu^N_q(H_s)\le c\,\upsilon_0^{1+\kappa}$
of Lemma~\ref{ta:lem-loc}(i).

\emph{The second estimate.} By the first one,
\eqref{ta:fw-marginal} and \eqref{eq:mass}, we have
\[
  |\Delta^{N,\ell}_{p,q}(F)|\le c\,e^{-\rho(p+k-q)_+}(C^N_q)^{4+2\kappa}.
\]
On the other hand, $\Delta^{N,\ell}_{p,q}(F)$ is the difference between the
integrals of $F_{[p,p+\ell]}$ with respect to two probability measures, so that
$|\Delta^{N,\ell}_{p,q}(F)|\le2$. We conclude as in the proof of
Lemma~\ref{ta:lem-crude}, with this bound in place of
$|\Delta^N_{k,k+l}(f)|\le C^N_k$.
\end{proof}

\paragraph{The first and second order terms.} As in \eqref{ta:def-L} and
\eqref{ta:def-Lk}, we set
\[
  L^{N,\ell}_{p,q}(F):=\ind_{A_q}\,\frac{J^{N,\ell}_{p,q}(F)}{\mu^N_q(H_l)}
  \andd
  B^{N,\ell}_{p,q}(F):=\Delta^{N,\ell}_{p,q}(F)-\DD^N_q\big(L^{N,\ell}_{p,q}(F)\big),
\]
as well as the weighted sums
\[
  L^{N,\ell}_q(F):=\sum_{(q-\ell)_+\le p<n}\beta_p\,L^{N,\ell}_{p,q}(F).
\]
By
Lemma~\ref{ta:lem-loc}(i) and Lemma~\ref{ta:lem-fw-J}, we have
\begin{equation}\label{ta:fw-L}
  |L^{N,\ell}_{p,q}(F)(\bfx_q)|\le c\,e^{-\rho(p+k-q)_+}\,\upsilon_0^{2+2\kappa}\,\mu^N_q(V)\,V(x_q).
\end{equation}
The pairs $(p,q)$ with $0\le p<n$ and $0\le q\le p+\ell$ are the pairs with
$0\le q<n+\ell$ and $(q-\ell)_+\le p<n$. We set
\[
  \mathcal S^{(\ell,N)}_{n}(F):=\frac1n\sum_{0\le q<n+\ell}\DD^N_q\big(L^{N,\ell}_q(F)\big)
  \andd
  \mathcal R^{(\ell,N)}_{n}(F):=\frac1n\sum_{0\le p<n}\ \sum_{q=0}^{p+\ell}\beta_p\,B^{N,\ell}_{p,q}(F).
\]
Exchanging the sums over $p$ and $q$ in \eqref{ta:fw-telescope}, we obtain
\begin{equation}\label{ta:fw-SR}
  \frac1n\sum_{0\le p<n}\beta_p\Big(\QQ^N_{p,p+\ell}(F)-\Phi_{0,\ell}(\eta_p)(F)\Big)
  =\mathcal S^{(\ell,N)}_{n}(F)+\mathcal R^{(\ell,N)}_{n}(F) .
\end{equation}
The two terms are controlled with the counting estimates
\begin{equation}\label{ta:fw-beta}
  \sum_{0\le q\le p+\ell}e^{-\vartheta\rho(p+k-q)_+}\le c\,(1+\ell-k)
  \andd
  \sum_{(q-\ell)_+\le p<n}e^{-\vartheta\rho(p+k-q)_+}\le c\,\big(1+(\ell-k)\wedge n\big).
\end{equation}
They hold for all $p\ge0$ and $0\le q<n+\ell$, and also with $\rho$ in place
of $\vartheta\rho$. In the first sum, the indices $q\le p+k$ contribute at
most a geometric series, and the $\ell-k$ other ones at most $1$. In the
second sum, the indices $p\ge q-k$ contribute at most a geometric series,
and there are at most $(\ell-k)\wedge n$ other ones.

\begin{lemma}\label{ta:lem-fw-first}
Let $r\ge2$ and $\iota\ge2$, and assume \ref{A:lyap}, \ref{A:ground} and
\ref{A:mom}$_{r}$. For every $N\ge1$,
\[
  \norm{\mathcal S^{(\ell,N)}_{n}(F)}_{\L_r}\le c_{r,\iota}\,\bar\beta\,\upsilon^{2+2\kappa+1/r}\,\sigma_{n,N}(\ell-k).
\]
\end{lemma}

\begin{proof}
By \eqref{ta:fw-L}, we have
\[
  \norm{L^{N,\ell}_q(F)/V_{[q]}}_\infty\le c\,\bar\beta\,\upsilon_0^{2+2\kappa}\,\mu^N_q(V)\,b_q
  \with
  b_q:=\sum_{(q-\ell)_+\le p<n}e^{-\rho(p+k-q)_+}.
\]
As in the proof of
Lemma~\ref{ta:lem-first}, with \eqref{eq:path-MZ} and \eqref{ta:fw-MZ} in
place of \eqref{eq:cond-mean} and \eqref{ta:MZ-V}, the variables
$\DD^N_q(L^{N,\ell}_q(F))$ are locally centred with respect to
$(\La_q)_{q\ge-1}$. Their $\L_r$-norms are bounded by
$c_r\,\bar\beta\,\upsilon^{2+2\kappa+1/r}\,b_q/\sqrt N$. By \eqref{ta:fw-beta}, we have
\[
  \max_qb_q\le c\,\big(1+(\ell-k)\wedge n\big)
  \andd
  \sum_qb_q=\sum_{0\le p<n}\ \sum_{q\le p+\ell}e^{-\rho(p+k-q)_+}\le c\,n\,(1+\ell-k).
\]
We conclude with \eqref{eq:Rio} as in the proof of
Proposition~\ref{ta:prop-hatXZ}(i).
\end{proof}

\begin{lemma}\label{ta:lem-fw-second}
Let $r\ge1$ and assume \ref{A:lyap}, \ref{A:ground} and \ref{A:mom}$_{2r}$.
With $\iota:=4r$, for all $p\ge0$, $0\le q\le p+\ell$ and $N\ge1$,
\[
  \norm{B^{N,\ell}_{p,q}(F)}_{\L_r}\le c_r\,e^{-\vartheta\rho(p+k-q)_+}\,
  \frac{\upsilon^{3+3\kappa+1/r}}{N}.
\]
\end{lemma}

\begin{proof}
Since $\DD^N_q\big((H_l)_{[q]}\big)=D^N_q(H_l)$ by \eqref{ta:fw-marginal},
the computation leading to \eqref{ta:B}--\eqref{ta:B-2} gives
\[
  B^{N,\ell}_{p,q}(F)=\ind_{A_q^c}\,\Delta^{N,\ell}_{p,q}(F)
  -\ind_{A_q}\,\frac{\DD^N_q\big(L^{N,\ell}_{p,q}(F)\big)\,D^N_q(H_l)}{\eta^N_q(H_l)} .
\]
The proof of Lemma~\ref{ta:lem-second-order} then applies verbatim, with
\eqref{ta:fw-MZ}, \eqref{ta:fw-L} and the second estimate of \eqref{ta:fw-J} in place of
\eqref{ta:MZ-V}, \eqref{ta:L-bound} and \eqref{ta:crude}, and with
$e^{-\rho l}$ replaced by $e^{-\rho(p+k-q)_+}$.
\end{proof}

\paragraph{End of the proof.} We take $\iota:=4m$, and we recall that $|\beta_p|\le\bar\beta$.
Lemma~\ref{ta:lem-fw-first} with $r=m$ bounds $\mathcal S^{(\ell,N)}_{n}(F)$.
Minkowski's inequality, Lemma~\ref{ta:lem-fw-second} with $r=m$ and the first estimate of
\eqref{ta:fw-beta} bound $\mathcal R^{(\ell,N)}_{n}(F)$. We obtain
\[
  \norm{\mathcal S^{(\ell,N)}_{n}(F)}_{\L_m}\le c_m\,\bar\beta\,\upsilon^{2+2\kappa+1/m}\,\sigma_{n,N}(\ell-k)
  \andd
  \norm{\mathcal R^{(\ell,N)}_{n}(F)}_{\L_m}
  \le c_m\,\bar\beta\,\upsilon^{3+3\kappa+1/m}\,\frac{1+\ell-k}{N}.
\]
Since $3+3\kappa+1/m=\varpi_{5,m}$, the decomposition
\eqref{ta:fw-SR} gives (i).

For (ii), we take $\iota:=4$. Under \ref{A:mom}$_{2}$, Lemma~\ref{ta:lem-fw-first} with $r=2$ and Lemma~\ref{ta:lem-fw-second} with $r=1$ apply. Since the $\L_1$-norm is bounded by the $\L_2$-norm, the same argument gives
\[
  \E\big|\mathcal S^{(\ell,N)}_{n}(F)\big|\le c\,\bar\beta\,\upsilon^{5/2+2\kappa}\,\sigma_{n,N}(\ell-k)
  \andd
  \E\big|\mathcal R^{(\ell,N)}_{n}(F)\big|
  \le c\,\bar\beta\,\upsilon^{4+3\kappa}\,\frac{1+\ell-k}{N}.
\]
Since $\upsilon\ge1$, the decomposition \eqref{ta:fw-SR} gives (ii).
\hfill$\qed$

\subsubsection{End of the proof}\label{ta:proof-lagged-general}

Throughout this subsection, we fix $m\ge2$. Assumptions~\ref{A:lyap},
\ref{A:ground} and \ref{A:mom}$_{2m}$ hold for a generic triple
$(V,\bar V,\kappa)$, with $\upsilon=\eta_0(\bar V)$. The walkers are i.i.d.\ with law
$\eta_0$ at time $0$. We also fix $0\le k\le\ell$, $F\in\mathcal B_{[k,\ell]}$ and $n,N\ge1$.

Since $\sigma_n(\ell-k)/\sqrt{nN}=\sigma_{n,N}(\ell-k)$, the estimate \eqref{eq:lagged-Lm-A3} to be proved reads
\[
  \norm{\widehat\Phi^{(\ell_0,n,N)}_{0,\ell}(F)-\Phi^{(\ell_0,n)}_{0,\ell}(F)}_{\L_m}
  \le C_{3,m}\left(\sigma_{n,N}(\ell-k)+\frac{1+\ell-(\ell_0\wedge k)}{N}\right),
\]
with the constant $C_{3,m}=c_m\,\upsilon^{\varpi_{3,m}}$ of Theorem~\ref{ta:thm-lagged-20}(i).
As shown in Section~\ref{ta:proof-lagged-Lm-main}, this implies the estimate \eqref{eq:lagged-Lm} of
Theorem~\ref{thm:lagged-Lm}. It suffices to apply \eqref{eq:lagged-Lm-A3} with
the Lyapunov function $V^{1/(4m)}$.

\paragraph{The forward walking particle measures.} For $\ell_0=\ell$, by \eqref{eq:def-fw} and \eqref{eq:lim-fw}, we have
\[
  \overline{\QQ}^{\,(n,N)}_{0,\ell}(F)-\Phi^{(\ell,n)}_{0,\ell}(F)=\frac1n\sum_{0\le p<n}\Big(\QQ^N_{p,p+\ell}(F)-\Phi_{0,\ell}(\eta_p)(F)\Big),
\]
and \eqref{eq:lagged-Lm-A3} is Proposition~\ref{ta:prop-fw-weighted}(i) with $\beta_p=\bar\beta=1$, since
$\varpi_{5,m}\le\varpi_{3,m}$ and $\ell_0\wedge k=k$.

\paragraph{The lagged particle measures.} We now take $\ell_0=0$. We may assume that $\ell\ge1$, since $\ell_0=\ell$ when $\ell=0$. We set
\[
  \bar F:=F-\Phi^{(0,n)}_{0,\ell}(F)=F-\Phi_{0,\ell}(\overline\eta_n)(F).
\]
Since $\lambda=1$, we have $\eta_{p}(Q^{\ell}(1))=\eta_{p}(H_{\ell})$. By the definition \eqref{eq:def-lagged2} of $\Phi^{(0,n)}_{0,\ell}$, we thus have
\begin{equation}\label{gl:centred}
  \sum_{0\le p<n}\eta_p(H_\ell)\,\Phi_{0,\ell}(\eta_p)(\bar F)=0 .
\end{equation}
Note that $\frac1n\sum_{0\le p<n}\eta_p(H_\ell)=\overline\eta_n(H_\ell)$. By Lemma~\ref{lem:H}(i),
\eqref{eq:lstep} and \eqref{eq:z-lower}, we have
\begin{equation}\label{gl:g}
  \eta_p(H_\ell)\le c\,\eta_{p}(V)\le c\,\upsilon\andd
  \frac{1}{\overline\eta_n(H_\ell)}\le c\,\upsilon^{1+\kappa},
\end{equation}
and, by \eqref{eq:bias-mixture-p},
\begin{equation}\label{gl:delta}
  \frac1n\sum_{0\le p<n}\big|\Phi_{0,\ell}(\eta_p)(\bar F)\big|\le c\,\upsilon^{5+3\kappa}\,\frac{e^{-\rho k}}{n}.
\end{equation}
We also consider the errors of the window measures
\begin{equation}\label{gl:def-eps}
  \varepsilon_p:=\QQ^N_{p,p+\ell}(F)-\Phi_{0,\ell}(\eta_p)(F) .
\end{equation}
Write $F=f_{[k,\ell]}$. By \eqref{eq:lim-window}, we have
\[
  \QQ^N_{p,p+\ell}(F)=\QQ^N_{p+\ell}(f_{[p+k,p+\ell]})
  \andd
  \Phi_{0,\ell}(\eta_p)(F)=\QQ_{p+\ell}(f_{[p+k,p+\ell]}).
\]
Theorem~\ref{thm:genealogy}, with $2m$ in place of $m$ and $(p+\ell,p+k)$ in place of $(n,k)$, now gives
\begin{equation}\label{gl:eps}
  \norm{\varepsilon_p}_{\L_{2m}}\le c_m\,\upsilon^{3+3\kappa+1/(2m)}\,\sqrt{\frac{1+\ell-k}{N}} .
\end{equation}

To summarise, $\bar F$ is the centred functional and $\varepsilon_p$ is
the error of the window measure $\QQ^N_{p,p+\ell}$. The rest of the
proof has four steps. We first reduce to the case $\ell\,\upsilon^{4m\kappa}\le N$.
We then write the error $I$ as the ratio of the time averages $\overline Y$ and
$\overline Z$ of the unnormalised windows. Next, we localise these averages.
This gives the localised averages $\widehat Y$ and $\widehat Z$, together with a remainder $R$.
Finally, the expansion \eqref{gl:expansion} reduces the proof to estimates of
$\widehat Y$ and $\widehat Z-\overline\eta_n(H_\ell)$.

\paragraph{Reduction.} If $\ell\,\upsilon^{4m\kappa}>N$, then
\[
  \big|\WW^{(n,N)}_{0,\ell}(\bar F)\big|\le2\le2\,\upsilon^{4m\kappa}\,\frac{\ell}{N}.
\]
Since $4m\kappa\le\varpi_{3,m}$, this gives \eqref{eq:lagged-Lm-A3}. We now assume
that $\ell\,\upsilon^{4m\kappa}\le N$, so that $\ell\le N$. We set
\[
  z_p:=\gamma^N_{p,p+\ell}(1),\qquad
  \overline Z:=\frac1n\sum_{0\le p<n}z_p\andd \overline Y:=\frac1n\sum_{0\le p<n}z_p\,\QQ^N_{p,p+\ell}(\bar F) .
\]
Since $\WW^{(n,N)}_{0,\ell}$ is a probability measure, we have
\[
  I:=\big|\WW^{(n,N)}_{0,\ell}(\bar F)\big|
  =\frac{|\overline Y|}{\overline Z}\le2 .
\]

\paragraph{Localisation.} We use the localisation events of
Section~\ref{sec:product}, with $\iota:=6m+6$, and the localised unnormalised
window measures \eqref{eq:def-hatY}. We set $\widehat z_p:=\widehat\Gamma^N_{p,p+\ell}(1)$, and we consider the time averages
\[
  \widehat Z:=\frac1n\sum_{0\le p<n}\widehat z_p\andd
  \widehat Y:=\frac1n\sum_{0\le p<n}\widehat z_p\,\QQ^N_{p,p+\ell}(\bar F) .
\]
By \eqref{eq:Y-hatY}, we have
$\widehat z_p=z_p$ on the event $A_{p,p+\ell}$. Since
$\eta_{p}\Qa_{0,\ell}(1)=\eta_p(H_\ell)$ and $\ell\,\upsilon^{2r\kappa}\le\ell\,\upsilon^{4m\kappa}\le N$
for $r\le2m$, the second estimate of Proposition~\ref{prop:lagged-window} gives, for $r\in\{m,2m\}$,
\begin{equation}\label{gl:zhat}
  \norm{\widehat z_p-\eta_p(H_\ell)}_{\L_r}\le c_m\,\upsilon^{2+2\kappa+1/r}\,\frac{1+\sqrt{\ell}}{\sqrt N}.
\end{equation}
The contributions of the windows on which the localisation fails are
controlled by
\[
  R:=\frac1n\sum_{0\le p<n}\ind_{A^c_{p,p+\ell}}\big(4\,z_p+4\,|\widehat z_p|\big).
\]
Since $|\QQ^N_{p,p+\ell}(\bar F)|\le2$, we have $|\overline Y-\widehat Y|+2\,|\overline Z-\widehat Z|\le R$. Using
$\overline Z\,I=|\overline Y|$ and $I\le2$, we obtain
\[
  \overline\eta_n(H_\ell)\,I\le|\overline Y|+I\,\big|\overline Z-\overline\eta_n(H_\ell)\big|
  \le|\widehat Y|+I\,\big|\widehat Z-\overline\eta_n(H_\ell)\big|+R .
\]
Dividing by $\overline\eta_n(H_\ell)$, and arguing as in the proof of
Lemma~\ref{lem:ratio}, since $I\le2$ we may replace
$R/\overline\eta_n(H_\ell)$ by $2\wedge R/\overline\eta_n(H_\ell)$, and
we obtain
\begin{equation}\label{gl:expansion}
  I\le a+a\,b+2\,b^2,
\end{equation}
with the random variables
\[
  a:=\frac{|\widehat Y|}{\overline\eta_n(H_\ell)}+\Big(2\wedge\frac{R}{\overline\eta_n(H_\ell)}\Big)
  \andd
  b:=\frac{\big|\widehat Z-\overline\eta_n(H_\ell)\big|}{\overline\eta_n(H_\ell)}.
\]
The variable $a$ involves the localised numerator $\widehat Y$ and the remainder $R$.
The variable $b$ is the relative error of the localised denominator $\widehat Z$.
This expansion is a variant of Lemma~\ref{lem:ratio}. Since
$\widehat Z=\widehat\Gamma^{(\ell,N)}_n(1)$, the variable $b$ coincides with $b^{(\ell,N)}_n$. The variable $a$ differs from
$a^{(\ell,N)}_n(\bar F)$: the localised numerator $\widehat Y$ is built from the
normalised window measures $\QQ^N_{p,p+\ell}$, and not from the measures
$\widehat\Gamma^N_{p,p+\ell}$. This allows us to use the estimate \eqref{gl:eps}
of the errors $\varepsilon_p$ defined in \eqref{gl:def-eps}.

\paragraph{The remainder.}
Lemma~\ref{lem:first-moment} and
$\ell\,\upsilon^{3\kappa}\le\ell\,\upsilon^{4m\kappa}\le N$ give
\[
  \E\big(z_p\,\ind_{A^c_{p,p+\ell}}\big)\le c_m\,\ell\,\upsilon^{2/3+\kappa}\,N^{-\iota/6}.
\]
By Cauchy--Schwarz, \eqref{eq:PApj}, \eqref{gl:g} and \eqref{gl:zhat}, and since $(1+\sqrt{\ell})/\sqrt N\le2$,
we also have
\[
  \E\big(|\widehat z_p|\,\ind_{A^c_{p,p+\ell}}\big)
  \le\P\big(A^c_{p,p+\ell}\big)^{1/2}\,\big(\eta_p(H_\ell)+\norm{\widehat z_p-\eta_p(H_\ell)}_{\L_{2}}\big)
  \le c_m\,(\ell\,\upsilon)^{1/2}\,\upsilon^{2+2\kappa+1/(2m)}\,N^{-\iota/4}.
\]
Since $\iota/6=m+1$ and $1\le\ell\le N$, combining these estimates with
\eqref{gl:g} we obtain
\[
  \frac{\E(R)}{\overline\eta_n(H_\ell)}\le c_m\,\upsilon^{4+4\kappa+1/(2m)}\,\ell\,N^{-\iota/6}
  \le c_m\,\upsilon^{4+4\kappa+1/(2m)}\,N^{-m}.
\]
By \eqref{eq:trunc-moment}, this yields
\begin{equation}\label{gl:R}
  \Big\|2\wedge\frac{R}{\overline\eta_n(H_\ell)}\Big\|_{\L_m}\le c_m\,\frac{\upsilon^{4+4\kappa+1/(2m)}}{N}
  \andd
  \Big\|2\wedge\frac{R}{\overline\eta_n(H_\ell)}\Big\|_{\L_{2m}}\le c_m\,\frac{\upsilon^{4+4\kappa+1/(2m)}}{\sqrt N}.
\end{equation}

\paragraph{The localised numerator.} The functions $F$ and $\bar F$ differ by a constant, and $\QQ^N_{p,p+\ell}$ and $\Phi_{0,\ell}(\eta_p)$ are probability measures. Hence, with $\varepsilon_p$ defined in \eqref{gl:def-eps},
\[
  \QQ^N_{p,p+\ell}(\bar F)=\Phi_{0,\ell}(\eta_p)(\bar F)+\varepsilon_p .
\]
The identity
\eqref{gl:centred} gives the decomposition
\begin{equation}\label{gl:decomp}
  \widehat Y=\frac1n\sum_{0\le p<n}\eta_p(H_\ell)\,\varepsilon_p
  +\frac1n\sum_{0\le p<n}(\widehat z_p-\eta_p(H_\ell))\,\Phi_{0,\ell}(\eta_p)(\bar F)
  +\frac1n\sum_{0\le p<n}(\widehat z_p-\eta_p(H_\ell))\,\varepsilon_p .
\end{equation}
The first sum is a forward walking estimate with the deterministic weights
$\eta_p(H_\ell)$. By Proposition~\ref{ta:prop-fw-weighted}(i) with $\beta_p=\eta_p(H_\ell)$ and
$\bar\beta\le c\,\upsilon$, its $\L_m$-norm is bounded by
\[
  c_m\,\upsilon^{1+\varpi_{5,m}}\Big(\sigma_{n,N}(\ell-k)+\frac{1+\ell-k}{N}\Big).
\]
By Minkowski's inequality, \eqref{gl:zhat} with $r=m$ and \eqref{gl:delta}, the
$\L_m$-norm of the second sum is bounded by
\[
  c_m\,\upsilon^{7+5\kappa+1/m}\,e^{-\rho k}\,\frac{1+\sqrt{\ell}}{n\sqrt N}
  \le c_m\,\upsilon^{7+5\kappa+1/m}\,\sigma_{n,N}(\ell-k).
\]
In the last estimate, we used $n\sqrt N\ge\sqrt{n\,N}$ and, since
$\sqrt{\ell}\le\sqrt k+\sqrt{\ell-k}$ and $(1+\sqrt k)\,e^{-\rho k}\le c$,
\[
  e^{-\rho k}\,(1+\sqrt{\ell})\le c\,\sqrt{1+\ell-k}\le c\,\sigma_n(\ell-k).
\] By Minkowski's and H\"older's inequalities,
\eqref{gl:zhat} with $r=2m$ and \eqref{gl:eps}, the $\L_m$-norm of the third
sum is bounded by
\[
  c_m\,\upsilon^{5+5\kappa+1/m}\,\frac{(1+\sqrt{\ell})\sqrt{1+\ell-k}}{N}
  \le c_m\,\upsilon^{5+5\kappa+1/m}\,\frac{1+\ell}{N}.
\]
Since $1+\varpi_{5,m}=4+3\kappa+1/m$, we conclude that
\[
  \norm{\widehat Y}_{\L_m}\le c_m\,\upsilon^{7+5\kappa+1/m}
  \left(\sigma_{n,N}(\ell-k)+\frac{1+\ell}{N}\right).
\]
For the cruder $\L_{2m}$-estimates, we use \eqref{gl:centred} and \eqref{gl:def-eps} in the form
\[
  \widehat Y=\frac1n\sum_{0\le p<n}\Big(\eta_p(H_\ell)\,\varepsilon_p+(\widehat z_p-\eta_p(H_\ell))\,\QQ^N_{p,p+\ell}(\bar F)\Big),
\]
with $|\QQ^N_{p,p+\ell}(\bar F)|\le2$. By Minkowski's inequality, \eqref{gl:g},
\eqref{gl:eps} and \eqref{gl:zhat} with $r=2m$, and since
$\widehat Z-\overline\eta_n(H_\ell)=\frac1n\sum_{0\le p<n}(\widehat z_p-\eta_p(H_\ell))$,
\[
  \norm{\widehat Y}_{\L_{2m}}\le c_m\,\upsilon^{4+3\kappa+1/(2m)}\sqrt{\frac{1+\ell}{N}}
  \andd
  \norm{\widehat Z-\overline\eta_n(H_\ell)}_{\L_{2m}}\le c_m\,\upsilon^{2+2\kappa+1/(2m)}\sqrt{\frac{1+\ell}{N}} .
\]

\paragraph{End of the proof.} We now bound the variables $a$ and $b$ of
\eqref{gl:expansion}. Combining the above estimates with
\eqref{gl:g} and \eqref{gl:R}, we obtain
\[
\begin{aligned}
  \norm{a}_{\L_m}&\le c_m\,\upsilon^{8+6\kappa+1/m}\left(\sigma_{n,N}(\ell-k)+\frac{1+\ell}{N}\right),\\
  \norm{a}_{\L_{2m}}&\le c_m\,\upsilon^{5+4\kappa+1/(2m)}\sqrt{\frac{1+\ell}{N}}
  \andd
  \norm{b}_{\L_{2m}}\le c_m\,\upsilon^{3+3\kappa+1/(2m)}\sqrt{\frac{1+\ell}{N}} .
\end{aligned}
\]
By \eqref{gl:expansion} and H\"older's inequality,
\[
  \norm{I}_{\L_m}\le\norm{a}_{\L_m}+\norm{a}_{\L_{2m}}\norm{b}_{\L_{2m}}+2\,\norm{b}_{\L_{2m}}^2 .
\]
The last two terms are bounded by
$c_m\,\upsilon^{8+7\kappa+1/m}\,(1+\ell)/N$. Since $\ell_0\wedge k=0$,
this gives \eqref{eq:lagged-Lm-A3}. \hfill$\qed$

\subsection{Proofs of Theorem~\ref{ta:thm-lagged-20}(ii) and Theorem~\ref{thm:lagged-Lm}}\label{app:proof-thm-ii}

\subsubsection{Proof of Theorem~\ref{ta:thm-lagged-20}(ii)}\label{ta:proof-lagged-20}

Here, $m\ge2$, Assumptions~\ref{A:lyap}, \ref{A:ground} and \ref{A:mom}$_{4m}$ hold, the walkers are i.i.d.\ with law $\eta_0$ at time $0$, and $0\le k\le\ell$, $F\in\mathcal B_{[k,\ell]}$, $n\ge1$ and $N\ge\ell\,\upsilon^{4m\kappa}$ are fixed. We prove that
\begin{equation}\label{ta:lagged-2}
  \norm{\WW^{(n,N)}_{0,\ell}(F)-\Phi_{0,\ell}\big(\overline\eta_{n}\big)(F)}_{\L_m}
  \le C_{4,m}\left(\sigma_{n,N}(\ell-k)+\frac{e^{-\rho k}}{N}
  +\sigma_{n,N}(\ell)^2+\frac1{N^2}\right),
\end{equation}
which is \eqref{eq:end-refined}, since $\sigma_{n,N}(j)=\sigma_n(j)/\sqrt{nN}$.

We use Lemma~\ref{lem:ratio} and its notation. For
$\ell=0=k$, $\bar F$ is a function on $E$ and
$$\WW^{(n,N)}_{0,0}(\bar F)=\overline{\eta}^N_n(\bar F)=T^{(0,N)}_{n}(\bar F).$$
Since $\sigma_{n,N}(0)=1/\sqrt{n\,N}$, \eqref{ta:lagged-2} follows from
Proposition~\ref{ta:prop-hatXZ}(ii) with $r=m$. We now assume that
$\ell\ge1$; recall that $\ell\,\upsilon^{4m\kappa}\le N$, so that
$\ell\le N$. By \eqref{eq:expansion} and H\"older's inequality,
\begin{equation}\label{ta:Lm-expansion}
  \norm{\WW^{(n,N)}_{0,\ell}(\bar F)}_{\L_m}
  \le\norm{a^{(\ell,N)}_{n}(\bar F)}_{\L_m}+\norm{a^{(\ell,N)}_{n}(\bar F)}_{\L_{2m}}\,\norm{b^{(\ell,N)}_{n}}_{\L_{2m}}+2\,\norm{b^{(\ell,N)}_{n}}_{\L_{2m}}^2 .
\end{equation}
We also have $$e^{-\rho k}(nN)^{-1/2}\le\sigma_{n,N}(\ell-k)\le\sigma_{n,N}(\ell)\andd(nN)^{-1/2}\le\sigma_{n,N}(\ell).
$$

\paragraph{End of the proof.} We choose
$\iota:=24m+6$, so that $\ell\,N^{-\iota/6}\le N^{-4m}$, and we bound the first
term of \eqref{ta:Lm-expansion} by its $\L_{2m}$ norm. By
\eqref{eq:trunc-moment} and \eqref{eq:ER}, we have
\[
  \Big\|2\wedge\frac{R^{(\ell,N)}_{n}}{\overline\eta_n(H_\ell)}\Big\|_{\L_{2m}}\le c_m\,\frac{\upsilon^{(6+4\kappa+1/(2m))/(2m)}}{N^2}.
\]
Since $\ell\,\upsilon^{4m\kappa}\le N$,
\eqref{ta:XZ-split} and Proposition~\ref{ta:prop-hatXZ} with $r=2m$ now give
\[
\begin{aligned}
  \norm{\widehat\Gamma^{(\ell,N)}_{n}(\bar F)}_{\L_{2m}}&\le c_m\,\upsilon^{5+4\kappa+1/(2m)}\Big(\sigma_{n,N}(\ell-k)+\frac{e^{-\rho k}}{N}\Big),\\
  \norm{\widehat\Gamma^{(\ell,N)}_{n}(1)-\overline\eta_n(H_\ell)}_{\L_{2m}}&\le c_m\,\upsilon^{3+3\kappa+1/(2m)}\Big(\sigma_{n,N}(\ell)+\frac{1}{N}\Big).
\end{aligned}
\]
With \eqref{eq:z-lower}, we obtain the estimates
\[
\begin{aligned}
  \norm{b^{(\ell,N)}_{n}}_{\L_{2m}}&\le c_m\,\upsilon^{4+4\kappa+1/(2m)}\Big(\sigma_{n,N}(\ell)+\frac1N\Big),\\
  \norm{a^{(\ell,N)}_{n}(\bar F)}_{\L_{2m}}&\le c_m\,\upsilon^{6+5\kappa+1/(2m)}\Big(\sigma_{n,N}(\ell-k)+\frac{e^{-\rho k}}{N}+\frac1{N^2}\Big)
  \le c_m\,\upsilon^{6+5\kappa+1/(2m)}\Big(\sigma_{n,N}(\ell)+\frac1N\Big).
\end{aligned}
\]
The last two terms of \eqref{ta:Lm-expansion} are bounded by
\[
  c_m\,\upsilon^{10+9\kappa+1/m}\Big(\sigma_{n,N}(\ell)^2+\frac1{N^2}\Big),
\]
and we obtain \eqref{ta:lagged-2}. \hfill$\qed$

\subsubsection{Proof of Theorem~\ref{thm:lagged-Lm}}\label{ta:proof-lagged-Lm-main}

The proof rests on Theorem~\ref{ta:thm-lagged-20}(i) and (ii),
which hold under \ref{A:lyap}, \ref{A:ground} and \ref{A:mom}, applied to
powers of the Lyapunov function $V$.

\paragraph{Proof of \eqref{eq:lagged-Lm}.}
Let $V':=V^{1/(4m)}$. By \cite[Proposition~3.8(i)]{DMsharp}, $V'$ is a
$Q$-Lyapunov function, so that Assumption~\ref{A:lyap} holds with $V'$ in
place of $V$, since the condition on the density $p$ does not involve the
Lyapunov function. Since $h\ge c_h\,V^{-\kappa}=c_h\,V'^{-4m\kappa}$,
Assumption~\ref{A:ground} holds with $(V',4m\kappa)$ in place of $(V,\kappa)$.
Finally, $V'^{4m}=V$ and $\eta_0(V)=\upsilon<\infty$, so that
Assumption~\ref{A:mom}$_{2m}$ holds with $(V',V)$ in place of $(V,\bar V)$,
with the same parameter $\upsilon$. Hence the estimate \eqref{eq:lagged-Lm-A3}
of Theorem~\ref{ta:thm-lagged-20}(i), which holds under \ref{A:lyap},
\ref{A:ground} and \ref{A:mom}$_{2m}$, applies with $(V',4m\kappa)$ in place of
$(V,\kappa)$, and it gives \eqref{eq:lagged-Lm}, since
\[
  \max\big(8+7\cdot4m\kappa+1/m,\ 4m\cdot4m\kappa\big)=\varpi_{1,m}.
\]
The constants of this proof depend on $V'$, which only depends on $V$ and $m$.
Since $F$ is bounded, the left hand side of \eqref{eq:lagged-Lm} does not
depend on the choice of the Lyapunov function.

\paragraph{Proof of \eqref{eq:lagged-Lm-refined}.}
Let now $V':=V^{1/(8m)}$. In the same way, $V'$ is a $Q$-Lyapunov function,
Assumption~\ref{A:lyap} holds with $V'$ in place of $V$,
Assumption~\ref{A:ground} holds with $(V',8m\kappa)$ in place of
$(V,\kappa)$, since $h\ge c_h\,V^{-\kappa}=c_h\,V'^{-8m\kappa}$, and
Assumption~\ref{A:mom}$_{4m}$ holds with $(V',V)$ in place of $(V,\bar V)$,
since $V'^{8m}=V$, with the parameter $\upsilon=\eta_0(V)$. Let $\rho_m>0$ be
the rate given by Lemma~\ref{lem:stability} for the $Q$-Lyapunov function
$V'$. Theorem~\ref{ta:thm-lagged-20}(ii), applied with $(V',8m\kappa,\rho_m)$ in
place of $(V,\kappa,\rho)$, gives \eqref{eq:lagged-Lm-refined}, since then
$\varpi_{4,m}$ becomes $10+9\cdot8m\kappa+1/m=\varpi_{2,m}$ and
the exponent $4m\kappa$ in the condition $\ell\,\upsilon^{4m\kappa}\le N$ becomes $4m\cdot8m\kappa=32m^2\kappa$; as above, the constants depend on
$V'$, which only depends on $V$ and $m$, and the left hand side of
\eqref{eq:lagged-Lm-refined} does not depend on the choice of the Lyapunov
function. \hfill$\qed$

\subsection{Proofs for a fixed number of walkers}\label{app:fixed-N}

\subsubsection{The window process}\label{sec:proof-fixed-N}

Throughout this section, Assumption~\ref{A:lyap} holds for some measure $\nu$ on $E$, the number $N\ge1$ of
walkers and the length $\ell\ge0$ of the windows are fixed, and the McKean
interpretation is a selection of acceptance type \eqref{eq:acceptance}. The
initial distribution of the walkers is arbitrary.

We denote by $\mathbf P_N$ the transition of the walkers $\xi_n$ on $E^N$.
Throughout this section, $V$ is the $Q$-Lyapunov function fixed in
Section~\ref{sec:assumptions}, with $\epsilon_V$ as in
Definition~\ref{def:QLyap}, $a_V$ as in \eqref{eq:def-aU} and the radius $r_1$, and $W_N$ and $m$ are the
functions of Section~\ref{sec:results-fixed-N}. For $R\ge r_1$, the set
$\mathcal V_R:=\{V\le R\}$ is compact with $\nu(\mathcal V_R)>0$, and we let
$\nu_R$ be the probability measure on $E$ defined by
\[
  \nu_R(dy):=\frac{\ind_{\mathcal V_R}(y)\,\nu(dy)}{\nu(\mathcal V_R)} .
\]
The lagged particle measures involve, for each window, the populations of walkers
and the truncated ancestral lines over the window. For $n\ge \ell$, we consider the \emph{window process}
\[
  Y_n:=\big(\xi_{n-\ell},\ldots,\xi_{n-1},\zeta_{n-\ell,n}\big)
  \in\mathcal Y_\ell:=(E^N)^\ell\times(E_\ell)^N
  \with
  \zeta_{n-\ell,n}:=\big(\zeta^i_{n-\ell,n}\big)_{1\le i\le N},
\]
with the windows \eqref{eq:def-window} of the ancestral lines $$\zeta^i_{n-\ell,n}=\big(\xi^i_{n-\ell,n},\xi^i_{n-\ell+1,n},\ldots,\xi^i_{n,n}\big).$$ Their terminal
coordinates are the walkers $\xi_n$.
For all $p\ge0$, $\ell_0\in\{0,\ell\}$ and bounded
measurable $F$ on $E_\ell$, the weighted window measures depend on a single state of
this process:
\begin{equation}\label{eq:window-functional}
\begin{array}{l}
  \gamma^N_{p+\ell_0,p+\ell}(1)\,\QQ^N_{p,p+\ell}(F)=\mathcal W^{(\ell_0)}_F\big(Y_{p+\ell}\big)\\
  \\
\displaystyle  \text{with }\quad y=(z_1,\ldots,z_\ell,(y^i)_{1\le i\le N})\in\mathcal Y_\ell\mapsto
  \mathcal W^{(\ell_0)}_F(y):=\Big(\prod_{q=\ell_0+1}^{\ell}m(z_q)(G)\Big)\,\frac1N\sum_{i=1}^NF(y^i).
\end{array}\end{equation}
For $\ell_0=0$, this gives $\Gamma^N_{p,p+\ell}(F)=\mathcal W^{(0)}_F\big(Y_{p+\ell}\big)$, and for $\ell_0=\ell$, the product is empty and $\QQ^N_{p,p+\ell}(F)=\mathcal W^{(\ell)}_F\big(Y_{p+\ell}\big)$.

\begin{lemma}\label{lem:ergodic}
Assume \ref{A:lyap} and let $N\ge1$ and $\ell\ge0$.
\begin{enumerate}[label=(\roman*)]
  \item For every $x\in E^N$ we have the Lyapunov estimate
        \[
          \mathbf P_N(W_N)(x)\le\epsilon_V\,W_N(x)+N\,(1-\epsilon_V)\,a_V .
        \]
  \item For every $R\ge r_1$ and every $x\in E^N$ with $\max_iV(x^i)\le R$,
        \[
          \mathbf P_N(x,\cdot)\ \ge\ \alpha_R\,\nu_R^{\otimes N}
          \with
          \alpha_R:=\Big(\nu(\mathcal V_R)\,\inf_{\mathcal V_R\times \mathcal V_R}p\Big)^N>0 .
        \]
  \item There exists a unique invariant probability measure $\Pi^N$ of the walkers
        and $\varrho_N<1$ such that, for every $x\in E^N$,
        $n\ge0$ and every measurable $\varphi$ on $E^N$ with $|\varphi|\le1+W_N$,
        \[
          \Big|\E\big(\varphi(\xi_n)\,\big|\,\xi_0=x\big)-\Pi^N(\varphi)\Big|
          \le c_N\,\varrho_N^{\,n}\,\big(1+W_N(x)\big),
        \]
        and the one-walker marginal $\pi^N$ of $\Pi^N$ satisfies $\pi^N(V)\le a_V$, with $a_V$ as in \eqref{eq:def-aU}.
  \item The window process $(Y_n)_{n\ge \ell}$ is a time-homogeneous Markov
        chain on $\mathcal Y_\ell$. Let $\mathcal R_{N,\ell}$ be the Markov
        kernel from $E^N$ to $\mathcal Y_\ell$ defined by
        \[
          \mathcal R_{N,\ell}(x,\cdot):=\text{Law of }
          Y_\ell=\big(\xi_0,\ldots,\xi_{\ell-1},\zeta_{0,\ell}\big)
          \text{ given }\xi_0=x .
        \]
        For every $n\ge0$, every initial distribution of the walkers and every
        bounded measurable function $\mathcal F$ on $\mathcal Y_\ell$, we have
        \begin{equation}\label{eq:renewal}
          \E\big(\mathcal F(Y_{n+\ell})\,\big|\,\La_n\big)=\mathcal R_{N,\ell}(\mathcal F)(\xi_n).
        \end{equation}
        The probability measure
        $\Pi^N_\ell:=\Pi^N\mathcal R_{N,\ell}$ is invariant for $(Y_n)_{n\ge\ell}$,
        and for every initial distribution of the walkers and every bounded
        measurable function $\mathcal F$ on $\mathcal Y_\ell$,
        \[
          \lim_{n\to\infty}\frac1n\sum_{0\le p<n}\mathcal F\big(Y_{p+\ell}\big)=\Pi^N_\ell(\mathcal F)
          \qquad\text{almost surely}.
        \]
\end{enumerate}
\end{lemma}

\subsubsection{Proof of Lemma~\ref{lem:ergodic}}\label{sec:proof-ergodic}

\begin{proof}
(i) By \eqref{eq:defmu} and \eqref{eq:lstep} with $l=1$,
\[
  \mathbf P_N(W_N)(x)=N\,\phi\big(m(x)\big)(V)\le N\big(\epsilon_V\,m(x)(V)+(1-\epsilon_V)\,a_V\big)
  =\epsilon_V\,W_N(x)+N\,(1-\epsilon_V)\,a_V .
\]
(ii) Given $\xi_n=x$, the walkers $\xi^i_{n+1}$ are conditionally independent
with laws
\[
  \int S_{m(x)}(x^i,dz)\,p(z,y)\,\nu(dy).
\]
For a selection of acceptance type \eqref{eq:acceptance}, the probability
measure $S_{m(x)}(x^i,\cdot)$ is supported by the population
$\{x^1,\ldots,x^N\}$. Thus, when $\max_jV(x^j)\le R$, each of these laws is
 bounded below by
\[
  \Big(\inf_{\mathcal V_R\times \mathcal V_R}p\Big)\,\ind_{\mathcal V_R}(y)\,\nu(dy),
\]
and (ii) follows by taking the product over $i$.

(iii) The function $W_N$ is continuous and $W_N\ge N\ge1$. Choose
$R>\max(r_1,2Na_V)$. Since
\[
  \{W_N\le R\}\subset\{x\,:\,\max_iV(x^i)\le R\},
\]
(ii) shows that $\mathbf P_N$ satisfies a minorisation condition on the
sublevel set $\{W_N\le R\}$. Thus, by (i) and \cite[Theorem~1.2]{HairerMattingly2011}
(see also \cite[Corollary~2.4 and Theorem~2.5]{DelMoralGerberKantorovich}),
$\mathbf P_N$ has a unique invariant probability measure $\Pi^N$, with
$\Pi^N(W_N)<\infty$, and (iii) holds. Integrating (i) 
we obtain
\[
  \Pi^N(W_N)\le\epsilon_V\,\Pi^N(W_N)+N\,(1-\epsilon_V)\,a_V
  \implies \pi^N(V)=\frac{\Pi^N(W_N)}{N}\le a_V .
\]

(iv) \emph{Markov property.} Since the selection \eqref{eq:path-selection} only
depends on the terminal states, the transition from
$Y_n$ to $Y_{n+1}$ consists in selecting the windows with the transitions
\eqref{eq:path-selection} written on $E_\ell$, which only involve their terminal
states and the empirical measure $\eta^N_n$ of these terminal states, in
dropping the first coordinate of each selected window and appending an
elementary $P$-move of its terminal state, and in appending $\xi_n$ to
the stored populations while dropping the oldest one. This transition does not
depend on $n$, so that $(Y_n)_{n\ge \ell}$ is a time-homogeneous Markov chain.
We have
\[
  Y_{n+\ell}=\big(\xi_n,\ldots,\xi_{n+\ell-1},\zeta_{n,n+\ell}\big).
\]
Note that
$\zeta^i_{n,n+\ell}$ cover the times $n,\ldots,n+\ell$, so that their first
coordinates $\xi^i_{n,n+\ell}$ belong to the population
$(\xi_n^j)_{1\leq j\leq N}$. The states of the ancestral lines before time
$n$ do not enter $Y_{n+\ell}$. Since the selections \eqref{eq:path-selection}
only involve the terminal states and their empirical measure, given $\La_n$
the variable $Y_{n+\ell}$ is obtained from $\xi_n$ and from the randomness
used in the selection and mutation steps after time $n$, exactly as $Y_\ell$
is obtained from $\xi_0$. By the Markov property of the genealogical tree at
time $n$, this gives \eqref{eq:renewal}: the conditional law of $Y_{n+\ell}$
given $\La_n$ only depends on $\xi_n$, and it is $\mathcal R_{N,\ell}(\xi_n,\cdot)$,
which depends neither on $n$ nor on the initial distribution of the walkers.

When $\xi_0\sim\Pi^N$ we have $\xi_n\sim\Pi^N$ for every
$n\ge0$, and by \eqref{eq:renewal} $Y_{n+\ell}$ has law
$\Pi^N\mathcal R_{N,\ell}=\Pi^N_\ell$ for every $n\ge0$. Since
$(Y_n)_{n\ge\ell}$ is a time-homogeneous Markov chain, $\Pi^N_\ell$ is
invariant.

Consider walkers started at a
fixed configuration $\xi_0=x\in E^N$. Let $\mathcal F$ be a measurable function on
$\mathcal Y_\ell$ with $\norm{\mathcal F}_\infty\le1/2$, and set
$$\varphi:=\mathcal R_{N,\ell}(\mathcal F)\implies
\Pi^N(\varphi)=\Pi^N_\ell(\mathcal F).
$$ 
In this notation, we have the decomposition
\[
  \mathcal F\big(Y_{p+\ell}\big)-\Pi^N_\ell(\mathcal F)=\bar\varphi(\xi_p)+M_p
  \with
  \bar\varphi:=\varphi-\Pi^N(\varphi)\andd
  M_p:=\mathcal F\big(Y_{p+\ell}\big)-\varphi(\xi_p).
\]
By construction, $M_p$ is $\La_{p+\ell}$-measurable, and $|M_p|\le1$ since
$|\mathcal F|\le1/2$ and $|\varphi|\le1/2$. Moreover, since $\varphi(\xi_p)$ is
$\La_p$-measurable, \eqref{eq:renewal} with $n=p$ gives
\[
  \E\big(M_p\,\big|\,\La_p\big)
  =\E\big(\mathcal F(Y_{p+\ell})\,\big|\,\La_p\big)-\varphi(\xi_p)
  =\mathcal R_{N,\ell}(\mathcal F)(\xi_p)-\varphi(\xi_p)=0 .
\]
Let $0\le p<q$ with $q-p\ge\ell+1$. Then $\La_{p+\ell}\subset\La_{q}$, so
that $M_p$ is $\La_{q}$-measurable, and
\[
  \E\big(M_p\,M_{q}\big)=\E\Big(M_p\;\E\big(M_{q}\,\big|\,\La_{q}\big)\Big)=0 .
\]
For $i\in\{0,\ldots,\ell\}$, two distinct indices of the arithmetic sequence
$i+j(\ell+1)$, $j\ge0$, differ by at least $\ell+1$. The variables
$M_{i+j(\ell+1)}$, $j\ge0$, are thus orthogonal in $\L_2$. We split the
indices $0\le p<n$ into the $\ell+1$ classes
$$I_i:=\{p\in\{0,\ldots,n-1\}\,:\,p\equiv i \bmod (\ell+1)\},
$$ and we set
$S_i:=\sum_{p\in I_i}M_p$. By orthogonality and $|M_p|\le1$, we check that
\[
  \E\big(S_i^2\big)=\sum_{p\in I_i}\E\big(M_p^2\big)\le|I_i|
  \qquad\text{with}\qquad \sum_{0\le i\le\ell}|I_i|=n .
\]
By the Cauchy--Schwarz inequality, we have
$$
\begin{array}{l}
\displaystyle\big(\sum_{0\le i\le\ell}S_i\big)^2\le(\ell+1)\sum_{0\le i\le\ell}S_i^2\\
\\
\displaystyle\Longrightarrow\quad
  \E\Big(\Big(\sum_{0\le p<n}M_p\Big)^2\Big)
  =\E\Big(\Big(\sum_{0\le i\le\ell}S_i\Big)^2\Big)
  \le(\ell+1)\sum_{0\le i\le\ell}\E\big(S_i^2\big)\le(\ell+1)\,n .
\end{array}
$$
On the other hand, by (iii) applied to $\varphi$,  for every
$q\ge0$ we have
$$|\mathbf P_N^{\,q}(\bar\varphi)|\le c_N\,\varrho_N^{\,q}\,(1+W_N).$$
Iterating (i) gives $\E(W_N(\xi_p))\le W_N(x)+N\,a_V$. Thus, by
the Markov property, for $0\le p\le q$,
\[
  \big|\E\big(\bar\varphi(\xi_p)\,\bar\varphi(\xi_q)\big)\big|
  \le\E\Big(\big|\mathbf P_N^{\,q-p}(\bar\varphi)(\xi_p)\big|\Big)
  \le c_N\,\varrho_N^{\,q-p}\,\big(1+W_N(x)+N\,a_V\big).
\]
Summing over $p,q$, we conclude that
\[
  \E\Big(\Big(\sum_{0\le p<n}\big(\mathcal F(Y_{p+\ell})-\Pi^N_\ell(\mathcal F)\big)\Big)^2\Big)\le c_{N,\ell}\,\big(1+W_N(x)\big)\,n .
\]
By Chebyshev's inequality and the Borel--Cantelli lemma, the averages
converge almost surely to $\Pi^N_\ell(\mathcal F)$ along the sequence $n=j^2$.
For $j^2\le n<(j+1)^2$, they differ from their value at $n=j^2$ by at most
$2(2j+1)/j^2$, since $|\mathcal F|\le1/2$, and the convergence holds along the whole
sequence. By homogeneity, this result extends to every bounded measurable
function $\mathcal F$ on $\mathcal Y_\ell$. For an arbitrary initial
distribution of the walkers, we conclude by conditioning on $\xi_0$.
\end{proof}

\subsubsection{Proofs of Theorem~\ref{thm:fixed-N} and Corollary~\ref{cor:fixed-N}}\label{sec:proof-thm-fixed-N}

\paragraph{Proof of Theorem~\ref{thm:fixed-N}.}

(i) This is Lemma~\ref{lem:ergodic}(iii).

(ii) Let $\ell_0\in\{0,\ell\}$. By \eqref{eq:window-functional}, the numerator and the denominator of
$\widehat\Phi^{(\ell_0,n,N)}_{0,\ell}(F)$ in \eqref{eq:def-lagged}, divided by $n$, are the time averages
\[
  \frac1n\sum_{0\le p<n}\mathcal W^{(\ell_0)}_F\big(Y_{p+\ell}\big)
  \andd
  \frac1n\sum_{0\le p<n}\mathcal W^{(\ell_0)}_1\big(Y_{p+\ell}\big).
\]
The functions $\mathcal W^{(\ell_0)}_F$ and $\mathcal W^{(\ell_0)}_1$ are bounded, since
\[
  |\mathcal W^{(\ell_0)}_F|\le\norm{F}_\infty\,\norm{G}_\infty^{\ell-\ell_0}.
\]
By Lemma~\ref{lem:ergodic}(iv), the two time averages converge almost surely:
\[
  \frac1n\sum_{0\le p<n}\mathcal W^{(\ell_0)}_F\big(Y_{p+\ell}\big)\xrightarrow[n\to\infty]{\text{a.s.}}\Pi^N_\ell\big(\mathcal W^{(\ell_0)}_F\big)
  \andd
  \frac1n\sum_{0\le p<n}\mathcal W^{(\ell_0)}_1\big(Y_{p+\ell}\big)\xrightarrow[n\to\infty]{\text{a.s.}}\Pi^N_\ell\big(\mathcal W^{(\ell_0)}_1\big).
\]
We now compute these limits. Assume that the walkers are started from $\Pi^N$, that is $\xi_0\sim\Pi^N$. By \eqref{eq:renewal} and the stationarity of the walkers, we have
\[
  Y_{p+\ell}\sim\Pi^N\mathcal R_{N,\ell}=\Pi^N_\ell\quad\text{for every }p\ge0.
\]
By \eqref{eq:window-functional}, this yields, for every $p\ge0$,
\begin{equation}\label{eq:stat-window}
  \Pi^N_\ell\big(\mathcal W^{(\ell_0)}_F\big)=\E_s\Big(\gamma^N_{p+\ell_0,p+\ell}(1)\,\QQ^N_{p,p+\ell}(F)\Big).
\end{equation}
\emph{The case $\ell_0=\ell$.} We have $\mathcal W^{(\ell)}_1=1$. For every $p\ge0$, the limit is thus
\[
  \Pi^N_\ell\big(\mathcal W^{(\ell)}_F\big)=\E_s\big(\QQ^N_{p,p+\ell}(F)\big)=\Phi^{(\ell,\infty,N)}_{0,\ell}(F).
\]

\emph{The case $\ell_0=0$.} We use Lemma~\ref{lem:telescope}(ii), which holds for every initial distribution of the walkers. We apply it to the positive and negative parts of $F$ and to the constant function $1$. In the stationary regime, $\eta^N_p$ has the same law as $\eta^N_0$. This gives
\[
  \E_s\Big(\Gamma^N_{p,p+\ell}(F)\Big)
  =\E_s\Big(\eta^N_p\,\Qa_{0,\ell}(F)\Big)=\pi^N\,\Qa_{0,\ell}(F)
  \andd
  \E_s\Big(\gamma^N_{p,p+\ell}(1)\Big)=\pi^N\big(Q^{\ell}(1)\big)>0,
\]
where we used the identity
\[
  \E_s\big(\eta^N_0(g)\big)=\int\Pi^N(dx)\,m(x)(g)=\pi^N(g),
\]
valid for every measurable $g\ge0$. By \eqref{eq:stat-window} and \eqref{eq:def-QQnu}, the ratio of the two limits is thus
\[
  \frac{\pi^N\Qa_{0,\ell}(F)}{\pi^N\Qa_{0,\ell}(1)}=\Phi_{0,\ell}(\pi^N)(F)=\Phi^{(0,\infty,N)}_{0,\ell}(F).
\]
This also proves the expressions of the limits used in Section~\ref{sec:results-fixed-N}.

(iii) Let $x_0\in E$ be a point at which the continuous function $\bar V$
attains its minimum on $E$. It exists since $\bar V\in\mathcal C_\infty(E)$.
Consider the walkers started at $\xi^1_0=\cdots=\xi^N_0=x_0$, that is i.i.d.\ with
law $\eta_0:=\delta_{x_0}$. Assumption~\ref{A:mom}$_{2}$ then holds with
$\upsilon=\bar V(x_0)$, which only depends on the model.

\emph{The bias of $\pi^N$.} Let $f\in\mathcal B_{V,1}(E)$. By Proposition~\ref{ta:cor-bias}, for any $n\ge0$ we have
\[
  \Big|\E\big(\eta^N_n(f)\big)-\eta_n(f)\Big|\le\frac{c}{N}.
\]
We apply Lemma~\ref{lem:ergodic}(iii) to the function $\varphi(x):=m(x)(f)$, which satisfies $|\varphi|\le W_N/N\le1+W_N$. Together with \eqref{3rd-expo}, this gives
\[
  \E\big(\eta^N_n(f)\big)\xrightarrow[n\to\infty]{}\pi^N(f)
  \andd
  \eta_n(f)=\phi^n(\delta_{x_0})(f)\xrightarrow[n\to\infty]{}\eta_\infty(f).
\]
Hence $|\pi^N(f)-\eta_\infty(f)|\le c/N$. Taking the supremum over $f$ gives $\vnorm{\pi^N-\eta_\infty}_V\le c/N$.

\emph{The lagged particle measures.} By (ii), we have $\Phi^{(0,\infty,N)}_{0,\ell}=\Phi_{0,\ell}(\pi^N)$. In addition, by (i) and \eqref{eq:lstep}, we have
\[
  \pi^N(V)\le a_V\implies\phi^k(\pi^N)(V)\le\pi^N(V)+a_V\le2a_V.
\]
By \eqref{3rd-expo}, this yields
\[
  \vnorm{\phi^k(\pi^N)-\eta_\infty}_V\le c\,e^{-\rho k}\,\pi^N(V)^{1+\kappa}\,\vnorm{\pi^N-\eta_\infty}_V\le c\,\frac{e^{-\rho k}}{N}.
\]
By Lemma~\ref{lem:bias} with $\mu=\pi^N$, we conclude that
\[
  \big|\Phi_{0,\ell}(\pi^N)(F)-\Phi_{0,\ell}(\eta_\infty)(F)\big|
  \le c\,\phi^k(\pi^N)(V)^{1+\kappa}\,\vnorm{\phi^k(\pi^N)-\eta_\infty}_V
  \le c\,\frac{e^{-\rho k}}{N}.
\]

\emph{The forward walking particle measures.} Consider again the
walkers started at $\xi^1_0=\cdots=\xi^N_0=x_0$. By
\eqref{eq:lim-fw}, Proposition~\ref{ta:prop-fw-weighted}(ii) with $\beta_p=1$ and Lemma~\ref{lem:mixture0}, for every $n\ge1$,
\[
  \E\Big(\big|\overline{\QQ}^{\,(n,N)}_{0,\ell}(F)-\Phi_{0,\ell}(\eta_\infty)(F)\big|\Big)
  \le c\left(\sigma_{n,N}(\ell-k)+\frac{1+\ell-k}{N}+\frac{e^{-\rho k}}{n}\right).
\]
By (ii), the almost sure limit is deterministic:
\[
  \overline{\QQ}^{\,(n,N)}_{0,\ell}(F)\xrightarrow[n\to\infty]{\text{a.s.}}\Phi^{(\ell,\infty,N)}_{0,\ell}(F).
\]
Since $|\overline{\QQ}^{\,(n,N)}_{0,\ell}(F)|\le1$, we can use dominated convergence. The left hand side of the last estimate thus converges to
\[
  \big|\Phi^{(\ell,\infty,N)}_{0,\ell}(F)-\Phi_{0,\ell}(\eta_\infty)(F)\big|.
\]
On the right hand side, we have
\[
  \sigma_{n,N}(\ell-k)\le\frac{1+\ell-k}{\sqrt{n\,N}}\xrightarrow[n\to\infty]{}0.
\]
Letting $n\to\infty$ gives the second estimate of (iii).
\hfill$\qed$

\paragraph{Proof of the almost sure limits stated after Theorem~\ref{thm:fixed-N} and of Corollary~\ref{cor:fixed-N}.} Let $\ell_0\in\{0,\ell\}$. All the estimates are trivial when $f=0$. Both sides of each estimate are homogeneous of degree one in $f$. Replacing $f$ by $f/\norm{f}_\infty$, we may thus assume that $\norm{f}_\infty\le1$.

We start with the almost sure limits of the estimators of $\eta_\infty$ stated after Theorem~\ref{thm:fixed-N}. Let $f\in\mathcal B_1(E)$ and set $F:=f_{[\ell]}\in\mathcal B_{[\ell,\ell]}$. By Theorem~\ref{thm:fixed-N}(ii), we have
\[
  \widehat\Phi^{(\ell_0,n,N)}_{0,\ell}(F)\xrightarrow[n\to\infty]{\text{a.s.}}\Phi^{(\ell_0,\infty,N)}_{0,\ell}(F).
\]
\emph{The case $\ell_0=0$.} By \eqref{eq:def-QQnu}, the limit is
\[
  \Phi_{0,\ell}(\pi^N)(f_{[\ell]})=\phi^{\ell}(\pi^N)(f).
\]
Since $\phi(\eta_\infty)=\eta_\infty$, we also have
\[
  \Phi_{0,\ell}(\eta_\infty)(f_{[\ell]})=\phi^{\ell}(\eta_\infty)(f)=\eta_\infty(f).
\]
The bound on $|\phi^{\ell}(\pi^N)(f)-\eta_\infty(f)|$ is thus the first estimate of Theorem~\ref{thm:fixed-N}(iii) with $k=\ell$.

\emph{The case $\ell_0=\ell$.} By stationarity, the limit is
\[
  \E_s\big(\QQ^N_{0,\ell}(f_{[\ell]})\big)=\E_s\big(\eta^N_\ell(f)\big)=\pi^N(f)=\phi^0(\pi^N)(f).
\]
Since $\norm{f}_V\le\norm{f}_\infty\le1$, Theorem~\ref{thm:fixed-N}(iii) gives
\[
  |\pi^N(f)-\eta_\infty(f)|\le\vnorm{\pi^N-\eta_\infty}_V\le \frac{c}{N}.
\]

We now prove Corollary~\ref{cor:fixed-N}. Let $k,\tau\ge0$, $\ell\ge k+\tau$ and $f\in\mathcal B_1(E_\tau)$. The function $f_{[k,k+\tau]}$ belongs to $\mathcal B_{[k,\ell]}$. By Theorem~\ref{thm:fixed-N}(ii), we thus have, almost surely,
\[
  \limsup_{n\to\infty}\big|\widehat\Phi^{(\ell_0,n,N)}_{0,\ell}\big(f_{[k,k+\tau]}\big)-\PP^h_{\tau}(f)\big|
  =\big|\Phi^{(\ell_0,\infty,N)}_{0,\ell}\big(f_{[k,k+\tau]}\big)-\PP^h_{\tau}(f)\big|.
\]
By the triangle inequality, the right hand side is bounded by
\[
  \big|\Phi^{(\ell_0,\infty,N)}_{0,\ell}\big(f_{[k,k+\tau]}\big)-\Phi_{0,\ell}(\eta_\infty)\big(f_{[k,k+\tau]}\big)\big|
  +\big|\Phi_{0,\ell}(\eta_\infty)\big(f_{[k,k+\tau]}\big)-\PP^h_{\tau}(f)\big|.
\]
By Theorem~\ref{thm:fixed-N}(iii), the first term is bounded by
\[
  c\,\frac{e^{-\rho k}}{N}\quad\text{if }\ell_0=0
  \qquad\text{and by}\qquad
  c\,\frac{1+\ell-k}{N}\quad\text{if }\ell_0=\ell.
\]
By \eqref{eq:bias-end}, the second term is bounded by $c\,e^{-\rho(\ell-k-\tau)}$. Adding the two bounds gives $c\,\varepsilon^{(\ell_0)}_{k,\tau,\ell}$.
\hfill$\qed$

\section{Main notation}\label{app:notation}

The table lists the main notation used in several sections, with the place
where it is defined. Notation used only within a proof is not listed. Most random objects carry the superscript $N$; the exceptions
are the walkers, their ancestral lines, the localisation events and the
filtrations. In Appendix~\ref{app:proofs}, $\lambda=1$.

{\small
\begin{longtable}{@{}>{\raggedright\arraybackslash}p{3.4cm}>{\raggedright\arraybackslash}p{9.0cm}>{\raggedright\arraybackslash}p{2.2cm}@{}}
\toprule
\textbf{Notation} & \textbf{Meaning} & \textbf{Defined in}\\
\midrule
\endfirsthead
\toprule
\textbf{Notation} & \textbf{Meaning} & \textbf{Defined in}\\
\midrule
\endhead
\midrule
\multicolumn{3}{r@{}}{\footnotesize\emph{continued on next page}}\\
\endfoot
\bottomrule
\endlastfoot
\multicolumn{3}{@{}l}{\textbf{Functions, measures and operators}}\\[2pt]
$\norm{f}_V$, $\vnorm{\mu}_V$, $\vnorm{R}_V$ & $V$-norms of functions, signed measures and integral operators & Sec.~\ref{sec:notation}\\
$\BV$, $\mathcal B_{V,1}(E)$, $\PV$ & functions with $\norm{f}_V<\infty$; their unit ball; probability measures with $\mu(V)<\infty$ & Sec.~\ref{sec:notation}\\
$\psi_g(\mu)$ & Boltzmann--Gibbs transformation $g\,\mu/\mu(g)$ & Sec.~\ref{sec:notation}\\
$E_n$, $\bfx_n$ & path space $E^{n+1}$; path $(x_0,\ldots,x_n)$ & Sec.~\ref{sec:notation}\\
$f_{[q,q+\tau]}$, $\mathcal B_{[q,q+\tau]}$ & $f_{[q,q+\tau]}(\bfx_n)=f(x_q,\ldots,x_{q+\tau})$; such functions with $\norm{f}_\infty\le1$ & Sec.~\ref{sec:notation}\\[4pt]
\multicolumn{3}{@{}l}{\textbf{Feynman--Kac model}}\\[2pt]
$Q=G\,P$; $\gamma_n$, $\eta_n$ & positive operator; unnormalised and normalised Feynman--Kac measures & \eqref{eq:def-gamma}\\
$\phi$, $\phi^l$ & Feynman--Kac map $\mu\mapsto\mu Q/\mu Q(1)$ and its iterates & \eqref{eq:phil}\\
$\lambda$, $\eta_\infty$, $h$ & leading eigenvalue, quasi-invariant measure, ground state & Sec.~\ref{sec:assumptions}\\
$H_l$ & normalised potentials $Q^l(1)/\lambda^l$ & \eqref{eq:eta_inftyH}\\
$V$; $\epsilon_V$, $a_V$ & $Q$-Lyapunov function; its constants & Def.~\ref{def:QLyap}\\
$\kappa$ & exponent of the lower bound on $h$ & \ref{A:ground}\\
$\bar V$, $\upsilon$ & Lyapunov function of the moment assumption; moment $\eta_0(\bar V)$ & \ref{A:mom}, \eqref{def-upsilon}\\
$\rho$ & exponential stability rate & Lemma~\ref{lem:stability}\\[4pt]
\multicolumn{3}{@{}l}{\textbf{Path measures and $h$-process}}\\[2pt]
$\Gamma_n$, $\QQ_n$; $\Phi_n$, $\Phi_{p,n}$ & Feynman--Kac path measures; their evolution maps & Sec.~\ref{sec:fk}\\
$\Phi_{0,\ell}(\mu)$ & path measure of length $\ell$ started from $\mu$ & \eqref{eq:def-QQnu}\\
$P^h$, $\pi_h$ & transition and invariant measure of the $h$-process & \eqref{eq:def-Ph}\\
$\PP^h_\tau$, $\Ch_\tau$ & law of the segments and time-lagged covariances of the $h$-process & \eqref{eq:def-pij}, \eqref{eq:def-Ch}\\
\multicolumn{3}{@{}l}{\textbf{Particle models}}\\[2pt]
$\xi_n$, $\eta^N_n$, $\Ta_n$ & walkers, their occupation measure, their filtration & Sec.~\ref{ssec:walkers}\\
$\gamma^N_n$, $\gamma^N_{p,n}$ & unnormalised particle measures, started at time $0$ and $p$ & \eqref{eq:def-gammaN}, \eqref{eq:def-gammaNpn}\\
$\zeta^i_n$, $\xi^i_{q,n}$ & ancestral lines; position at time $q$ of the ancestor of $\xi^i_n$ & Sec.~\ref{ssec:genealogy}\\
$\QQ^N_n$, $\La_n$ & genealogical tree: occupation measure and filtration & Sec.~\ref{ssec:genealogy}\\[4pt]
\multicolumn{3}{@{}l}{\textbf{Particle measures}}\\[2pt]
$\ell$, $\ell_0$ & length of the windows; $\ell_0\in\{0,\ell\}$, with $\ell_0=\ell$ for the forward walking particle measures and $\ell_0=0$ for the lagged particle measures & Sec.~\ref{sec:review-estimators}\\
$\zeta^i_{p,n}$, $\QQ^N_{p,n}$ & windows of the ancestral lines; window measures & \eqref{eq:def-window}\\
$\overline\eta_n$, $\overline\eta^N_n$ & Ces\`aro averages of the flow and of the walkers & \eqref{eq:eta_bar}, App.~\ref{ta:app}\\
$\widehat\Phi^{(\ell_0,n,N)}_{0,\ell}$, $\Phi^{(\ell_0,n)}_{0,\ell}$ & forward walking ($\ell_0=\ell$) and lagged ($\ell_0=0$) particle measures; their deterministic counterparts & \eqref{eq:def-lagged}, \eqref{eq:def-lagged2}\\
$\overline{\QQ}^{\,(n,N)}_{0,\ell}$, $\WW^{(n,N)}_{0,\ell}$ & forward walking ($\ell_0=\ell$) and lagged ($\ell_0=0$) particle measures & \eqref{eq:def-fw}, \eqref{eq:def-WW}\\
$\sigma_n(j)$, $\sigma_{n,N}(j)$ & fluctuation rate $\sqrt{(1+j)(1+j\wedge n)}$; $\sigma_n(j)/\sqrt{nN}$ & \eqref{ta:def-sigma}, \eqref{eq:sigma-nN}\\
$\Pi^N$, $\pi^N$, $\E_s$ & invariant measure of the walkers; its one-walker marginal; expectation in the stationary regime & Sec.~\ref{sec:results-fixed-N}\\[4pt]
\end{longtable}
}

\end{document}